\documentclass[11pt]{article}
\usepackage{amsmath,amssymb,amsthm,mathtools}
\usepackage{mathrsfs}
\usepackage[margin=1in]{geometry}
\usepackage{xcolor}
\usepackage[hidelinks]{hyperref}
\usepackage{enumitem}
\usepackage{array}
\usepackage{needspace}
\usepackage{graphicx}

\newcommand{\R}{\mathbb{R}}
\newcommand{\cP}{\mathcal{P}}
\newcommand{\cF}{\mathcal{F}}
\newcommand{\E}{\mathbb{E}}
\newcommand{\Law}{\mathcal{L}}
\newcommand{\ip}[2]{\left\langle #1,#2\right\rangle}
\newcommand{\st}{\preceq_{\mathrm{st}}}
\newcommand{\1}{\mathbf1}
\newtheorem{lemma}{Lemma}
\newtheorem{proposition}{Proposition}
\newtheorem{corollary}[proposition]{Corollary}
\newtheorem{theorem}{Theorem}
\newtheorem{definition}{Definition}[section]
\theoremstyle{definition}
\newtheorem{assumption}{Assumption}
\newtheorem{tass}{Assumption}

\newtheorem{lqass}{Assumption}

\newtheorem{lqcoerc}{Assumption}

\numberwithin{equation}{section}

\hypersetup{pdftitle={Mean Field Games with Poisson Decision Opportunities},
pdfauthor={Alekos Cecchin, Markus Fischer, Yuxin Jin}}

\title{Mean Field Games with Poisson Decision Opportunities}

\author{
Alekos Cecchin%
\thanks{Department of Mathematics ``Tullio Levi-Civita'',
University of Padova, Italy
(\texttt{alekos.cecchin@unipd.it}).}
\and
Markus Fischer%
\thanks{Department of Mathematics ``Tullio Levi-Civita'',
University of Padova, Italy
(\texttt{fischer@math.unipd.it}).}
\and
Yuxin Jin%
\thanks{ShenYuan Honors College and School of Mathematical
Sciences, Beihang University, China;
Key Laboratory of Mathematics, Informatics and Behavioral
Semantics, Ministry of Education, Beihang University, China
(\texttt{yxjin@buaa.edu.cn}).}
}
\date{}
\begin{document}
\maketitle
\begin{abstract}
We study finite-horizon mean field games in which agents revise their
actions at the arrivals of a common unmarked Poisson clock. The controlled state
dynamics of the representative agent evolves continuously, according to an It\^{o} stochastic differential equation, while control actions are constant between ticks of the Poisson clock. 
In order to characterize the best response of the representative agent to the population behavior given as a random flow of measures, we derive a backward system for the conditional value function and establish a corresponding verification theorem under explicit regularity and integrability hypotheses. The definition of mean field game equilibrium requires a consistency condition in terms of the conditional state-control distributions; their evolution is described in terms of a stochastic Kolmogorov-type forward equation. We then specialize our set-up to linear-affine dynamics and submodular costs. In this setting, we give sufficient conditions for the existence of mean field equilibria. We also provide an example of existence where all our assumptions are verified. In the last part, we adapt our verification theorem and the forward equation to a class of linear-quadratic models. A simple explicitly solvable example illustrates the applicability of our results. 
\end{abstract}

\medskip


\section{Introduction}

Mean field games, as introduced in \cite{HuangMalhameCaines2006MFG,LasryLions2007MFG}, provide a framework for studying dynamic games with a large number of weakly interacting statistically indistinguishable agents. In the mean field limit as the number of agents tends to infinity, it suffices to consider one representative agent who interacts with the population of other agents through their limit flow of state distributions. A flow of state distributions will be an equilibrium for the mean field game if the representative agent's best response to it is consistent with it; that is, the best response generates a flow of representative state distributions that coincides with the given flow. This equilibrium concept corresponds to that of Nash equilibrium for the underlying many-agent games. For a comprehensive study of mean field games see the two-volume work \cite{CarmonaDelarue2018ProbabilisticMFGs1, CarmonaDelarue2018ProbabilisticMFGs2}.
In the presence of common randomness, the population flow of state distributions is stochastic and equilibrium consistency is formulated in terms of conditional state laws given the common information; see \cite{CarmonaDelarueLacker2016CommonNoise} and \cite{CarmonaDelarue2018ProbabilisticMFGs2}. For mean field games with common Poissonian noise and common random shocks, we refer to
\cite{HernandezHernandezRicaldeGuerrero2026CommonPoissonNoise,
NeumannSeifried2026CommonShocks}.

In this paper, we study a class of finite-horizon mean field games with Poisson decision opportunities.
All agents share an unmarked Poisson clock and can revise their actions only at its arrival times.
At each arrival, an agent chooses an action based on its current state and the common information, and holds this action until the next arrival.
The individual states evolve continuously under private Wiener noise.
The state dynamics and running costs may depend on the individual state, the held action, and the population state distribution.
The common Poisson clock is the source of common randomness,
and the population distribution is described by the
conditional law of the individual state given the common Poisson history.

Decision problems with exogenous random intervention times have been studied in the context of optimal stopping, Dynkin games, and state interventions
\cite{DupuisWang2002RandomInterventionTimes,
LiangSun2019DynkinGamesPoisson,
Lempa2014RestrictedInterventionControl,
Wang2001RandomInterventionControl}.
Closely related to our decision mechanism are optimal control problems with piecewise constant controls under random observation times
\cite{AdesCainesMalhame2000PoissonObservations}
and optimal switching problems with Poisson intervention times
\cite{LiangWei2016OptimalSwitchingPoisson}.
Related models in the mean field game literature include switching mean field games
\cite{GomesPatrizi2016SwitchingMFG},
mean field games with impulse controls
\cite{BaseiCaoGuo2020ImpulseControls,
Bertucci2020ImpulseMFG,
ZhouHuang2017PoissonPointProcessesImpulseControl},
and mean field games with controlled jump-diffusion dynamics
\cite{BenazzoliCampiDiPersio2020ControlledJumpDiffusion}.
Impulse control under common noise has also been studied in the conditional McKean--Vlasov setting
\cite{AgramPucciOksendal2024ConditionalImpulse}.
More recently, Ferrari et al.
\cite{FerrariLempaRodosthenousSaarinen2026ConstrainedMFG}
studied stationary ergodic mean field games with
Poisson-constrained singular controls.
In contrast to models with controlled state jumps or Poisson-constrained state interventions, the common Poisson clock in our setting restricts the times at which actions can be revised, while the individual state processes remain continuous.

We first study the optimal control problem of the
representative agent for a prescribed population flow.
Since the held action cannot be changed until the next decision opportunity, the value function generally depends on both the current state and the held action.
Moreover, the prescribed population flow may depend on the common Poisson history, so that the value function is generally a random field.
We derive a backward system for the value field and
establish a verification theorem in the compact-action setting.
Under suitable regularity and integrability hypotheses, a candidate value field satisfying this system coincides with the optimal conditional value field and yields optimal feedbacks.

At the population level, the dependence of the individual state dynamics on the held action means that the state distribution alone is generally insufficient to describe its evolution.
We therefore consider the conditional joint law of the state and the held action given the common Poisson history and derive its weak forward equation.
The joint law evolves continuously between arrivals and may jump when actions are reset, while the conditional state law remains continuous.
At equilibrium, the conditional state law generated by an optimal feedback must coincide with the prescribed population flow.

To study the existence of equilibria, we adopt the
lattice-theoretical approach developed for submodular mean field games
\cite{DianettiFerrariFischerNendel2021,
DianettiFerrariFischerNendel2023}.
Under suitable structural conditions on the linear-affine dynamics and costs, we compare the values associated with action choices at Poisson arrivals and use Topkis's comparative statics \cite{Topkis1978} to construct optimal feedbacks that are nondecreasing in both the individual
state and the prescribed population flow.
Together with the order-preserving state dynamics,
this implies that the corresponding optimally
controlled state processes preserve the order
of the prescribed population flows. 
Provided that the backward system admits a solution
satisfying the verification hypotheses for each
prescribed flow under consideration and that the
resulting response maps leave a complete lattice of
state processes invariant, we apply the Knaster--Tarski fixed-point theorem \cite{Tarski1955} to establish the existence of least and greatest equilibria among those whose state processes belong to this lattice.
We also provide an example in which all these assumptions are satisfied and construct an equilibrium explicitly.

Finally, we consider a scalar linear--quadratic model with an unbounded action space and adapt the verification theorem to this setting.
We derive a Riccati--BSDE system and the corresponding conditional-mean consistency equations, and construct an explicit equilibrium satisfying the verification hypotheses.

The remainder of the paper is organized as follows.
Section 2 introduces the model and reset conventions.
Sections 3 and 4 are devoted to fixed-flow verification and mean field consistency, respectively.
Section 5 studies the existence of equilibria through monotonicity arguments.
Section 6 considers the linear--quadratic setting.
Technical proofs and auxiliary results are collected in the appendices.

\section{Model and reset conventions}\label{sec:model}

An agent chooses an action at each arrival of a common Poisson clock and
holds it until the next arrival. The state evolves continuously under
private Wiener noise.

Let $(\Omega,\cF,\mathbb P)$ support a Poisson process $N=(N_t)_{t\in[0,T]}$ with intensity $\lambda>0$ and a $d$-dimensional Wiener process $W=(W_t)_{t\in[0,T]}$ independent of $N$.

Let $X_0$ be an $\R^d$-valued initial state independent of $(W,N)$.
The action space is a non-empty set $U\subset\R^{d_0}$. Fix
\[
X_0\sim\mu_0,\qquad A_0=a_0\in U,
\]
where $a_0$ is deterministic. Set
\[
\mathbb F^0=(\cF_t^0)_{t\in[0,T]},
\cF_t^0:=\sigma(N_s:0\le s\le t)^{\mathrm{aug}},
\]
\[
\mathbb F=(\cF_t)_{t\in[0,T]},
{\cF_t:=\sigma(X_0,W_s,N_s:0\le s\le t)^{\mathrm{aug}}.}
\]
Here ``aug'' denotes the usual completion and right-continuous augmentation.
For $j\ge1$, set
\[
\tau_j:=\inf\{t\in[0,T]:N_t\ge j\},
\qquad \inf\varnothing:=\infty.
\]
The action $a_0$ is held until $\tau_1$. At each arrival $\tau_j\le T$,
the agent chooses $A_{\tau_j}=\alpha_{\tau_j}(X_{\tau_j})$ according to
the feedback rule $\alpha$ and holds this action until the next arrival. There is no reset of actions at time zero.

Fix an exogenous $\mathbb F^0$-adapted c\`adl\`ag flow with initial
measure $\mu_0$,
\[
\mu=(\mu_t)_{t\in[0,T]},\qquad \mu_t\in\cP_p(\R^d),
\]
for some $p\ge2$. Here $\cP_p(\R^d)$ is the space of probability measures
with finite $p$th moment, equipped with the $p$-Wasserstein topology.
The flow $\mu$ represents a candidate population state distribution
and may depend on the common Poisson history. It is prescribed in the
individual control problem; consistency with the conditional law of
the controlled state will be imposed when defining equilibrium.
The moment conditions on the prescribed input are specified in the
corresponding verification sections.
For a measure $m$ and an integrable function $\varphi$, write
$\ip{m}{\varphi}=\int\varphi\,dm$.
Let $\mathcal P(\mathbb F^0)$ and $\mathcal O(\mathbb F^0)$ denote the
predictable and optional sigma-fields associated with
the common filtration $\mathbb F^0$, respectively.

For an initial condition $(t,x,a)$, the feedback classes
$\mathcal A_{t,a}^{\kappa}$, $\kappa\in\{pre,post\}$, consist of maps
$\alpha:[t,T]\times\Omega\times\R^d\to U$ with the following properties:
\[
\begin{aligned}
\kappa=pre:&\quad \alpha\text{ is }
\mathcal P(\mathbb F^0)\otimes\mathcal B(\R^d)\text{-measurable};\\
\kappa=post:&\quad \alpha\text{ is }
\mathcal O(\mathbb F^0)\otimes\mathcal B(\R^d)\text{-measurable, and}\\
&\quad s\mapsto\alpha_s(x)\text{ is c\`adl\`ag for every }x\in\R^d.
\end{aligned}
\]
At an arrival, both conventions use the current private state to
choose the new action. The pre convention evaluates the feedback
using the common history immediately before the arrival, whereas
the post convention allows its evaluation after the common clock
has jumped. In both cases, the chosen action is held after the arrival.

The executed action process $A$ is
constant between arrivals and c\`adl\`ag.
The state satisfies
\begin{equation}\label{eq:SDE}
dX_t=b(t,X_t,A_{t-},\mu_{t-})\,dt+\sigma(t,X_t,A_{t-},\mu_{t-})\,dW_t,
\end{equation}
where
\[
\begin{aligned}
b &: [0,T]\times\R^d\times U\times\cP_p(\R^d)
\to\R^d,\\
\sigma &: [0,T]\times\R^d\times U\times\cP_p(\R^d)
\to\R^{d\times d}
\end{aligned}
\]
are deterministic functions.
The running cost $\ell$ and terminal cost $g$ are deterministic
functions with domains
\[
\ell:[0,T]\times\R^d\times U\times\cP_p(\R^d)\to\R,
\qquad
g:\R^d\times\cP_p(\R^d)\to\R.
\]

The following regularity assumptions are used throughout the paper.
The growth and integrability conditions needed for verification are
specified separately in the corresponding sections.

\begin{assumption}[Common regularity]\label{ass:common_regularity}
\begin{enumerate}
    \item\label{cond:coefficient_measurability}
    \emph{Measurability.}
    The functions $b,\sigma,\ell,g$ are jointly Borel measurable
    on their respective domains.

    \item \emph{Continuity.}
    For each fixed $(t,m)$, the functions
    $b(t,\cdot,\cdot,m)$, $\sigma(t,\cdot,\cdot,m)$,
    and $\ell(t,\cdot,\cdot,m)$ are continuous in $(x,a)$.
    For each fixed $m$, $g(\cdot,m)$ is continuous in $x$.

    \item \emph{Lipschitz continuity.}
    There exists $L>0$ such that
    \[
   |b(t,x,a,m)-b(t,y,a,m)|+\|\sigma(t,x,a,m)-\sigma(t,y,a,m)\|
    \le L|x-y|
    \]
    for all $t\in[0,T]$, $x,y\in\R^d$, $a\in U$,
    and $m\in\cP_p(\R^d)$.
\end{enumerate}
\end{assumption}

We suppress the dependence on $\mu$ in the state and action notation;
the action notation also suppresses its dependence on the state $x$ at the restart time $t$.
For $\alpha\in\mathcal A_{t,a}^{\kappa}$, define the executed action process by
\begin{equation}\label{eq:restart_A}
\begin{aligned}
A_s^{t,a,\alpha}
&=
a+\sum_{t<r\le s:\Delta N_r=1}
\bigl(\alpha_r(X_{r-}^{t,x,a,\alpha})-A_{r-}^{t,a,\alpha}\bigr),
s\in[t,T].
\end{aligned}
\end{equation}
The inequality $t<r$ fixes the action at the restart time to $a$ and places
the first reset strictly after $t$. Continuity of
$X$ gives $X_{r-}=X_r$.

The restarted state process is
\begin{equation}\label{eq:restart_SDE}
\begin{aligned}
X_s^{t,x,a,\alpha}
= &x+\int_t^s b\bigl(r,X_r^{t,x,a,\alpha},A_{r-}^{t,a,\alpha},\mu_{r-}\bigr)\,dr+\int_t^s \sigma\bigl(r,X_r^{t,x,a,\alpha},A_{r-}^{t,a,\alpha},\mu_{r-}\bigr)\,dW_r .
\end{aligned}
\end{equation}
The control problems below use these reset conventions with the
well-posedness and integrability conditions stated in their
respective verification sections.
For $\kappa\in\{pre,post\}$ and $\alpha\in\mathcal A_{t,a}^{\kappa}$, define the cost by
\begin{equation}\label{eq:cost}
\begin{aligned}
J^{\mu,\kappa}(t,x,a;\alpha)
&:=
\E\Big[
\int_t^T\ell\bigl(s,X_s^{t,x,a,\alpha},A_{s-}^{t,a,\alpha},\mu_{s-}\bigr)\,ds
+g\bigl(X_T^{t,x,a,\alpha},\mu_T\bigr)
\ \Big|\ \cF_t^0
\Big].
\end{aligned}
\end{equation}

The action $a$ is already in force at time $t$ and cannot be changed
until the next arrival. It affects the dynamics and running cost
before the next arrival, so the optimal continuation cost depends on both $x$
and $a$. This value is generally random because it is conditional
on the common information $\cF_t^0$.
We define the locked-action value field under convention $\kappa$ by
\begin{equation}\label{eq:trueQkappa}
Q^\kappa(t,x,a):=
\operatorname*{ess\,inf}_{\alpha\in\mathcal A_{t,a}^{\kappa}}J^{\mu,\kappa}(t,x,a;\alpha).
\end{equation}
The dependence of $Q^\kappa$ on the prescribed flow $\mu$ is suppressed.
For $a\in U$, $m\in\cP_p(\R^d)$ and $\phi\in C^2(\R^d)$, define
\[
\mathcal L_t^{a,m}\phi(x)
:=b(t,x,a,m)\cdot\nabla\phi(x)
+\frac12\operatorname{Tr}\!\left[
\sigma\sigma^\top(t,x,a,m)D^2\phi(x)\right].
\]
Only the state variable is differentiated. Throughout, $\|\cdot\|$ for
matrices denotes the Frobenius norm.
The left-limit conventions at zero are $A_{0-}:=a_0$ and
$\mu_{0-}:=\mu_0$; write $\widetilde N_t:=N_t-\lambda t$ for the
compensated clock.

\section{Fixed-flow verification}\label{sec:verification}

Fix a prescribed flow $\mu$.
In this section, we consider compact action spaces and establish
a verification theorem for the representative agent's optimal
control problem. We show that if the backward equation admits
a solution satisfying suitable regularity and integrability
conditions, then its first component is the optimal conditional
value field. Minimization at Poisson arrivals yields optimal
feedbacks under both reset conventions.

\subsection{Additional assumptions}\label{sec:assumptions}

In addition to Assumption~\ref{ass:common_regularity},
we impose the following moment and growth conditions
for the verification result in this section.

\begin{assumption}[Moment condition on the prescribed flow]
\label{ass:stochastic_basis}
The prescribed flow $\mu$ satisfies
\[
\E\Big[\sup_{0\le t\le T}M_p(\mu_t)\Big]<\infty,
\qquad
M_p(m):=\int_{\R^d}|y|^p\,m(dy).
\]
\end{assumption}

A prescribed flow satisfying
Assumption~\ref{ass:stochastic_basis} is called admissible
in the compact-action setting.

\begin{assumption}[Compact action space and growth conditions]
\label{ass:coefficients}
\begin{enumerate}[label=(\roman*),ref=\roman*,leftmargin=*]

    \item\label{cond:compact_actions}
    \emph{Action space.}
    The action space $U$ is nonempty and compact.

    \item\label{cond:state_coefficients}
    \emph{Dynamics.}
    There exists $L>0$ such that
    \[
    |b(t,x,a,m)|+\|\sigma(t,x,a,m)\|
    \le L\bigl(1+|x|+M_p(m)^{1/p}\bigr).
    \]

    \item\label{cond:cost_growth}
    \emph{Costs.}
    For some $q\in[1,p/2]$ and $L>0$,
    \[
    |\ell(t,x,a,m)|+|g(x,m)|
    \le L\bigl(1+|x|^q+M_p(m)^{q/p}\bigr).
    \]

\end{enumerate}
The bounds hold for all $t\in[0,T]$, $x\in\R^d$,
$a\in U$, and $m\in\cP_p(\R^d)$.
\end{assumption}

The moment and growth conditions ensure the integrability
of the state process and the associated costs.
Compactness of $U$ will be used to construct minimizing feedbacks.

\begin{lemma}[Frozen dynamics and closed-loop moment estimates]
\label{lem:closed_loop_moment}
Under Assumptions~\ref{ass:common_regularity}--\ref{ass:coefficients},
both feedback classes $\mathcal A_{t,a}^{\kappa}$ are nonempty. For any
$\mathbb F^0$-stopping time $\tau$,
$\xi\in L^p(\Omega,\mathcal F_\tau;\R^d)$ and
$\mathcal F_\tau$-measurable $U$-valued $\eta$, the frozen action equation
\begin{equation}\label{eq:frozen_SDE}
dX_s^{\tau,\xi,\eta}
=
b(s,X_s^{\tau,\xi,\eta},\eta,\mu_{s-})\,ds
+\sigma(s,X_s^{\tau,\xi,\eta},\eta,\mu_{s-})\,dW_s,X_\tau^{\tau,\xi,\eta}=\xi,
\end{equation}
admits a unique \(\mathbb F\)-adapted strong solution on \([\tau,T]\), which satisfies
\begin{equation}\label{eq:moment_estimate}
\E\Big[
\sup_{r\in[\tau,T]}|X_r^{\tau,\xi,\eta}|^p
\ \Big|\ \cF_\tau
\Big]
\le
C\left(
1+|\xi|^p+
\E\Big[
\sup_{r\in[\tau,T]}M_p(\mu_r)
\ \Big|\ \cF_\tau
\Big]
\right)
\qquad\text{a.s.}
\end{equation}
The constant $C$ is independent of
$\tau,\xi,\eta$. More generally, every
$\alpha\in\mathcal A_{t,a}^{\kappa}$, $\kappa\in\{pre,post\}$, generates a unique state-action pair
$(X^{t,x,a,\alpha},A^{t,a,\alpha})$ on $[t,T]$,
which satisfies
\begin{equation}\label{eq:closed_loop_moment}
\E\left[\sup_{t\le s\le T}|X_s^{t,x,a,\alpha}|^p\right]
\le C\left(1+|x|^p+
\E\left[\sup_{t\le s\le T}M_p(\mu_s)\right]\right).
\end{equation}
The same construction and moment estimate apply to
a random initial state $X_0\in L^p(\Omega;\R^d)$,
with $|x|^p$ replaced by $\E|X_0|^p$ in
\eqref{eq:closed_loop_moment}.
\end{lemma}
The proof is in Appendix~\ref{app:moment_proof}.

\subsection{The common backward field}\label{sec:backward}

We seek a pair of random fields $(\widehat Q,\widehat Z)$
on $[0,T]\times\Omega\times\R^d\times U$.
The field $\widehat Q$ is a candidate for the locked-action
value field defined in \eqref{eq:trueQkappa}, while $\widehat Z$
describes its jump at a Poisson arrival.

At an arrival, the agent may choose a new action.
To account for the jump of the value field, define the
predictable arrival objective
\begin{equation}\label{eq:Qarr}
\widehat Q^{arr}(t,x,a)
:=
\widehat Q(t-,x,a)+\widehat Z(t,x,a),
\end{equation}
and its optimized value
\begin{equation}\label{eq:Varr}
\widehat V^{arr}(t,x)
:=
\min_{u\in U}\widehat Q^{arr}(t,x,u).
\end{equation}
We use the convention $\widehat Q(0-,x,a):=\widehat Q(0,x,a)$.

Between arrivals, the action $a$ is held fixed, so the
generator $\mathcal L_t^{a,\mu_{t-}}$ acts only on the
state variable $x$. The possibility of choosing a new
action at the next arrival enters the backward equation
through $\widehat V^{arr}$.

Define the compensated drift field
\begin{equation}\label{eq:Q_compensated_drift}
\widehat G(t,x,a)
:=-\Big[
\ell(t,x,a,\mu_{t-})
+\mathcal L_t^{a,\mu_{t-}}\widehat Q(t-,x,a)+\lambda\bigl(
\widehat V^{arr}(t,x)
-\widehat Q(t-,x,a)-\widehat Z(t,x,a)
\bigr)
\Big].
\end{equation}
The backward equation for the candidate fields is
\begin{equation}\label{eq:BSPDE}
d\widehat Q(t,x,a)
=
\widehat G(t,x,a)\,dt
+\widehat Z(t,x,a)\,d\widetilde N_t,
\end{equation}
with terminal condition
\begin{equation}\label{eq:terminal}
\widehat Q(T,x,a)=g(x,\mu_T).
\end{equation}
Equivalently,
\begin{equation}\label{eq:BSPDEraw}
d\widehat Q(t,x,a)
=-\Big[
\ell(t,x,a,\mu_{t-})
+\mathcal L_t^{a,\mu_{t-}}\widehat Q(t-,x,a)+\lambda\bigl(
\widehat V^{arr}(t,x)-\widehat Q(t-,x,a)
\bigr)
\Big]dt
+\widehat Z(t,x,a)\,dN_t.
\end{equation}

For related stochastic Hamilton--Jacobi--Bellman
equations with random coefficients, we refer to
\cite{Peng1992StochasticHJB,
MengDongShenTang2020StochasticHJBJumps,
Moon2022RandomCoefficientVerification}.
For backward stochastic integral partial differential
equations driven by Brownian and Poisson noise, see
\cite{ChenTang2015JumpBSIPDE}.

For the verification argument, we require a solution
of this backward equation with the following properties.

\begin{assumption}[Candidate solution]\label{ass:candidate_field}
The pair $(\widehat Q,\widehat Z)$ satisfies the following
conditions.

\begin{enumerate}[label=(\roman*),ref=\roman*,leftmargin=*]

    \item\label{cond:field_measurability}
    \emph{Measurability and time regularity.}
    The field $\widehat Q$ is measurable with respect to
    $\mathcal O(\mathbb F^0)\otimes\mathcal B(\R^d\times U)$
    and admits a $C_{\mathrm{loc}}(\R^d\times U)$-valued
    c\`adl\`ag version, where $C_{\mathrm{loc}}$ is equipped
    with the topology of uniform convergence on compact sets.
    We use this version throughout.
    The field $\widehat Z$ is jointly
    $\mathcal P(\mathbb F^0)\otimes\mathcal B(\R^d\times U)$-measurable
    and continuous in $(x,a)$.

    \item\label{cond:field_spatial_regularity}
    \emph{Spatial regularity.}
    For $d\mathbb P\otimes dt$-a.e.\ $(\omega,t)$,
the left-limit field
$x\mapsto\widehat Q(t-,\omega,x,a)$
is $C^2$ for every $a\in U$.
The fields $\nabla_x\widehat Q(t-,x,a)$ and
$D_x^2\widehat Q(t-,x,a)$ admit jointly predictable
versions, continuous in $(x,a)$, which agree with
the spatial derivatives simultaneously for all
$(x,a)$ outside a common
$d\mathbb P\otimes dt$-null set.

    \item\label{cond:field_equation}
    \emph{Backward equation.}
    The pair $(\widehat Q,\widehat Z)$ satisfies
    \eqref{eq:BSPDE} in the semimartingale form
    \begin{equation}\label{eq:Q_field_decomposition}
    \widehat Q(t,x,a)
    =\widehat Q(0,x,a)
    +\int_0^t\widehat G(s,x,a)\,ds+\int_{(0,t]}\widehat Z(s,x,a)\,d\widetilde N_s,
    \end{equation}
    almost surely, simultaneously for all $t\in[0,T]$
    and $(x,a)\in\R^d\times U$, with terminal condition
    \eqref{eq:terminal}.

    \item\label{cond:field_growth}
    \emph{Growth and integrability.}
    For some $C>0$, the fields satisfy
    \begin{equation}\label{eq:Q_polynomial_bounds}
    |\widehat Q(t,x,a)|+|\widehat Z(t,x,a)|
    \le C\bigl(1+|x|^q+M_p(\mu_t)^{q/p}\bigr),
    \end{equation}
    almost surely, uniformly in $t,x,a$. Moreover,
    \begin{equation}\label{eq:Q_derivative_bounds}
    |\nabla_x\widehat Q(t-,x,a)|
    +|D_x^2\widehat Q(t-,x,a)|
    \le C\bigl(1+|x|^q+M_p(\mu_{t-})^{q/p}\bigr),
    \end{equation}
    and
    \begin{equation}\label{eq:Q_martingale_bounds}
    |\nabla_x\widehat Q(t-,x,a)
    \sigma(t,x,a,\mu_{t-})|^2
    +\lambda|\widehat Z(t,x,a)|^2\le
    C\bigl(1+|x|^p+M_p(\mu_{t-})\bigr),
    \end{equation}
    for $d\mathbb P\otimes dt$-a.e. $(\omega,t)$,
    uniformly in $(x,a)$.

\end{enumerate}
\end{assumption}

The spatial regularity permits the application of the
It\^o--Wentzell formula, while the growth conditions ensure
the integrability of the resulting terms.
The verification result below is conditional on the existence
of a pair satisfying Assumption~\ref{ass:candidate_field}.

The simultaneous decomposition \eqref{eq:Q_field_decomposition}
gives, at Poisson arrivals,
\begin{equation}\label{eq:jump_identity}
\widehat Q(t,x,a)
=
\widehat Q(t-,x,a)+\widehat Z(t,x,a).
\end{equation}
Thus the predictable arrival objective agrees with the
updated candidate field at every arrival.

For the post-jump convention, define
\begin{equation}\label{eq:Vpost}
\widehat V^{post}(t,x)
:=
\min_{u\in U}\widehat Q(t,x,u).
\end{equation}
It follows from \eqref{eq:jump_identity} that
\begin{equation}\label{eq:Vpost_Varr_jump}
\widehat V^{post}(\tau_j,x)
=
\widehat V^{arr}(\tau_j,x),
\qquad \tau_j\le T,
\end{equation}
almost surely, simultaneously for all arrivals and all $x$.

By Assumption~\ref{ass:candidate_field} and compactness of $U$,
$\widehat V^{arr}$ is jointly predictable and continuous in $x$,
while $\widehat V^{post}$ is jointly optional and continuous in $x$.
Moreover, the field bounds imply
\[
\begin{aligned}
|\widehat V^{arr}(t,x)|
&\le C\bigl(
1+|x|^q
+M_p(\mu_{t-})^{q/p}
+M_p(\mu_t)^{q/p}
\bigr),\\
|\widehat V^{post}(t,x)|
&\le C\bigl(1+|x|^q+M_p(\mu_t)^{q/p}\bigr).
\end{aligned}
\]

We now construct minimizing feedbacks under the two reset
conventions.
\begin{lemma}[Minimizing selectors]\label{lem:minimizing_selectors}
Suppose $U$ is compact and let $(\widehat Q,\widehat Z)$
satisfy Assumption~\ref{ass:candidate_field}.
Then there exists a jointly predictable feedback
$\hat a^{pre}$ such that
\[
\hat a_t^{pre}(x)\in \arg\min_{u\in U} \bigl[\widehat Q(t-,x,u)+\widehat Z(t,x,u)\bigr].
\]
Moreover, there exists a jointly optional, adapted, c\`adl\`ag
post-jump feedback $\hat a^{post}$ such that, at every Poisson
arrival $\tau_j$,
\[
\hat a_{\tau_j}^{post}(x)=\hat a_{\tau_j}^{pre}(x)
\in
\arg\min_{u\in U}\widehat Q(\tau_j,x,u).
\]
Thus the two minimizing feedbacks choose the same actions at Poisson arrivals.
\end{lemma}
\begin{proof}
Set
\[
F(t,\omega,x,u)
:=
\widehat Q(t-,\omega,x,u)+\widehat Z(t,\omega,x,u).
\]
By Assumption~\ref{ass:candidate_field},
$F$ is measurable with respect to $\mathcal P(\mathbb F^0)\otimes\mathcal B(\R^d)\otimes\mathcal B(U)$ and is continuous in $u$. Since $U$ is compact, the measurable minimum theorem
\cite[Theorem~18.19]{AliprantisBorder2006} yields a jointly predictable selector
$\widehat a^{pre}$ satisfying
\[
\widehat a_t^{pre}(x)
\in\arg\min_{u\in U}F(t,\omega,x,u).
\]

Define
$\hat a^{pre}_{\tau_j}(x)$ to equal $a_0$ on
$\{\tau_j>T\}$, where no arrival is evaluated. Then set

\[
\hat a_t^{post}(x)
:=
a_0\mathbf 1_{\{t<\tau_1\}}
+
\sum_{j\ge1}
\hat a_{\tau_j}^{pre}(x)
\mathbf 1_{\{\tau_j\le t<\tau_{j+1}\}}.
\]
By predictability, $\hat a_{\tau_j}^{pre}$
is $\mathcal F_{\tau_j-}^0\otimes
\mathcal B(\R^d)$-measurable on $\{\tau_j\le T\}$.
Hence $\hat a^{post}$ is jointly optional and
c\`adl\`ag in time for each $x$.

At every Poisson arrival $\tau_j\le T$,
\eqref{eq:jump_identity} gives
\[
F(\tau_j,\omega,x,u)
=\widehat Q(\tau_j,x,u).
\]
Therefore,
\[
\hat a_{\tau_j}^{post}(x)
=\hat a_{\tau_j}^{pre}(x)
\in\arg\min_{u\in U}\widehat Q(\tau_j,x,u),
\]
as required.
\end{proof}

Since the two feedbacks agree at every Poisson
arrival, pathwise uniqueness of the frozen dynamics
implies that they generate the same executed
state--action pair, and hence the same cost,
from any common initial condition $(t,x,a)$.

\subsection{The next-arrival representation}\label{sec:onestep}
We first represent the candidate value field over a single
holding interval. The Poisson compensator relates the
time-integrated arrival term in the backward equation
to its value at the next decision time.
\begin{lemma}[Stopped compensator identities]\label{lem:stopped_comp}
Let $\tau$ be a bounded $\mathbb F^0$-stopping time and
\[
\theta_\tau:=\inf\{s>\tau:\Delta N_s=1\}\wedge T.
\]
Then
\begin{equation}\label{eq:hazard_jump}
\E\Big[\mathbf 1_{\{\theta_\tau<T\}}K_{\theta_\tau}\mid\cF_\tau\Big]
=
\E\Big[\int_\tau^{\theta_\tau}\lambda K_s\,ds\mid\cF_\tau\Big]
\end{equation}
for every $\mathbb F$-predictable process $K$ with
$\E\int_\tau^{\theta_\tau}\lambda|K_s|\,ds<\infty$.
\end{lemma}

The compensator proof is given in Appendix~\ref{app:stopped_comp_proof}.

\begin{proposition}[One-step representation]\label{prop:onestep}
Suppose Assumptions~\ref{ass:common_regularity}--\ref{ass:coefficients}
hold, and let $(\widehat Q,\widehat Z)$ satisfy Assumption~\ref{ass:candidate_field}.
Let $\tau$ be a bounded $\mathbb F^0$-stopping time, $\xi\in L^p(\Omega,\cF_\tau;\R^d)$, and $a\in U$ be deterministic.
Let $X^{\tau,\xi,a}$ solve \eqref{eq:frozen_SDE}. Then
\begin{equation}\label{eq:onestep}
\begin{aligned}
\widehat Q(\tau,\xi,a)
={}&\E\Big[\int_\tau^{\theta_\tau}
\ell(s,X_s^{\tau,\xi,a},a,\mu_{s-})\,ds+\mathbf1_{\{\theta_\tau<T\}}
\widehat V^{arr}(\theta_\tau,X_{\theta_\tau}^{\tau,\xi,a})
\\
&+\mathbf1_{\{\theta_\tau=T\}}g(X_T^{\tau,\xi,a},\mu_T)
\mid\cF_\tau\Big]\quad\text{a.s.}
\end{aligned}
\end{equation}
\end{proposition}

\begin{proof}
Write $X=X^{\tau,\xi,a}$ and $Y_s=\widehat Q(s,X_s,a)$.
Continuity of $X$ gives
$Y_{s-}=\widehat Q(s-,X_s,a)$, so $Y_{s-}$ and
$\widehat V^{arr}(s,X_s)$ are predictable.

The hypotheses of Proposition~\ref{prop:reduced_iw} are verified in Appendix~\ref{app:general_composition_check}. Applying the It\^o--Wentzell formula in Proposition~\ref{prop:reduced_iw} to $Y$, substituting \eqref{eq:Q_compensated_drift}, and using $d\widetilde N_s=dN_s-\lambda ds$, we obtain
\begin{equation}\label{eq:dY}
\begin{aligned}
dY_s={}&\bigl[-\ell(s,X_s,a,\mu_{s-})
 -\lambda\widehat V^{arr}(s,X_s)+\lambda Y_{s-}\bigr]ds+\nabla_x\widehat Q(s-,X_s,a)\sigma(s,X_s,a,\mu_{s-})\,dW_s
 \\
 &+\widehat Z(s,X_s,a)\,dN_s.
\end{aligned}
\end{equation}

The estimates in Appendix~\ref{app:one_step_integrability} make the
drift and jump terms integrable and the Brownian integral a
square-integrable martingale.

Since $N$ has no jump at the deterministic
terminal time $T$ almost surely, either
$\theta_\tau<T$ is the first arrival after
$\tau$, or no arrival occurs on $(\tau,T]$.
The jump identity and terminal condition give
\[
Y_{\theta_\tau}-\int_{(\tau,\theta_\tau]}
 \widehat Z(s,X_s,a)\,dN_s
=\1_{\{\theta_\tau<T\}}Y_{\theta_\tau-}
 +\1_{\{\theta_\tau=T\}}g(X_T,\mu_T).
\]
Integrating~\eqref{eq:dY} and conditioning on $\cF_\tau$ yields
\[
\begin{aligned}
Y_\tau=\E\Big[&\int_\tau^{\theta_\tau}
 \bigl[\ell(s,X_s,a,\mu_{s-})
 +\lambda(\widehat V^{arr}(s,X_s)-Y_{s-})\bigr]ds+\1_{\{\theta_\tau<T\}}Y_{\theta_\tau-}
 +\1_{\{\theta_\tau=T\}}g(X_T,\mu_T)
 \,\Big|\,\cF_\tau\Big].
\end{aligned}
\]
Apply Lemma~\ref{lem:stopped_comp} to the predictable integrable process
$K_s=\widehat V^{arr}(s,X_s)-Y_{s-}$:
\[
\E\Big[\int_\tau^{\theta_\tau}\lambda K_s\,ds\mid\cF_\tau\Big]
=\E[\1_{\{\theta_\tau<T\}}K_{\theta_\tau}\mid\cF_\tau].
\]
The two $Y_{\theta_\tau-}$ terms cancel, proving~\eqref{eq:onestep}.
\end{proof}

\begin{corollary}[Random initial action]\label{cor:onestep_random_action}
Under the assumptions of Proposition~\ref{prop:onestep}, let $\eta\in L^0(\Omega,\cF_\tau;U)$ and let $X^{\tau,\xi,\eta}$ solve \eqref{eq:frozen_SDE}. Then \eqref{eq:onestep} holds with $a$ replaced by $\eta$:
\begin{equation}\label{eq:onestep_random_action}
\begin{aligned}
\widehat Q(\tau,\xi,\eta)
={}&\E\Big[\int_\tau^{\theta_\tau}
\ell(s,X_s^{\tau,\xi,\eta},\eta,\mu_{s-})\,ds+\mathbf1_{\{\theta_\tau<T\}}
\widehat V^{arr}(\theta_\tau,X_{\theta_\tau}^{\tau,\xi,\eta})\\
&+\mathbf1_{\{\theta_\tau=T\}}g(X_T^{\tau,\xi,\eta},\mu_T)
\mid\cF_\tau\Big]\quad\text{a.s.}
\end{aligned}
\end{equation}
\end{corollary}

The proof is given in Appendix~\ref{app:random_action_proof}.
This extension permits the action chosen at an arrival to depend on
the private state.

\subsection{Verification}\label{sec:verification_result}

The verification theorem for a fixed flow of measures $\mu$ we state and prove next can be used to establish the optimality condition in the definition of mean field game equilibrium given in Section~\ref{sec:consistency} below.

\begin{theorem}[Verification]\label{thm:verification}
Suppose Assumptions~\ref{ass:common_regularity}--\ref{ass:coefficients}
hold and that there exists a pair $(\widehat Q,\widehat Z)$
satisfying Assumption~\ref{ass:candidate_field}.
Let $\alpha^{pre,*}:=\hat a^{pre}$ and
$\alpha^{post,*}:=\hat a^{post}$ be the minimizing
feedbacks constructed in Lemma~\ref{lem:minimizing_selectors}. Then, for each $\kappa\in\{pre,post\}$ and every
deterministic initial condition $(t,x,a)$,
the following statements hold:

\begin{enumerate}[leftmargin=*]

    \item \emph{Verification inequality.}
    For every $\alpha\in\mathcal A_{t,a}^{\kappa}$,
    \[
    \widehat Q(t,x,a)
    \le J^{\mu,\kappa}(t,x,a;\alpha)
    \qquad\text{a.s.}
    \]

    \item \emph{Optimal feedback.}
    The feedback $\alpha^{\kappa,*}$ attains equality:
    \[
    \widehat Q(t,x,a)
    =
    J^{\mu,\kappa}(t,x,a;\alpha^{\kappa,*})
    \qquad\text{a.s.}
    \]

    \item \emph{Identification of the value field.}
    Consequently,
    \[
    \widehat Q(t,x,a)=Q^\kappa(t,x,a)
    \qquad\text{a.s.}
    \]

\end{enumerate}
In particular, the two reset conventions have the same
optimal conditional value.
\end{theorem}

\begin{proof}
Fix $\kappa\in\{pre,post\}$ and $\alpha\in\mathcal A_{t,a}^{\kappa}$. Write
\[
X^\alpha:=X^{t,x,a,\alpha},
A^\alpha:=A^{t,a,\alpha}.
\]
Let
\[
\tau_0=t,
\tau_{k+1}:=\inf\{s>\tau_k:\Delta N_s=1\}\wedge T.
\]
On $[\tau_k,\tau_{k+1})$, the action is frozen:
$A_s^\alpha=A_{\tau_k}^\alpha$. Adaptedness and Lemma~\ref{lem:closed_loop_moment} give that
$X_{\tau_k}^\alpha$ is $\cF_{\tau_k}$-measurable and belongs to $L^p$, while
$A_{\tau_k}^\alpha$ is $\cF_{\tau_k}$-measurable and $U$-valued. Hence
Corollary~\ref{cor:onestep_random_action} applies with
$\xi=X_{\tau_k}^\alpha$ and $\eta=A_{\tau_k}^\alpha$ and gives
\begin{equation}\label{eq:step_identity}
\begin{aligned}
\widehat Q(\tau_k,X_{\tau_k}^\alpha,A_{\tau_k}^\alpha)
= {}&
\E\Big[
\int_{\tau_k}^{\tau_{k+1}}
\ell(s,X_s^\alpha,A_{s-}^\alpha,\mu_{s-})\,ds+\mathbf 1_{\{\tau_{k+1}<T\}}
\widehat V^{arr}(\tau_{k+1},X_{\tau_{k+1}}^\alpha)\\
&+\mathbf 1_{\{\tau_{k+1}=T\}}g(X_T^\alpha,\mu_T)
\ \Big|\ \cF_{\tau_k}
\Big].
\end{aligned}
\end{equation}

At the next decision time $\tau:=\tau_{k+1}<T$,
the identity \eqref{eq:Vpost_Varr_jump} gives
\[
\widehat V^{arr}(\tau,y)=\widehat V^{post}(\tau,y)\le \widehat Q(\tau,y,\alpha_\tau(y)).
\]
This inequality holds under either reset convention.

Substituting this inequality into \eqref{eq:step_identity} and iterating it with the tower property over
$\cF_{\tau_0}\subset\cF_{\tau_1}\subset\cdots\subset\cF_{\tau_n}$ yields
\begin{equation}\label{eq:iterate}
\begin{aligned}
\widehat Q(t,x,a)
&\le
\E\Big[
\int_t^{\tau_n}\ell(s,X_s^\alpha,A_{s-}^\alpha,\mu_{s-})\,ds
+R_n
\ \Big|\ \cF_t
\Big],
\end{aligned}
\end{equation}
where
\[
\begin{aligned}
R_n
&=\mathbf 1_{\{\tau_n<T\}}
\widehat Q(\tau_n,X_{\tau_n}^\alpha,A_{\tau_n}^\alpha)
+
\mathbf 1_{\{\tau_n=T\}}g(X_T^\alpha,\mu_T).
\end{aligned}
\]
Since the Poisson clock has finitely many arrivals
on $[t,T]$ almost surely, $\tau_n=T$ for all
sufficiently large $n$. Hence
$R_n\to g(X_T^\alpha,\mu_T)$ almost surely.

The growth bounds for $\ell$, $g$, and
$\widehat Q$ in Assumptions~\ref{ass:coefficients}-\ref{ass:candidate_field} yield
\[
\begin{aligned}
|R_n|+
\int_t^T
|\ell(s,X_s^\alpha,A_{s-}^\alpha,\mu_{s-})|\,ds
\le C\Big(
1+\sup_{t\le s\le T}|X_s^\alpha|^q
+\sup_{t\le s\le T}M_p(\mu_s)^{q/p}
\Big).
\end{aligned}
\]
The right-hand side is integrable by
Assumption~\ref{ass:stochastic_basis}, Lemma~\ref{lem:closed_loop_moment},
and $q\le p/2$.
Dominated convergence therefore gives
\[
\begin{aligned}
&\int_t^{\tau_n}
\ell(s,X_s^\alpha,A_{s-}^\alpha,\mu_{s-})\,ds
+R_n\longrightarrow
\int_t^T
\ell(s,X_s^\alpha,A_{s-}^\alpha,\mu_{s-})\,ds
+g(X_T^\alpha,\mu_T)
\quad\text{in }L^1.
\end{aligned}
\]
Taking conditional expectations with respect to
$\cF_t^0$ in \eqref{eq:iterate} and passing to
the limit yields
\[
\widehat Q(t,x,a)
\le J^{\mu,\kappa}(t,x,a;\alpha),
\]
since $\widehat Q(t,x,a)$ is
$\cF_t^0$-measurable.

For $\alpha=\alpha^{\kappa,*}$,
Lemma~\ref{lem:minimizing_selectors}
and \eqref{eq:jump_identity} give
\[
\widehat Q(\tau_j,X_{\tau_j}^{\alpha},
A_{\tau_j}^{\alpha})
=
\widehat V^{arr}(\tau_j,X_{\tau_j}^{\alpha})
\]
at every arrival $t<\tau_j<T$.
Thus equality holds at each step of the
iteration, and the same limiting argument gives
\[
\widehat Q(t,x,a)
=J^{\mu,\kappa}(t,x,a;\alpha^{\kappa,*}).
\]
Together with the lower bound for arbitrary
$\alpha$, this proves
$\widehat Q(t,x,a)=Q^\kappa(t,x,a)$.

\end{proof}

The verification result also applies to a random initial state
$X_0\in L^p(\Omega;\R^d)$ with the initial law of
Section~\ref{sec:model}.
For $\alpha\in\mathcal A_{0,a_0}^{\kappa}$, let
$(X^\alpha,A^\alpha)$ be the state--action pair
generated from $(X_0,a_0)$ under the prescribed flow $\mu$.
Applying Corollary~\ref{cor:onestep_random_action} at time zero
and repeating the argument of
Theorem~\ref{thm:verification} gives
\[
\E\left[\int_0^T\ell(s,X_s^\alpha,A_{s-}^\alpha,\mu_{s-})\,ds+g(X_T^\alpha,\mu_T)\,\middle|\,\cF_0^0\right]\ge\E\left[\widehat Q(0,X_0,a_0)\,\middle|\,\cF_0^0\right],
\]
with equality for $\alpha^{\kappa,*}$.

This optimality property for a prescribed initial law
will be used in the definition of mean field equilibrium.

\section{Conditional laws and mean field consistency}
\label{sec:consistency}
The verification result in Section~\ref{sec:verification}
characterizes optimal feedbacks for a prescribed population flow.
We now formulate mean field equilibrium by imposing consistency
between the prescribed flow and the conditional state law
generated by an optimal feedback.

Fix the initial law $\mu_0$ and the initial action $a_0$ as in
Section~\ref{sec:model}.
For an admissible prescribed flow $\mu$ and an admissible feedback
$\alpha$ under convention $\kappa\in\{pre,post\}$, let
$(X^\alpha,A^\alpha)$ be the state--action pair generated from
$(X_0,a_0)$ under $\mu$.

The cost associated with the prescribed initial law is
\[
\mathcal J^{\mu,\kappa}(\alpha)
:=
\E\left[
\int_0^T
\ell(s,X_s^\alpha,A_{s-}^\alpha,\mu_{s-})\,ds
+g(X_T^\alpha,\mu_T)
\,\middle|\,\cF_0^0
\right].
\]
We say that $\alpha$ is optimal for $\mu$ under convention $\kappa$
if
\[
\mathcal J^{\mu,\kappa}(\alpha)
\le \mathcal J^{\mu,\kappa}(\beta)
\qquad\text{a.s.}
\]
for every admissible feedback $\beta$ under the same convention.

In the following definition, admissibility refers to the
conditions of the control problem under consideration.
In particular, the definition also applies to the
linear--quadratic setting with its own admissibility conditions.

\begin{definition}[Mean field equilibrium]\label{def:equilibrium}
An equilibrium under convention $\kappa\in\{pre,post\}$
is a triple $(\mu,\alpha,X)$ consisting of an admissible
prescribed flow $\mu$, an admissible feedback $\alpha$,
and the state process $X$ generated by $\alpha$ under $\mu$,
such that:

\begin{enumerate}[label=(\roman*),ref=\roman*,leftmargin=*]

    \item\label{cond:mfe_optimality}
    \emph{Optimality.}
    The feedback $\alpha$ is optimal for $\mu$ under
    convention $\kappa$.

    \item\label{cond:mfe_consistency}
    \emph{Consistency.}
    \begin{equation}\label{eq:equilibrium_consistency}
    \mu_t=\Law(X_t\mid\cF_t^0),
    \qquad 0\le t\le T.
    \end{equation}

\end{enumerate}
In \eqref{eq:equilibrium_consistency}, we use a weakly
continuous version of the conditional state law, and the
equality holds almost surely, simultaneously for all
$t\in[0,T]$.
\end{definition}
Since the action remains constant between Poisson arrivals,
the state alone does not determine the population dynamics.
We therefore track the conditional joint law of the state
and the held action.

For a prescribed flow $\mu$ and a feedback $\alpha$,
define
\[
p_t^\alpha:=\Law\bigl((X_t^\alpha,A_t^\alpha)\mid\cF_t^0\bigr),\qquad
\mu_t^\alpha:=\Law\bigl(X_t^\alpha\mid\cF_t^0\bigr).
\]
Then $\mu_t^\alpha=p_t^\alpha(\cdot,U)$ and
\[
p_0^\alpha=p_0:=\mu_0\otimes\delta_{a_0}.
\]
The flow $\mu$ is prescribed in the individual control problem,
whereas $\mu^\alpha$ is generated by the feedback $\alpha$.
The consistency condition requires $\mu=\mu^\alpha$.

On $\{\tau_j\le T\}$, define the conditional joint law
immediately before the arrival by
\begin{equation}\label{eq:prearrival_joint_law}
p_j^{\alpha,-}
:=
\Law\bigl((X_{\tau_j-}^\alpha,A_{\tau_j-}^\alpha)
\mid\cF_{\tau_j-}^0\bigr).
\end{equation}
At the arrival, $p_{\tau_j}^\alpha$ and $\mu_{\tau_j}^\alpha$
denote the corresponding conditional laws given $\cF_{\tau_j}^0$. The state remains continuous, while the action is reset to
$\alpha_{\tau_j}(X_{\tau_j}^\alpha)$.
Consequently,
\begin{equation}\label{eq:jumpcond}
p_{\tau_j}^\alpha(dx,da)
=
\mu_{\tau_j}^\alpha(dx)\,
\delta_{\alpha_{\tau_j}(x)}(da),
\qquad \tau_j\le T.
\end{equation}

We equip $\mathcal P(\R^d\times U)$ and $\mathcal P(\R^d)$
with the topology of weak convergence.
A weakly c\`adl\`ag version of $p^\alpha$ is a modification
whose sample paths are c\`adl\`ag in this topology.

\begin{proposition}[Conditional forward equation]
\label{prop:conditional_forward}
Suppose Assumptions~\ref{ass:common_regularity}--\ref{ass:coefficients}
hold and $X_0\in L^p(\Omega;\R^d)$.
For each $\kappa\in\{pre,post\}$ and every
$\alpha\in\mathcal A_{0,a_0}^{\kappa}$, the conditional
joint law $p^\alpha$ admits a weakly c\`adl\`ag version,
whose state marginal $\mu^\alpha$ is continuous
in the $p$-Wasserstein topology and satisfies
Assumption~\ref{ass:stochastic_basis}.

For every $\varphi\in C_b(\R^d\times U)$ with
$D_x\varphi,D_x^2\varphi\in C_b(\R^d\times U)$,
the following equation holds almost surely,
simultaneously for all $t\in[0,T]$:
\begin{equation}\label{eq:FWDweak}
\begin{aligned}
\ip{p_t^\alpha}{\varphi}
={}&\ip{p_0}{\varphi}
+\int_0^t
\ip{p_s^\alpha}
{\mathcal L_s^{\cdot,\mu_{s-}}\varphi}\,ds+\sum_{j:\tau_j\le t}
\left[
\int_{\R^d}
\varphi(x,\alpha_{\tau_j}(x))\,
\mu_{\tau_j}^\alpha(dx)
-\ip{p_j^{\alpha,-}}{\varphi}
\right].
\end{aligned}
\end{equation}
Here $\mathcal L_s^{\cdot,\mu_{s-}}$ acts on the
state variable of $\varphi$, with the action variable fixed.
\end{proposition}

The proof is given in Appendix~\ref{app:conditional_forward}.
Equation~\eqref{eq:FWDweak} describes the continuous evolution
of the joint state-control law between arrivals and its jumps due to
action resets. Its state marginal remains continuous.

At equilibrium, the feedback is optimal for the prescribed
flow $\mu$, and the state marginal of the resulting joint law
must coincide with $\mu$.

\section{Mean field equilibria and monotonicity}\label{sec:tarski}
We establish monotonicity of optimal responses under suitable
conditions on the dynamics and costs, and use the Knaster--Tarski
theorem to obtain least and greatest mean field equilibria. The main step is to compare the actions chosen at Poisson
arrivals. Once the minimizing actions can be ordered,
comparison of the state dynamics between arrivals yields
monotone responses to the prescribed population flow.

The existence result is conditional on the solvability of the
backward equation for each prescribed flow and on the invariance
of a complete lattice of state processes.
In Section~\ref{sec:tarski_example}, we give an example in which
these conditions are verified and construct an equilibrium
explicitly.

\subsection{Assumptions and ordered arrival values}

Throughout this section, we work in the compact-action setting
of Section~\ref{sec:verification}.
Suppose Assumptions~\ref{ass:common_regularity}
and~\ref{ass:coefficients} hold.
Let $\mathfrak M$ be a class of admissible prescribed flows,
each satisfying Assumption~\ref{ass:stochastic_basis}.
We use $\mu,\nu$ for flows and $m,n$ for individual probability
measures.

The vector order is coordinate-wise, with
$(u\wedge v)_i=\min\{u_i,v_i\}$ and
$(u\vee v)_i=\max\{u_i,v_i\}$. For $m,n\in\cP_p(\R^d)$, set
\begin{equation}\label{eq:stochastic_order}
 m\st n
 \quad\Longleftrightarrow\quad
 \int\varphi\,dm\le\int\varphi\,dn
 \quad\text{for every bounded increasing Borel }\varphi:\R^d\to\R.
\end{equation}
For two prescribed flows $\mu,\nu$, write $\mu\st\nu$ if
\[
\mathbb P\bigl(\mu_t\st\nu_t
\text{ for all }t\in[0,T]\bigr)=1.
\]
For two processes $M,\bar M$, write $M\le\bar M$ if
$M_t\le\bar M_t$ almost surely for every deterministic
$t\in[0,T]$.

\begin{tass}[Action lattice]\label{ass:tarski_action}
The action space $U$ is a sublattice of $\R^{d_0}$:
\[
a,b\in U
\quad\Longrightarrow\quad
a\wedge b,\ a\vee b\in U.
\]
\end{tass}

\begin{tass}[Existence of candidate solutions]
\label{ass:tarski_candidates}
For every $\mu\in\mathfrak M$, there exists a pair
$(\widehat Q^\mu,\widehat Z^\mu)$ satisfying
Assumption~\ref{ass:candidate_field}.
\end{tass}

For each $\mu\in\mathfrak M$, fix such a pair.
By Theorem~\ref{thm:verification},
\begin{equation}\label{eq:verified_value}
\widehat Q^\mu=Q^{\mu,\mathrm{pre}}=Q^{\mu,\mathrm{post}},
\end{equation}
where the dependence on $\mu$ is made explicit.
The equality holds almost surely for each fixed
$(t,x,a)$, and we use $\widehat Q^\mu$ as a common
version of the two value fields.

For convenience, denote the arrival objective in
\eqref{eq:Qarr} by
\begin{equation}\label{eq:arrival_objective}
F^\mu(t,\omega,x,a)
:=
\widehat Q^\mu(t-,\omega,x,a)
+\widehat Z^\mu(t,\omega,x,a).
\end{equation}
By \eqref{eq:jump_identity}, almost surely at every
Poisson arrival and simultaneously for all $(x,a)$,
\begin{equation}\label{eq:arrival_identification}
F^\mu(\tau_j,x,a)=\widehat Q^\mu(\tau_j,x,a),
\qquad \tau_j\le T.
\end{equation}
Its minimum over $U$ is denoted by
$\widehat V^{arr,\mu}(t,x)$, as in \eqref{eq:Varr}.

\begin{tass}[Dynamics and cost order]\label{ass:tarski_structure}
The dynamics and costs satisfy the following conditions.
\begin{enumerate}[label=(\roman*),ref=\roman*,leftmargin=*]
\item\label{cond:tarski_dynamics} \emph{Dynamics.}
The drift and diffusion coefficients have the form
\begin{equation}\label{eq:primitive_dynamics}
\begin{aligned}
b(t,x,a,m)&=B_t x+C_t a+\beta(t,m),\quad \sigma(t,x,a,m)=\Sigma_t.
\end{aligned}
\end{equation}
Here
\[
B_t\in\R^{d\times d},\qquad
C_t\in\R^{d\times d_0},\qquad
\Sigma_t\in\R^{d\times d}
\]
are bounded measurable deterministic matrix-valued functions,
with
\[
(B_t)_{ij}\ge0\quad(i\ne j),\qquad
(C_t)_{ik}\ge0
\]
for almost every $t\in[0,T]$. Moreover, there exists a deterministic Lebesgue-null set
$N_\beta\subset[0,T]$ such that, for every
$t\notin N_\beta$ and every $m,n\in\cP_p(\R^d)$,
\[
m\st n
\quad\Longrightarrow\quad
\beta(t,m)\le\beta(t,n)
\]
coordinatewise.

\item\label{cond:tarski_action_cost} \emph{Running action cost.} The running cost can be separated as
\begin{equation}\label{eq:primitive_cost_split}
\ell(t,x,a,m)=r(t,a)+f(t,x,m).
\end{equation}
For every $t$ and $a,b\in U$,
require
\begin{equation}\label{eq:primitive_action_submodularity}
r(t,a\wedge b)+r(t,a\vee b)\le r(t,a)+r(t,b).
\end{equation}

\item\label{cond:tarski_state_cost} \emph{Running state cost and terminal cost.}
The following two conditions apply both to $H_m(x)=f(t,x,m)$, for
each $t\in[0,T]$, and to $H_m(x)=g(x,m)$.
For all $x,y\in\R^d$ and $m,n\in\cP_p(\R^d)$ with $x\le y$ and $m\st n$,
require the state--measure decreasing-differences condition
\begin{equation}\label{eq:marginal}
H_n(y)-H_n(x)\le H_m(y)-H_m(x),
\qquad x\le y,\quad m\st n.
\end{equation}
Also require, for every $m\in\cP_p(\R^d)$ and $z,w,u\in\R^d$
with $z\le w$ and $u\ge0$:
\[
H_m(w+u)-H_m(w)\le H_m(z+u)-H_m(z),
\qquad z\le w,\quad u\ge0.
\]
\end{enumerate}
\end{tass}
Condition~\textup{(\ref{cond:tarski_dynamics})} ensures
that the state dynamics preserve the order of initial states,
actions, and prescribed flows.
Conditions~\textup{(\ref{cond:tarski_action_cost})}
and~\textup{(\ref{cond:tarski_state_cost})}
allow us to compare the costs of the meet and join
of two action processes.
\begin{lemma}[Order preservation of state]
\label{lem:primitive_comparison}
Under Assumption~\ref{ass:tarski_structure}\textup{(\ref{cond:tarski_dynamics})},
let $\tau\le T$ be an $\mathbb F^0$-stopping time and fix admissible prescribed flows $\mu\st\nu$. Let
$\xi,\bar\xi\in L^0(\Omega,\mathcal F_\tau;\R^d)$ satisfy
$\xi\le\bar\xi$ almost surely, and let $A,\bar A$ be bounded,
$\mathbb F$-adapted, c\`adl\`ag, $U$-valued action processes held between
arrivals, with $A_t\le\bar A_t$ simultaneously on $[\tau,T]$ almost surely.
For the states driven by the same Wiener process,
\begin{equation}\label{eq:global_order_comparison}
\mathbb P\!\left(
X_t^{\tau,\xi,A,\mu}\le X_t^{\tau,\bar\xi,\bar A,\nu}
\text{ for all }t\in[\tau,T]
\right)=1.
\end{equation}
In particular, if $a,b\in L^0(\Omega,\mathcal F_\tau;U)$ with
$a\le b$ are held until
\[
\theta_\tau:=\inf\{s>\tau:\Delta N_s=1\}\wedge T,
\]
then
\begin{equation}\label{eq:frozen_comparison}
\mathbb P\!\left(
X_s^{\tau,\xi,a,\mu}
\le
X_s^{\tau,\bar\xi,b,\nu}
\ \text{for all }s\in[\tau,\theta_\tau]
\right)=1.
\end{equation}
\end{lemma}

\begin{proof}
For $0\le s\le t\le T$, let $\Gamma(t,s)$ be the
fundamental matrix of $B$, satisfying
\[
\partial_t\Gamma(t,s)=B_t\Gamma(t,s)
\quad\text{for a.e. }t\ge s,
\qquad \Gamma(s,s)=I.
\]
Since $B_t$ is bounded and has nonnegative off-diagonal
entries for almost every $t$, we can choose $c\ge0$ such
that $B_t+cI$ is entrywise nonnegative for almost every $t$.
The Peano--Baker series for the shifted system then has
nonnegative terms, yielding
\[
\Gamma(t,s)
=e^{-c(t-s)}\Gamma_{B+cI}(t,s)
\ge0
\]
componentwise.

Set $D_t=X_t^{\tau,\bar\xi,\bar A,\nu}-X_t^{\tau,\xi,A,\mu}$.
Variation
of constants gives
\[
\begin{aligned}
D_t={}&\Gamma(t,\tau)(\bar\xi-\xi)+\int_\tau^t\Gamma(t,s)
\bigl[C_s(\bar A_{s-}-A_{s-})
 +\beta(s,\nu_{s-})-\beta(s,\mu_{s-})\bigr]ds.
\end{aligned}
\]

The integral is finite by the growth and moment bounds.
Since $\mu\st\nu$, the c\`adl\`ag property and
closedness of stochastic order imply
$\mu_{s-}\st\nu_{s-}$ for all $s>0$,
almost surely.
By Assumption~\ref{ass:tarski_structure}%
\textup{(\ref{cond:tarski_dynamics})},
\[
\beta(s,\nu_{s-})-\beta(s,\mu_{s-})\ge0
\quad\text{for a.e. }s.
\]
Together with $C_s\ge0$,
$\bar A_{s-}-A_{s-}\ge0$, and
$\Gamma(t,s)\ge0$, this yields
$D_t\ge0$ for all $t\in[\tau,T]$,
almost surely. Then
\eqref{eq:frozen_comparison} follows by
taking the actions constant until
$\theta_\tau$.
\end{proof}

For two adapted action processes $A,\bar A$ with the same
initial state $\xi$ and prescribed flow $\mu$,
the dynamics in \eqref{eq:primitive_dynamics} give
\[
X_t^{\tau,\xi,A,\mu}
-X_t^{\tau,\xi,\bar A,\mu}
=
\bigl(\mathcal K_\tau(A-\bar A)\bigr)_t,
\]
where
\begin{equation}\label{eq:positive_response}
(\mathcal K_\tau H)_t
:=
\int_\tau^t \Gamma(t,s)C_sH_{s-}\,ds.
\end{equation}
Since $\Gamma(t,s)C_s\ge0$,
the operator $\mathcal K_\tau$ is linear,
positive, and independent of $\xi$ and $\mu$.

The meet and join of two executed action processes need not be
generated by feedbacks of their own states.
To compare their costs, we extend the verification argument
to adapted action processes held between arrivals.

\begin{lemma}[Verification inequality for adapted action processes]
\label{lem:executed_plan_verification}
Fix $\mu\in\mathfrak M$ and a pair $(\widehat Q^\mu,\widehat Z^\mu)$ satisfying Assumption~\ref{ass:candidate_field}.
Let $\tau\le T$ be an $\mathbb F^0$-stopping time,
$\xi\in L^p(\Omega,\mathcal F_\tau;\R^d)$,
and let $A$ be an $\mathbb F$-adapted c\`adl\`ag $U$-valued action process held between
arrivals on $[\tau,T]$, with $A_\tau$ measurable for $\mathcal F_\tau$.
For $X=X^{\tau,\xi,A,\mu}$, define the cost conditional on $\mathcal F_\tau$:
\begin{equation}\label{eq:plan_cost}
\mathcal J_\tau^\mu(\xi;A)
:=
\E\left[
\left.
\int_\tau^T
\ell(s,X_s,A_{s-},\mu_{s-})\,ds
+g(X_T,\mu_T)
\,\right|\,\mathcal F_\tau
\right].
\end{equation}
Let $\rho_0=\tau$, $\rho_{k+1}=\inf\{s>\rho_k:\Delta N_s=1\}\wedge T$,
and, for $k\ge1$, set
\[
S_k:=
\mathbf1_{\{\rho_k<T\}}
\left[
F^\mu(\rho_k,X_{\rho_k},A_{\rho_k})
-\min_{u\in U}F^\mu(\rho_k,X_{\rho_k},u)
\right]\ge0.
\]
The cost is finite, $\sum_{k\ge1}S_k\in L^1$, and
\begin{equation}\label{eq:plan_gap}
\mathcal J_\tau^\mu(\xi;A)
-\widehat Q^\mu(\tau,\xi,A_\tau)
=
\E\left[
\left.
\sum_{k\ge1}S_k
\,\right|\,\mathcal F_\tau
\right]\geq 0.
\end{equation}
In particular, $\widehat Q^\mu(\tau,\xi,A_\tau)
\le\mathcal J_\tau^\mu(\xi;A)$, with equality if and only if
every active reset after $\tau$ minimizes the arrival objective, almost surely.
\end{lemma}
The proof is in Appendix~\ref{app:executed_plan_proof}.

\begin{proposition}[Ordered arrival values]\label{prop:ordered_arrival}
Under Assumptions~\ref{ass:tarski_action}--
\ref{ass:tarski_structure}, for each fixed
$\mu,\nu\in\mathfrak M$ with $\mu\st\nu$,
there exists an $\mathbb F^0$-predictable set
$G^{\mu,\nu}\subset\Omega\times[0,T)$ of full
$\mathbb P\otimes dt$ measure such that
\begin{equation}\label{eq:arrival_exchange}
F^\mu(t,x,a\wedge b)+F^\nu(t,y,a\vee b)
\le F^\mu(t,x,a)+F^\nu(t,y,b)
\end{equation}
for all $(\omega,t)\in G^{\mu,\nu}$,
$x\le y$, and $a,b\in U$.
Moreover,
\[
\mathbb P\bigl((\omega,\tau_j)\in G^{\mu,\nu}
\text{ for every }j\text{ with }\tau_j<T\bigr)=1.
\]
\end{proposition}

\begin{proof}
Fix $\mu\st\nu$, $x\le y$, and $a,b\in U$.
For a fixed $j\ge1$, set $\tau:=\tau_j\wedge T$.

Let $A$ and $\bar A$ be the action processes generated
by the minimizing feedbacks of
Lemma~\ref{lem:minimizing_selectors}
when restarted at $\tau$ from $(x,a)$ under $\mu$
and $(y,b)$ under $\nu$, respectively.
By Lemma~\ref{lem:executed_plan_verification},
these processes attain the corresponding candidate values.
Set
\[
D=A\wedge\bar A,\qquad E=A\vee\bar A.
\]
Both are adapted, $U$-valued plans held between
arrivals, with $D_\tau=a\wedge b$ and
$E_\tau=a\vee b$.

Write
\[
Z_s=X_s^{\tau,x,D,\mu},\qquad
\bar Z_s=X_s^{\tau,y,\bar A,\nu}.
\]
Since $D\le\bar A$, Lemma~\ref{lem:primitive_comparison}
gives
\[
Z_s\le\bar Z_s,\qquad s\in[\tau,T],
\quad\text{a.s.}
\]
Moreover, $E-\bar A=A-D\ge0$. By the linear response formula \eqref{eq:positive_response},
\[
\begin{aligned}
X_s^{\tau,x,A,\mu}-Z_s
&=(\mathcal K_\tau(A-D))_s=(\mathcal K_\tau(E-\bar A))_s=X_s^{\tau,y,E,\nu}-\bar Z_s
\ge0.
\end{aligned}
\]
Denote this common increment by $\Delta_s$.

For $H_m=f(s,\cdot,m)$ or $H_m=g(\cdot,m)$,
the state-cost conditions in
Assumption~\ref{ass:tarski_structure}
\textup{(\ref{cond:tarski_state_cost})} yield
\[
H_n(\bar Z_s+\Delta_s)-H_n(\bar Z_s)\le H_m(\bar Z_s+\Delta_s)-H_m(\bar Z_s)\le H_m(Z_s+\Delta_s)-H_m(Z_s),
\]
whenever $m\st n$, using the corresponding
population measures for the running and terminal
costs. Together with
\eqref{eq:primitive_action_submodularity}, this
gives, after integration and conditioning on
$\mathcal F_\tau$,
\begin{equation}\label{eq:cost_exchange}
\mathcal J^\mu_\tau(x;D)
 +\mathcal J^\nu_\tau(y;E)\le
 \mathcal J^\mu_\tau(x;A)
 +\mathcal J^\nu_\tau(y;\bar A).
\end{equation}

The executed-plan verification lemma applies to
$D,E$, even though they need not be feedbacks of
their own states. Since $A,\bar A$ are optimal,
Lemma~\ref{lem:executed_plan_verification}
and \eqref{eq:arrival_identification} give
\[
\begin{aligned}
F^\mu(\tau,x,a\wedge b)
 +F^\nu(\tau,y,a\vee b)&\le
 \mathcal J^\mu_\tau(x;D)
 +\mathcal J^\nu_\tau(y;E)\le
 \mathcal J^\mu_\tau(x;A)
 +\mathcal J^\nu_\tau(y;\bar A)\\
&=
 F^\mu(\tau,x,a)+F^\nu(\tau,y,b),
\end{aligned}
\]
almost surely on $\{\tau_j<T\}$.

So far, \eqref{eq:arrival_exchange} holds at every
Poisson arrival almost surely for each fixed $(x,y,a,b)$.
Choose a countable dense subset $\mathcal D$ of
\[
\{(x,y,a,b):x\le y,\ a,b\in U\}.
\]
Let $G^{\mu,\nu}\subset\Omega\times[0,T)$ be the set
where \eqref{eq:arrival_exchange} holds for every
tuple in $\mathcal D$.
The predictability of the arrival fields and countability
of $\mathcal D$ imply that $G^{\mu,\nu}$ is predictable.

By continuity of $F^\mu$ and $F^\nu$ in $(x,a)$,
\eqref{eq:arrival_exchange} extends to all
$x\le y$ and $a,b\in U$ on $G^{\mu,\nu}$.
Moreover, since both $\mathcal D$ and the sequence of
arrival times are countable, almost surely
$(\omega,\tau_j)\in G^{\mu,\nu}$ for every $\tau_j<T$.

Applying the Poisson compensator identity to the indicator
of the predictable complement of $G^{\mu,\nu}$ gives
\[0=\E\left[\sum_{j:\tau_j<T}
\1_{\{(\omega,\tau_j)\notin G^{\mu,\nu}\}}
\right]=
\lambda\E\int_0^T
\1_{\{(\omega,t)\notin G^{\mu,\nu}\}}\,dt.
\]
Since $\lambda>0$, the complement of $G^{\mu,\nu}$
has zero $\mathbb P\otimes dt$ measure.
\end{proof}

\subsection{Extremal selectors and response maps}
The comparison in Proposition~\ref{prop:ordered_arrival}
allows us to choose the least and greatest minimizing actions
in a way that is monotone in both the state and the prescribed
flow.
We use these selectors to construct extremal optimal responses.

\Needspace{8\baselineskip}
\begin{lemma}[Extremal arrival minimizers]\label{lem:minimizers}
Suppose Assumptions~\ref{ass:tarski_action}--\ref{ass:tarski_structure} hold. For every $\mu\in\mathfrak M${, on $G^{\mu,\mu}$, simultaneously for all $x$},
\[
K^\mu(t,\omega,x)
:=
\arg\min_{a\in U}F^\mu(t,\omega,x,a)
\]
is a nonempty compact sublattice of $U$. Hence it admits a least and a
greatest element,
\[
\underline\alpha_t^\mu(x)
:=
\min K^\mu(t,x),
\qquad
\overline\alpha_t^\mu(x)
:=
\max K^\mu(t,x).
\]
These selectors admit jointly
$\mathcal P(\mathbb F^0)\otimes\mathcal B(\mathbb R^d)$-measurable
versions. Moreover, {for each fixed ordered flow pair, on
$G^{\mu,\nu}\cap G^{\mu,\mu}\cap G^{\nu,\nu}$},
\[
\mu\preceq_{\rm st}\nu,\qquad x\le y
\]
implies
\[
\underline\alpha_t^\mu(x)
\le
\underline\alpha_t^\nu(y),
\qquad
\overline\alpha_t^\mu(x)
\le
\overline\alpha_t^\nu(y).
\]
\end{lemma}

\begin{proof}[Proof of Lemma~\ref{lem:minimizers}]
Fix $(\omega,t)\in G^{\mu,\mu}$ and $x$. Compactness of $U$ and
continuity of $F^\mu$ make $K^\mu(t,x)$ nonempty and compact.
For $a,b\in K^\mu(t,x)$, Proposition~\ref{prop:ordered_arrival} gives
\[
\begin{aligned}
2\widehat V^{arr,\mu}(t,x)
&\le F^\mu(t,x,a\wedge b)+F^\mu(t,x,a\vee b)\\
&\le F^\mu(t,x,a)+F^\mu(t,x,b)
=2\widehat V^{arr,\mu}(t,x).
\end{aligned}
\]
Thus $a\wedge b,a\vee b\in K^\mu(t,x)$.
For each coordinate $i$, choose $u^{(i)},v^{(i)}\in K^\mu(t,x)$
minimizing and maximizing that coordinate. Closure under finite meets
and joins gives
\[
\underline\alpha_t^\mu(x)=\bigwedge_{i=1}^{d_0}u^{(i)},\qquad
\overline\alpha_t^\mu(x)=\bigvee_{i=1}^{d_0}v^{(i)}.
\]
Their $i$th coordinates are respectively the coordinate minimum and
maximum over $K^\mu(t,x)$, so they are its least and greatest elements.

Now fix $\mu\st\nu$, $x\le y$, and work on
$G^{\mu,\nu}\cap G^{\mu,\mu}\cap G^{\nu,\nu}$.
For $a\in K^\mu(t,x)$ and $b\in K^\nu(t,y)$,
\eqref{eq:arrival_exchange} implies
\[
a\wedge b\in K^\mu(t,x),\qquad a\vee b\in K^\nu(t,y).
\]
Choosing both least elements gives $a\le a\wedge b\le a$, hence
$a\le b$. Choosing both greatest elements gives
$b\le a\vee b\le b$, again $a\le b$. These are the two selector
monotonicity statements.

The measurable minimum theorem makes $K^\mu$ a measurable compact-valued
correspondence. Its least and greatest elements are uniquely determined:
they uniquely minimize and maximize the coordinate sum over $K^\mu(t,x)$,
respectively,
\[
\underline\alpha_t^\mu(x)
=\operatorname*{arg\,min}_{a\in K^\mu(t,x)}\sum_i a_i,
\qquad
\overline\alpha_t^\mu(x)
=\operatorname*{arg\,max}_{a\in K^\mu(t,x)}\sum_i a_i.
\]
The measurable minimum and maximum theorems give jointly predictable
versions on $G^{\mu,\mu}$. Extend them by a minimizing selector on its
predictable complement. They minimize everywhere and retain the stated
extremality and order properties on the specified sets.
\end{proof}

The proof uses the lattice comparison of Topkis~\cite{Topkis1978}.

\paragraph{Extremal closed-loop responses.}
Fix $X_0=x_0\in\R^d$ and $A_0=a_0\in U$.
Use the same Wiener process and Poisson clock for all responses. For $\mu\in\mathfrak M$,
define the predictable pre-jump representatives
\begin{equation}\label{eq:extreme_selectors}
\alpha^{\mu,-,\mathrm{pre}}:=\underline\alpha^\mu,
\qquad
\alpha^{\mu,+,\mathrm{pre}}:=\overline\alpha^\mu.
\end{equation}
For $\varepsilon\in\{-,+\}$, construct $\alpha^{\mu,\varepsilon,\mathrm{post}}$ from $\alpha^{\mu,\varepsilon,\mathrm{pre}}$ as in Lemma~\ref{lem:minimizing_selectors}.
Since the two feedbacks agree at every arrival, they generate the same executed action process:
\begin{equation}\label{eq:extreme_actions}
A_t^{\mu,\varepsilon}
=
a_0\mathbf 1_{\{t<\tau_1\}}
+
\sum_{j\ge1}
\alpha_{\tau_j}^{\mu,\varepsilon,\mathrm{pre}}
\bigl(X_{\tau_j}^{\mu,\varepsilon}\bigr)
\mathbf 1_{\{\tau_j\le t<\tau_{j+1}\}},\qquad 0\le t\le T.
\end{equation}
The corresponding state is
\begin{equation}\label{eq:extreme_states}
X^{\mu,\varepsilon}
:=
X^{\mu,A^{\mu,\varepsilon}}
=X^{0,x_0,a_0,\alpha^{\mu,\varepsilon,\kappa}},
\qquad \kappa\in\{\mathrm{pre},\mathrm{post}\}.
\end{equation}
Here $X^{\mu,A}$ solves~\eqref{eq:SDE} from $x_0$ with flow $\mu$
and action $A$; Lemma~\ref{lem:closed_loop_moment} gives the common state.

An equilibrium state must be an optimal response to its own
conditional law. We therefore seek a fixed point of the response
$M\mapsto X^{p(M),\pm}$. The next assumption gives a complete
lattice on which these responses act.

\begin{tass}[Invariant complete state-process lattice]
\label{ass:tarski_lattice}
There exists a nonempty complete lattice $(\mathcal L,\le)$
of modification-equivalence classes of adapted, progressively
measurable $\R^d$-valued processes, satisfying the following
conditions.

\begin{enumerate}[label=(\roman*),ref=\roman*,leftmargin=*]

    \item \emph{Conditional-law admissibility.}
    For every $M\in\mathcal L$, the conditional law flow
    \begin{equation}\label{eq:projection}
    p(M)_t:=\Law(M_t\mid\cF_t^0)
    \end{equation}
    admits a version belonging to $\mathfrak M$.

    \item \emph{Invariance.}
    For every $M\in\mathcal L$,
    \[
    X^{p(M),-},\ X^{p(M),+}\in\mathcal L.
    \]

\end{enumerate}
\end{tass}

For $M\in\mathcal L$, define
\begin{equation}\label{eq:response_maps}
R^-(M):=X^{p(M),-},
\qquad
R^+(M):=X^{p(M),+}.
\end{equation}

We identify prescribed c\`adl\`ag flows up to indistinguishability
and fix the candidate fields and extremal selectors for each
such flow.

If $M$ and $\bar M$ are modifications of one another,
the c\`adl\`ag versions of $p(M)$ and $p(\bar M)$
are indistinguishable.
The corresponding responses therefore agree by
pathwise uniqueness.
Together with Assumption~\ref{ass:tarski_lattice},
this makes $R^\pm$ well-defined self-maps of $\mathcal L$.

\begin{lemma}[Poisson monotone response]\label{lem:response}
Under Assumptions~\ref{ass:tarski_action}--\ref{ass:tarski_structure}, for every $\mu\in\mathfrak M$, $\varepsilon\in\{-,+\}$,
and $\kappa\in\{\mathrm{pre},\mathrm{post}\}$, the feedback
$\alpha^{\mu,\varepsilon,\kappa}\in\mathcal A_{0,a_0}^{\kappa}$ generates
the common executed pair $(X^{\mu,\varepsilon},A^{\mu,\varepsilon})$ and
is optimal for $\mu$ under convention $\kappa$. For each
$\varepsilon\in\{-,+\}$,
\begin{equation}\label{eq:response_order}
\mu\st\nu
\quad\Longrightarrow\quad
\mathbb P\!\left(
X_t^{\mu,\varepsilon}
\le
X_t^{\nu,\varepsilon}
\ \text{for all }t\in[0,T]
\right)=1.
\end{equation}
\end{lemma}

\begin{proof}[Proof of Lemma~\ref{lem:response}]
Lemma~\ref{lem:minimizers} provides predictable
minimizing selectors, and the construction in
Lemma~\ref{lem:minimizing_selectors} gives the corresponding
post-jump feedbacks.
Lemma~\ref{lem:closed_loop_moment} ensures admissibility.
Since these feedbacks minimize the arrival objective at
every executed reset, the equality case of
Lemma~\ref{lem:executed_plan_verification} gives optimality
under both conventions.

Fix $\mu\st\nu$ and $\varepsilon\in\{-,+\}$; put
$\rho_j=\tau_j\wedge T$. Both systems start at $(x_0,a_0)$.
The frozen comparison~\eqref{eq:frozen_comparison} gives
$X_t^{\mu,\varepsilon}\le X_t^{\nu,\varepsilon}$ on $[0,\rho_1]$.
At an active arrival, ordered states imply ordered resets:
\[
X_{\rho_j}^{\mu,\varepsilon}\le X_{\rho_j}^{\nu,\varepsilon}
\quad\Longrightarrow\quad
\alpha_{\rho_j}^{\mu,\varepsilon,pre}(X_{\rho_j}^{\mu,\varepsilon})
\le\alpha_{\rho_j}^{\nu,\varepsilon,pre}(X_{\rho_j}^{\nu,\varepsilon}),
\]
by Lemma~\ref{lem:minimizers}. The predictable comparison sets contain
every active arrival almost surely, so this implication applies at each
indexed arrival. Since the actions remain constant until $\rho_{j+1}$,
another application of~\eqref{eq:frozen_comparison} preserves state
order on $[\rho_j,\rho_{j+1}]$. A countable intersection of these
probability-one events, together with $N_T<\infty$, covers the whole
horizon and proves~\eqref{eq:response_order}.
\end{proof}

\begin{lemma}[Conditional-law order]\label{lem:projection}
For $M,\bar M\in\mathcal L$,
\[
M\le\bar M
\quad\Longrightarrow\quad
p(M)\st p(\bar M).
\]
\end{lemma}

\begin{proof}[Proof of Lemma~\ref{lem:projection}]
At each fixed $t$, the conditional coupling
$\Law((M_t,\bar M_t)\mid\mathcal F_t^0)$ is supported on $\{x\le y\}$,
so $p(M)_t\st p(\bar M)_t$ almost surely. Apply this on a countable dense
time set and at $T$. The prescribed c\`adl\`ag versions and weak closedness
of stochastic order extend it to all times on one probability-one event.
\end{proof}

To compare all equilibria with the extremal responses, we use the
fact that every optimal feedback minimizes at each executed reset.

\begin{lemma}[Optimal actions at Poisson arrivals]\label{lem:optimal-trace}
Suppose Assumption~\ref{ass:tarski_candidates} holds
and fix $\mu\in\mathfrak M$. Let
$\alpha\in\mathcal A_{0,a_0}^{\kappa}$,
$\kappa\in\{pre,post\}$, be optimal for $\mu$, with state $X$ and
executed action $A$. Then
\[
\mathbb P\!\left(
A_{\tau_j}\in K^\mu(\tau_j,X_{\tau_j})
\ \text{for every }j\text{ with }\tau_j<T
\right)=1.
\]
\end{lemma}

\begin{proof}[Proof of Lemma~\ref{lem:optimal-trace}]
Let $A$ be the executed action process generated by the
optimal feedback $\alpha$.

Taking expectations in~\eqref{eq:plan_gap}
with $(\tau,\xi,A_\tau)=(0,x_0,a_0)$,
and using optimality, gives
\begin{equation}\label{eq:tarski_trace_gap}
0
=
\E\left[
\mathcal J^{\mu,\kappa}(\alpha)
-\widehat Q^\mu(0,x_0,a_0)
\right]
=
\E\left[\sum_{j\ge1}S_j\right].
\end{equation}
Since $S_j\ge0$, we have $S_j=0$ for
every $j\ge1$, almost surely.
By~\eqref{eq:arrival_identification},
this is equivalent to
\[
\mathbb P\left(
A_{\tau_j}\in K^\mu(\tau_j,X_{\tau_j})
\text{ for every }j\text{ with }\tau_j<T
\right)=1.
\]
\end{proof}

\subsection{Least and greatest equilibria}

We use Definition~\ref{def:equilibrium} with
$X_0=x_0$ and $A_0=a_0$.
An equilibrium in $\mathcal L$ is a mean field equilibrium
$(\mu,\alpha,X)$ whose state process belongs to $\mathcal L$.
\begin{theorem}[Conditional extremal equilibria]\label{thm:tarski}
Under the fixed-flow hypotheses of this section,
suppose Assumptions~\ref{ass:tarski_action}-\ref{ass:tarski_lattice} hold.
The maps $R^\pm$ in \eqref{eq:response_maps} are increasing self-maps of
$\mathcal L$ and have the least and greatest fixed
points, respectively,
\begin{equation}\label{eq:fixed_points}
 X_*:=\operatorname{lfp}(R^-),\qquad
 X^*:=\operatorname{gfp}(R^+).
\end{equation}
Set $\mu_*:=p(X_*)$ and $\mu^*:=p(X^*)$, that is,
\begin{equation}\label{eq:equilibrium_laws}
 \mu_{*,t}:=\Law(X_{*,t}\mid\cF_t^0),\qquad
 \mu_t^*:=\Law(X_t^*\mid\cF_t^0).
\end{equation}
For every $\kappa\in\{\mathrm{pre},\mathrm{post}\}$,
\[
(\mu_*,\alpha^{\mu_*,-,\kappa},X_*),
\qquad
(\mu^*,\alpha^{\mu^*,+,\kappa},X^*)
\]
are mean field equilibria under convention $\kappa$. Every equilibrium
$(\mu,\alpha,X)$ in $\mathcal L$ satisfies
\begin{equation}\label{eq:equilibrium_bounds}
 X_*\le X\le X^*,\qquad \mu_*\st\mu\st\mu^*.
\end{equation}
Thus $X_*,X^*$ are the least and greatest equilibrium states in process
order; $\mu_*,\mu^*$ are the
least and greatest equilibrium flows in stochastic order among equilibria whose state processes belong to $\mathcal L$.
\end{theorem}

\begin{proof}
\emph{Fixed points and consistency.}
By Assumption~\ref{ass:tarski_lattice},
\[
R^\pm:\mathcal L\to\mathcal L.
\]
For $M,\bar M\in\mathcal L$ with $M\le\bar M$, Lemmas~\ref{lem:projection}
and~\ref{lem:response} give
\[
M\le\bar M
\quad\Longrightarrow\quad
p(M)\st p(\bar M)
\quad\Longrightarrow\quad
R^\pm(M)\le R^\pm(\bar M).
\]
Thus $R^\pm$ are increasing self-maps of the complete lattice
$\mathcal L$. By the Knaster--Tarski theorem~\cite{Tarski1955},
the stated fixed points exist, with
\[
X_*
=
\inf\{M\in\mathcal L:R^-(M)\le M\},
\qquad
X^*
=
\sup\{M\in\mathcal L:M\le R^+(M)\}.
\]

For the laws in~\eqref{eq:equilibrium_laws}, the fixed-point identities are
\[
X_*=X^{\mu_*,-},\qquad X^*=X^{\mu^*,+},\qquad
\mu_*=p(X_*),\quad\mu^*=p(X^*).
\]
Lemma~\ref{lem:response} gives optimality under both feedback conventions;
the last two identities give consistency. Hence the stated triples are
equilibria.

\emph{Extremal comparison.}
Let $(\mu,\alpha,X)$ be any equilibrium in $\mathcal L$, with action $A$.
Lemma~\ref{lem:optimal-trace} gives
$A_{\tau_j}\in K^\mu(\tau_j,X_{\tau_j})$ at every active arrival.
We compare $X$ with $X^{\mu,-}$ and $X^{\mu,+}$ on successive holding
intervals. The three systems start at $(x_0,a_0)$, so
\eqref{eq:frozen_comparison} gives the state bracket on
$[0,\tau_1\wedge T]$. If the bracket holds at $\tau_j<T$,
Lemma~\ref{lem:minimizers} orders the actions chosen at the arrival:
\[
\begin{aligned}
A_{\tau_j}^{\mu,-}
&=\underline\alpha_{\tau_j}^{\mu}(X_{\tau_j}^{\mu,-})
\le\underline\alpha_{\tau_j}^{\mu}(X_{\tau_j})\le A_{\tau_j}
\le\overline\alpha_{\tau_j}^{\mu}(X_{\tau_j})\le\overline\alpha_{\tau_j}^{\mu}(X_{\tau_j}^{\mu,+})
=A_{\tau_j}^{\mu,+}.
\end{aligned}
\]
Holding these actions and applying~\eqref{eq:frozen_comparison}
preserves the bracket until $\tau_{j+1}\wedge T$.
Finite activity completes the induction, giving
$X^{\mu,-}\le X\le X^{\mu,+}$.
Since $\mu=p(X)$, this is $R^-(X)\le X\le R^+(X)$.
The infimum and supremum characterizations of $X_*$ and $X^*$ imply $X_*\le X\le X^*$;
Lemma~\ref{lem:projection} gives the flow inequalities
in~\eqref{eq:equilibrium_bounds}.
\end{proof}

\subsection{An example}\label{sec:tarski_example}
We give an example in which all the hypotheses of
Theorem~\ref{thm:tarski} can be verified.
We also construct an equilibrium through a system of
deterministic coefficient equations.
\paragraph{Model and prescribed flows.}
Take $T=\lambda=\sigma=1$, $d=d_0=1$, $p=4$, and $x_0=a_0=0$:
\begin{equation}\label{eq:example}
\begin{gathered}
dX_t=A_{t-}dt+dW_t,\qquad U=[0,1],\qquad
\bar\mu_t=\int x\,\mu_t(dx),\\
J^\mu(A)=\E\int_0^1\left[\frac32A_t^2-(1+\bar\mu_t)X_t\right]dt,
\qquad g=0.
\end{gathered}
\end{equation}
For executed actions, $J^\mu(A)=\E[\mathcal J_0^\mu(0;A)]$
with the cost~\eqref{eq:plan_cost}.
Use the original stochastic basis and pre/post conventions.
Let $\mathcal H$ be the set of continuous $\mathbb F^0$-adapted processes, identified up to modification equivalence, satisfying
\[
h_0=0,\qquad 0\le h_t-h_s\le t-s
\quad(0\le s\le t\le1),\qquad\mathbb P\text{-a.s.}
\]
Prescribe
\begin{equation}\label{eq:example_domain}
\mathfrak M=\{\mu^h:h\in\mathcal H\},\qquad
\mu_t^h=\mathcal N(h_t,t),\qquad \mathcal N(0,0)=\delta_0.
\end{equation}
Gaussian coupling gives $4$-Wasserstein continuity, and
\[
M_4(\mu_t^h)=h_t^4+6h_t^2t+3t^2\le10.
\]
Thus every flow in $\mathfrak M$ satisfies
Assumption~\ref{ass:stochastic_basis}.
Fix $\mu=\mu^h$ and write $c_t^\mu=1+h_t\in[1,2]$.

In this example, the population interaction enters through
the conditional mean, while the optimal reset is independent
of the individual state.
This structure allows us to construct an invariant lattice
of Gaussian conditional laws and compute an equilibrium
explicitly.

\paragraph{Holding-interval costs and the candidate.}
Fix an initial condition $(t,x,a)$. For $s\ge t$,
$X_s=x+\int_t^sA_{u-}\,du+W_s-W_t$.
Define the conditional future cost coefficient
\[
k_t^\mu:=\E\left[\left.\int_t^1c_s^\mu\,ds\right|\cF_t^0\right].
\]
Conditional Fubini and independence of $W$ and $N$ give
\begin{equation}\label{eq:example_coefficients}
\begin{aligned}
J^{\mu,\kappa}(t,x,a;\alpha)
&=-k_t^\mu x+\E\left[\left.\int_t^1
 \left(\frac32A_{s-}^2-k_s^\mu A_{s-}\right)ds\right|\cF_t^0\right].
\end{aligned}
\end{equation}
The next opportunity is $\theta_t=\inf\{s>t:\Delta N_s=1\}\wedge1$.
Define the expected holding time and linear action coefficient by
\[
w(t):=1-e^{-(1-t)},\qquad
b_t^\mu:=\E\left[\left.\int_t^{\theta_t}k_s^\mu\,ds\right|\cF_t^0\right].
\]
For $t<1$,
\[
0\le k_t^\mu\le2(1-t),\qquad
0\le b_t^\mu\le2(1-t)w(t).
\]
With $a_j=A_{\tau_j}$, splitting the cost over holding intervals gives
\[
\begin{aligned}
J^{\mu,\kappa}(t,x,a;\alpha)
={}&-k_t^\mu x+\frac32w(t)a^2-b_t^\mu a+\E\left[\left.\sum_{t<\tau_j<1}
 \left(\frac32w(\tau_j)a_j^2-b_{\tau_j}^\mu a_j\right)
 \right|\cF_t^0\right].
\end{aligned}
\]
The conditional expectation at each arrival accounts for the cost over
the subsequent holding interval; bounded actions make the sum integrable.
Each summand is minimized at $b_{\tau_j}^\mu/(3w(\tau_j))$, with
minimum $-(b_{\tau_j}^\mu)^2/(6w(\tau_j))$. Thus $d_t^\mu$ is the
conditional contribution of all optimal resets strictly after $t$:
\[
d_t^\mu:=-\E\left[\left.\sum_{t<\tau_j<1}
 \frac{(b_{\tau_j}^\mu)^2}{6w(\tau_j)}\right|\cF_t^0\right].
\]
The resulting candidate and jump field are
\begin{equation}\label{eq:example_candidate}
\begin{aligned}
\widehat Q^\mu(t,x,a)&=-k_t^\mu x+\frac32w(t)a^2-b_t^\mu a+d_t^\mu,\\
\widehat Z^\mu(t,x,a)&=-z_t^{k,\mu}x-z_t^{b,\mu}a+z_t^{d,\mu},
\end{aligned}
\end{equation}
where Appendix~\ref{app:example_coefficients} constructs the predictable
jump coefficients. The minimizing action at an arrival is
\begin{equation}\label{eq:example_reset}
a_j^\mu=\frac{b_{\tau_j}^\mu}{3w(\tau_j)}
\in[0,2(1-\tau_j)/3],\qquad \tau_j<1.
\end{equation}
Let $A^{\mu,*}$ be zero before the first arrival and equal to $a_j^\mu$
on $[\tau_j,\tau_{j+1}\wedge1)$, with $A_1^{\mu,*}=A_{1-}^{\mu,*}$.
The completed squares give the cost gap
\begin{equation}\label{eq:example_cost}
J^\mu(A)-J^\mu(A^{\mu,*})
=\frac32\sum_{j\ge1}\E\left[
\1_{\{\tau_j<1\}}w(\tau_j)|A_{\tau_j}-a_j^\mu|^2\right].
\end{equation}
In particular, the optimal actions at Poisson arrivals are unique for each prescribed flow.

\paragraph{Backward equation and verification.}

Appendix~\ref{app:example_coefficients} constructs bounded c\`adl\`ag
processes $k^\mu,b^\mu,d^\mu$ with bounded predictable jump coefficients.
Writing $b_t^{arr,\mu}:=b_{t-}^\mu+z_t^{b,\mu}$, they satisfy
\begin{equation}\label{eq:example_coefficient_dynamics}
\begin{aligned}
dk_t^\mu&=-c_t^\mu dt+z_t^{k,\mu}d\widetilde N_t,\\
db_t^\mu&=(b_t^{arr,\mu}-k_{t-}^\mu)dt+z_t^{b,\mu}d\widetilde N_t,\\
dd_t^\mu&=\frac{(b_t^{arr,\mu})^2}{6w(t)}dt+z_t^{d,\mu}d\widetilde N_t,
\end{aligned}
\end{equation}
with zero terminal values and $\widetilde N_t=N_t-t$.
The coefficient construction also gives $0\le b_t^{arr,\mu}\le2(1-t)w(t)$ and
$b_{\tau_j}^{arr,\mu}=b_{\tau_j}^\mu$ at active arrivals. Thus
\[
\alpha_t^{\mu,pre}(x)
=\frac{b_t^{arr,\mu}}{3w(t)},
\qquad
\alpha_t^{\mu,post}(x)
=\frac{b_t^\mu}{3w(t)},
\qquad t<1,
\]
are respectively predictable and optional c\`adl\`ag $U$-valued
feedbacks that choose the same actions at Poisson arrivals. Ratios and jump coefficients
are extended by zero at $1$.

Minimization of the arrival field gives
\[
\widehat V^{arr,\mu}(t,x)
=-(k_{t-}^\mu+z_t^{k,\mu})x+d_{t-}^\mu+z_t^{d,\mu}
 -\frac{(b_t^{arr,\mu})^2}{6w(t)}.
\]
Since $w'=w-1$ and
$\mathcal L_t^{a,\mu_{t-}}\widehat Q^\mu(t-,x,a)=-ak_{t-}^\mu$,
substitution of~\eqref{eq:example_coefficient_dynamics} into
\eqref{eq:example_candidate} gives~\eqref{eq:BSPDE}.
Boundedness of the scalar processes gives
\[
\begin{gathered}
|\widehat Q^\mu|+|\widehat Z^\mu|\le C(1+|x|),\qquad
\widehat Q_x^\mu=-k^\mu,\quad\widehat Q_{xx}^\mu=0,\\
|\widehat Q_x^\mu|^2+|\widehat Z^\mu|^2\le C(1+|x|^2),
\qquad \widehat Q^\mu(1,x,a)=0.
\end{gathered}
\]
The candidate is spatially smooth, and the coefficient construction
provides the required c\`adl\`ag and predictable versions.
The coefficient equations give the simultaneous semimartingale
decomposition.
Together with the preceding bounds, this verifies
Assumption~\ref{ass:candidate_field} with $p=4$ and $q=2$.

Since $\mu\in\mathfrak M$ was arbitrary,
Assumption~\ref{ass:tarski_candidates} holds.
The minimizing feedbacks choose the actions in
\eqref{eq:example_reset}.

\paragraph{Structural conditions.}
The coefficients and costs satisfy Assumption~\ref{ass:common_regularity}, since the mean $m\mapsto\bar m:=\int x\,m(dx)$ is continuous in the $4$-Wasserstein topology.
The dynamics also satisfy the growth condition in Assumption~\ref{ass:coefficients}.
For the costs, Young's inequality gives
\[
|\ell(t,x,a,m)|+|g(x,m)|
\le2+|x|^2+\tfrac12M_4(m)^{1/2},\qquad a\in U.
\]
Together with compactness of $U=[0,1]$, these bounds verify Assumption~\ref{ass:coefficients} with $q=2$. The interval $U$ is also a sublattice of $\R$, verifying Assumption~\ref{ass:tarski_action}. For Assumption~\ref{ass:tarski_structure}\textup{(\ref{cond:tarski_dynamics})}, take
$B_t=0$, $C_t=1$, $\beta(t,m)=0$ and $\Sigma_t=1$ in
\eqref{eq:primitive_dynamics}. These satisfy all coefficient conditions. The split $r(a)=3a^2/2$, $f(x,m)=-(1+\bar m)x$ has scalar
action submodularity. The increment
\[
f(x+u,m)-f(x,m)=-(1+\bar m)u,\qquad u\ge0,
\]
is independent of $x$ and decreasing in $m$,
verifying both cost conditions; $g=0$ also satisfies them.

\paragraph{Monotone responses.}
For $\mu=\mu^h$, strict convexity gives $K^\mu(t,x)=\{b_t^{arr,\mu}/(3w(t))\}$ for $t<1$,
so the extremal arrival selectors coincide and are state-independent.
At $1$, $K^\mu(1,x)=U$. Write
\[
\Phi(h)_t=\int_0^tA_{s-}^{\mu^h,*}ds,\qquad
X^{\mu^h,*}=W+\Phi(h).
\]
Lemma~\ref{lem:response} gives monotonicity of $\Phi$.

\paragraph{Invariant complete lattice (Assumption~\ref{ass:tarski_lattice}) and equilibrium.}
Set $\mathcal L=\{W+h:h\in\mathcal H\}$. Then we have
\[
\begin{gathered}
p(W+h)_t=\mathcal N(h_t,t)=\mu_t^h,\\
W+h\le W+\bar h\quad\Longleftrightarrow\quad h\le\bar h
\quad\Longleftrightarrow\quad\mu^h\st\mu^{\bar h}.
\end{gathered}
\]

For a nonempty $\mathcal C\subset\mathcal H$, choose a countable
$\mathcal C_0\subset\mathcal C$ realizing
$\operatorname*{ess\,sup}_{h\in\mathcal C}h_t$ at every rational time
and at $1$. Its pointwise supremum $h^{\mathcal C}$ is adapted and
inherits $h_0^{\mathcal C}=0$ and
$0\le h_t^{\mathcal C}-h_s^{\mathcal C}\le t-s$, so it belongs to
$\mathcal H$. Continuity extends the least-upper-bound property from
rational times to all times. Infima follow similarly, and the bottom
and top are $0$ and $t$. Hence $\mathcal H$ is complete, as in
\cite[proof of Theorem~3.1]{DianettiFerrari2020MonotoneFollower};
translation by $W$ gives completeness of $\mathcal L$.

Since $A^{\mu^h,*}$ is $U$-valued,
$\Phi(h)\in\mathcal H$. Uniqueness of the minimizing action at each arrival gives
\begin{equation}\label{eq:example_invariance}
R^-(W+h)=R^+(W+h)=W+\Phi(h)\in\mathcal L.
\end{equation}
Thus Assumption~\ref{ass:tarski_lattice} holds,
and Theorem~\ref{thm:tarski} gives least and greatest equilibria relative
to $\mathcal L$ under both conventions.

\Needspace{36\baselineskip}
\paragraph{Deterministic equilibrium construction.}
We construct an equilibrium of the Gaussian-flow model directly.
Let $h$ denote the conditional population mean to be determined and set
$Y=1+h$. We seek a deterministic gain $\gamma$ with
$a_{\tau_j}=\gamma(\tau_j)Y_{\tau_j}$ and coefficient representations
\[
k_t^\mu=p(t)Y_t+u(t)a_t,\qquad
b_t^\mu=u(t)Y_t+v(t)a_t,
\]
along the proposed equilibrium flow. The optimal-reset condition then
reads $(3w(t)-v(t))\gamma(t)=u(t)$.
The following proposition constructs these coefficients and the
corresponding equilibrium.

\begin{proposition}[Explicit equilibrium construction]\label{prop:example_direct_equilibrium}
There exist deterministic coefficients $p,u,v\in C^1([0,1])$ satisfying
\begin{equation}\label{eq:example_direct_coefficients}
\begin{aligned}
p'&=-1-\frac{u^2}{3w-v},&
u'&=u-p,&
v'&=v-2u,\\
p(1)&=0,&u(1)&=0,&v(1)&=0,
\end{aligned}
\end{equation}
with $3w(t)-v(t)>0$ for $t<1$. The quotient $u(t)^2/(3w(t)-v(t))$
in the first equation has a continuous extension equal to zero at $1$.
The gain $\gamma(t)=u(t)/(3w(t)-v(t))$, $t<1$, extends continuously
by $\gamma(1)=0$.
Starting from $Y_0=1$, $a_0=0$, set
\begin{equation}\label{eq:example_direct_reset}
dY_t=a_{t-}\,dt,\qquad a_{\tau_j}=\gamma(\tau_j)Y_{\tau_j},\quad\tau_j<1,
\end{equation}
holding $a$ between arrivals and setting $a_1=a_{1-}$.
Then $h=Y-1\in\mathcal H$ and $a$ is $U$-valued. Set
$A^{\mathrm{eq}}=a$, $X^{\mathrm{eq}}=h+W$ and
$\mu_t^{\mathrm{eq}}=\mathcal N(h_t,t)$. For each convention $\kappa$, there exists an admissible optimal
feedback $\alpha^{\mathrm{eq},\kappa}$ generating
$(X^{\mathrm{eq}},A^{\mathrm{eq}})$, and
$(\mu^{\mathrm{eq}},\alpha^{\mathrm{eq},\kappa},
X^{\mathrm{eq}})$ is a mean field equilibrium in
the sense of Definition~\ref{def:equilibrium}.
\end{proposition}
The proof is in Appendix~\ref{app:example_direct_equilibrium}.

\subsection{Numerical illustration}\label{sec:numerical_example}

We illustrate the equilibrium of
Proposition~\ref{prop:example_direct_equilibrium}
on a common Poisson clock with arrivals at
$0.15$, $0.45$, and $0.80$.
The equilibrium action and conditional mean are computed
from~\eqref{eq:example_direct_coefficients}
and~\eqref{eq:example_direct_reset}.
Eight individual state trajectories are generated
using independent Wiener processes.

\begin{figure}[!htbp]
\centering
\includegraphics[width=\textwidth]{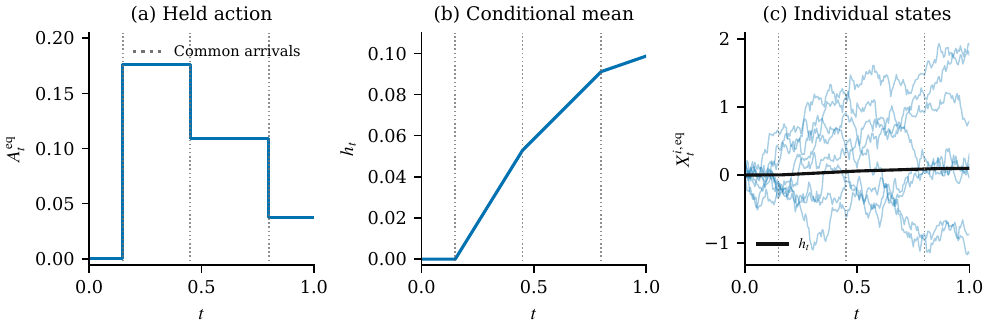}
\caption{Equilibrium under one common-clock realization.
(a) Held action. (b) Conditional mean.
(c) Eight individual state trajectories, with the
conditional mean shown in black.
Dotted lines indicate Poisson arrivals.}
\label{fig:numerical_clock}
\end{figure}

Figure~\ref{fig:numerical_clock} shows that the
held action changes only at Poisson arrivals,
while the conditional mean remains continuous,
with its slope changing after each reset.
Individual states fluctuate around this conditional mean
due to their private Brownian noise.

\section{A linear--quadratic example}
\label{sec:lq_poisson_reset}

We consider a scalar linear--quadratic mean field game
with an unbounded action space.
The verification argument of Section~\ref{sec:verification}
is adapted to this setting using square-integrable controls
and holding-time-weighted estimates. 

A quadratic ansatz reduces the backward equation to a system
of equations for its coefficients.
We then derive the conditional-mean consistency equations
and construct an explicit mean field equilibrium for which
the verification assumptions are satisfied.

\subsection{The prescribed-mean problem}
We use the stochastic basis and reset conventions of
Section~\ref{sec:model}, with $d=d_0=1$ and $U=\R$.
Let $X_0\in L^2(\Omega)$ have law $\mu_0$, and let the
initial action $a_0$ be deterministic. Set
\begin{equation}\label{eq:lq_initial_law}
A_0=a_0,\qquad
p_0(dx,da)=\mu_0(dx)\delta_{a_0}(da),
\qquad m:=\E[X_0].
\end{equation}

The dynamics and costs are
\begin{equation}\label{eq:lq_state_cost}
dX_t=A_{t-}\,dt+\sigma\,dW_t,
\qquad
\ell(t,x,a,\mu)=\frac12a^2,
\qquad
g(x,\mu)=\left(x-\int_{\R}y\,\mu(dy)\right)^2,
\end{equation}
where $\sigma$ is constant.
The coefficients and costs are jointly Borel measurable
and continuous in the state and action variables.
The drift and diffusion coefficients are independent of $x$
and hence uniformly Lipschitz in $x$.
Thus Assumption~\ref{ass:common_regularity} holds.
Since the action space is unbounded, we do not impose the
growth conditions of Section~\ref{sec:assumptions}.

The population distribution enters the cost only through
its terminal mean.
For the individual optimization problem, we therefore
prescribe an $\mathbb F^0$-adapted mean process $z$
with $z_0=m$.
For a feedback $\alpha$, write
\[
z_t^\alpha:=\E[X_t^\alpha\mid\cF_t^0]
\]
for its generated conditional mean.
Equilibrium consistency requires these two mean processes
to coincide.

The cost for a prescribed mean $z$ is
\begin{equation}\label{eq:lq_cost}
J^z(t,x,a;\alpha)
:=
\E\left[
\int_t^T \frac12\bigl(A_{s-}^{t,a,\alpha}\bigr)^2ds
+\bigl(X_T^{t,x,a,\alpha}-z_T\bigr)^2
\ \Big|\ \cF_t^0
\right].
\end{equation}

\begin{definition}[LQ admissible feedbacks]
\label{def:lq_admissible}
Fix an initial condition $(t,x,a)$ and a reset convention
$\kappa\in\{\mathrm{pre},\mathrm{post}\}$.
The admissible feedback class is
\begin{equation}\label{eq:lq_admissibility}
\mathcal A_{t,a}^{\mathrm{LQ},\kappa}
:=
\left\{
\alpha\in\mathcal A_{t,a}^{\kappa}:
\E\int_t^T|A_{s-}^{t,a,\alpha}|^2\,ds<\infty
\right\}.
\end{equation}
The dependence of this class on the initial state $x$
is suppressed in the notation.
\end{definition}

The state--action pair is well defined by the recursive
construction between Poisson arrivals.
The zero reset feedback belongs to both admissible classes.
For a random initial state $X_0$, admissibility is defined
by the same integrability condition for the pair generated
from $(X_0,a_0)$.

When the convention $\kappa$ is fixed, we write
$\mathcal A_{t,a}^{\mathrm{LQ}}$.

The optimal conditional value under convention $\kappa$ is
\begin{equation}\label{eq:lq_true_value}
Q^{z,\kappa}(t,x,a)
:=
\operatorname*{ess\,inf}_{
\alpha\in\mathcal A_{t,a}^{\mathrm{LQ},\kappa}}
J^z(t,x,a;\alpha).
\end{equation}
As in \eqref{eq:trueQkappa}, this is a locked-action value:
the current action $a$ remains in force until the next arrival.

\subsection{The LQ backward equation}

The main difference from the compact-action setting is that admissibility controls the time-integrated squared action, rather than its value at each arrival.
We therefore use the expected length of a holding interval to formulate the growth conditions for the candidate field.

For a bounded \(\mathbb F^0\)-stopping time \(\tau\), set
\[
\theta_\tau:=\inf\{s>\tau:\Delta N_s=1\}\wedge T
\]
and define
\begin{equation}\label{eq:lq_holding_weight}
h(t):=\frac{1-e^{-\lambda(T-t)}}{\lambda},\qquad 0\le t\le T.
\end{equation}
The strong Markov property of the Poisson clock and the independence of \(W\)
and \(N\) give
\begin{equation}\label{eq:lq_holding_stopping}
h(\tau)=\E[\theta_\tau-\tau\mid\cF_\tau].
\end{equation}

As in Section~\ref{sec:backward}, we seek a candidate
value field $Q$ and its predictable jump coefficient $Z^Q$.
Define the optimized arrival value by
\begin{equation}\label{eq:lq_varr}
V^{arr}(t,x)
:=
\inf_{u\in\R}
\left[Q(t-,x,u)+Z_t^Q(x,u)\right].
\end{equation}
We use the convention $Q(0-,x,a)=Q(0,x,a)$. The compensated drift is
\begin{equation}\label{eq:lq_compensated_drift}
G_t^Q(x,a)
:=-\Big[
\frac12a^2+aQ_x(t-,x,a)
+\frac{\sigma^2}{2}Q_{xx}(t-,x,a)+\lambda\bigl(
V^{arr}(t,x)-Q(t-,x,a)-Z_t^Q(x,a)
\bigr)
\Big].
\end{equation}
The corresponding backward equation is
\begin{equation}\label{eq:lq_bspde}
dQ(t,x,a)=G_t^Q(x,a)\,dt+Z_t^Q(x,a)\,d\widetilde N_t,
\end{equation}
with terminal condition
\begin{equation}\label{eq:lq_terminal}
Q(T,x,a)=(x-z_T)^2.
\end{equation}

\begin{lqass}\label{ass:lq}
The prescribed mean $z$ and candidate fields $(Q,Z^Q)$
satisfy the following conditions.

\begin{enumerate}[label=(\roman*),ref=\roman*,leftmargin=*]

    \item\label{cond:lq_mean}
    \emph{Prescribed mean.}
    The process $z$ is $\mathbb F^0$-adapted and
    c\`adl\`ag, with $z_T\in L^2(\Omega,\cF_T^0)$.

    \item\label{cond:lq_regularity}
    \emph{Field regularity.}
    The pair $(Q,Z^Q)$ satisfies the measurability,
    time regularity, and spatial regularity conditions
    of Assumption~\ref{ass:candidate_field}
    \textup{(\ref{cond:field_measurability})}
    and \textup{(\ref{cond:field_spatial_regularity})},
    with $\R^d\times U$ replaced by $\R^2$.

    \item\label{cond:lq_equation}
    \emph{Backward equation.}
    The field $V^{arr}$ in \eqref{eq:lq_varr} is finite,
    jointly predictable, and continuous in $x$.
    The pair $(Q,Z^Q)$ satisfies \eqref{eq:lq_bspde}
    in the semimartingale form
    \begin{equation}\label{eq:lq_field_decomposition}
    Q(t,x,a)
    =Q(0,x,a)+\int_0^tG_s^Q(x,a)\,ds+\int_{(0,t]}Z_s^Q(x,a)\,d\widetilde N_s,
    \end{equation}
    almost surely, simultaneously for all
    $t\in[0,T]$ and $(x,a)\in\R^2$,
    with terminal condition \eqref{eq:lq_terminal}.

    \item\label{cond:lq_composition}
    \emph{Local integrability.}
    For every $R>0$,
    \begin{equation}\label{eq:lq_reduced_IW_local}
    \begin{split}
    &\int_0^T\sup_{|x|\le R,\ |a|\le R}
    \Big[
    |G_t^Q(x,a)|+\left|aQ_x(t-,x,a)
    +\frac{\sigma^2}{2}Q_{xx}(t-,x,a)\right|+\sigma^2|Q_x(t-,x,a)|^2
    \\
    &+\lambda|Z_t^Q(x,a)|^2\Big]dt<\infty\qquad\text{a.s.}
    \end{split}
    \end{equation}

    \item\label{cond:lq_bounds}
    \emph{Growth and uniform integrability.}
    There exist a deterministic constant $C<\infty$
    and a nonnegative optional process $\Lambda$
    of class $(D)$ such that
    \begin{equation}\label{eq:lq_UI_envelope}
    |Q(t,x,a)|+|Q(t-,x,a)+Z_t^Q(x,a)|\le
    C\bigl(1+|x|^2+h(t)|a|^2\bigr)+\Lambda_t,
    \end{equation}
    and
    \begin{equation}\label{eq:lq_UI_arrival_envelope}
    |V^{arr}(t,x)|
    \le C(1+|x|^2)+\Lambda_t,
    \end{equation}
    almost surely, uniformly in $t,x,a$.

\end{enumerate}
\end{lqass}

The local integrability condition permits the application
of the It\^o--Wentzell formula after localization.
The class-$(D)$ condition means that
\[
\{\Lambda_\rho:
\rho\text{ is an }\mathbb F\text{-stopping time},
\ 0\le\rho\le T\}.
\]
is uniformly integrable. Together with the holding-time
weight in \eqref{eq:lq_UI_envelope}, it allows us to remove
the localization and iterate the one-step representation.

Unlike in the compact-action setting, the infimum in \eqref{eq:lq_varr} need not be attained.
For a feedback $\beta$ defined on $[t_0,T]$, we call $\beta$ a minimizing arrival feedback if
\begin{equation}\label{eq:lq_selector}
\beta_{\tau_j}(x)
\in\arg\min_{u\in\R}
\left[Q(\tau_j-,x,u)+Z_{\tau_j}^Q(x,u)\right],
\qquad t_0<\tau_j<T,
\end{equation}
almost surely, simultaneously for all such arrivals
and all $x$.
The verification theorem below establishes optimality whenever such a feedback exists and is admissible.

\subsection{Verification}
We follow the verification argument of
Section~\ref{sec:verification}, with the moment and
integrability estimates adapted to the unbounded action space.
\begin{lemma}[Moment estimate]\label{lem:lq_moment_estimate}
Let \(z_T\in L^2(\Omega,\cF_T^0)\), let \(\tau\le T\) be a bounded
\(\mathbb F\)-stopping time, and let
\(\xi\in L^2(\Omega,\cF_\tau)\).  If a real-valued action process satisfies
\(\E\int_\tau^T |A_{s-}|^2ds<\infty\), then the LQ state
\[
X_s=\xi+\int_\tau^s A_{r-}\,dr+\sigma(W_s-W_\tau),\qquad s\in[\tau,T],
\]
satisfies
\[
\E\left[\sup_{\tau\le s\le T}|X_s|^2\right]
+\E\bigl[|X_T-z_T|^2\bigr]<\infty .
\]
\end{lemma}

\begin{proof}
Cauchy--Schwarz and the Burkholder--Davis--Gundy (BDG) inequality \cite[Chapter~3, Theorem~3.28]{KaratzasShreve1991} give
\[
\E\sup_{\tau\le s\le T}|X_s|^2
\le C\left(\E|\xi|^2+T\E\int_\tau^T|A_{r-}|^2dr+\sigma^2T\right).
\]
The terminal estimate follows from $z_T\in L^2$.
\end{proof}

\begin{lemma}[One-step identity]\label{lem:lq_onestep}
Let \(Q,Z^Q,V^{arr}\) satisfy Assumption~\ref{ass:lq}.  Let
\(\tau\le T\) be a bounded \(\mathbb F^0\)-stopping time, let
\(\xi\in L^2(\Omega,\cF_\tau)\), and let \(\zeta\) be a real-valued
\(\cF_\tau\)-measurable random variable such that
\begin{equation}\label{eq:lq_one_step_energy}
\E\bigl[|\zeta|^2(\theta_\tau-\tau)\bigr]<\infty .
\end{equation}
Set
\[
X_s=\xi+\zeta(s-\tau)+\sigma(W_s-W_\tau),
\qquad s\in[\tau,\theta_\tau].
\]
Then
\begin{equation}\label{eq:lq_one_step_identity}
\begin{aligned}
Q(\tau,\xi,\zeta)
=
\E\Big[
&\int_\tau^{\theta_\tau}\frac12\zeta^2ds
+\mathbf 1_{\{\theta_\tau<T\}}V^{arr}(\theta_\tau,X_{\theta_\tau})+\mathbf 1_{\{\theta_\tau=T\}}(X_T-z_T)^2
\ \Big|\ \cF_\tau
\Big]
\quad\text{a.s.}
\end{aligned}
\end{equation}
\end{lemma}

The holding-time estimate used in the proof is
\begin{equation}\label{eq:lq_weight_identity}
\E[h(\tau)|\zeta|^2]
=\E[|\zeta|^2(\theta_\tau-\tau)]<\infty,
\end{equation}
which follows from~\eqref{eq:lq_holding_stopping} by conditioning on
$\cF_\tau$.

Appendices~\ref{app:lq_stopped_martingale}--\ref{app:lq_onestep_proof}
establish the one-step identity first for deterministic
actions and then for random actions using
\eqref{eq:lq_weight_identity}.

\begin{theorem}[LQ verification]\label{thm:lq_verification}
Suppose there exists a pair $(Q,Z^Q)$ satisfying
Assumption~\ref{ass:lq}.
Fix $\kappa\in\{\mathrm{pre},\mathrm{post}\}$ and
a deterministic initial condition $(t,x,a)$.

\begin{enumerate}[label=(\roman*),ref=\roman*,leftmargin=*]

    \item \emph{Verification inequality.}
    For every
    $\alpha\in\mathcal A_{t,a}^{\mathrm{LQ},\kappa}$,
    \[
    Q(t,x,a)\le J^z(t,x,a;\alpha)
    \qquad\text{a.s.}
    \]

    \item \emph{Optimal feedback.}
    If there exists a feedback
    $\beta\in\mathcal A_{t,a}^{\mathrm{LQ},\kappa}$
    satisfying \eqref{eq:lq_selector}, then
    \[
    Q(t,x,a)=J^z(t,x,a;\beta)
    \qquad\text{a.s.}
    \]
    Consequently,
    \[
    Q(t,x,a)=Q^{z,\kappa}(t,x,a)
    \qquad\text{a.s.}
    \]

\end{enumerate}
\end{theorem}

\begin{proof}
Fix \(\alpha\in\mathcal A_{t,a}^{\mathrm{LQ}}\).  Write
\[
X^\alpha:=X^{t,x,a,\alpha},
\qquad
A^\alpha:=A^{t,a,\alpha}.
\]
Let
\[
\tau_0=t,
\qquad
\tau_{k+1}:=\inf\{s>\tau_k:\Delta N_s=1\}\wedge T .
\]
These are bounded \(\mathbb F^0\)-stopping times.
Since \(\lambda<\infty\), \(N_T-N_t<\infty\) a.s.; hence this
sequence reaches \(T\) after a random finite number of Poisson arrivals. On each interval
\([\tau_k,\tau_{k+1})\), the action under
\(\alpha\) is frozen at \(A^\alpha_{\tau_k}\).
Admissibility gives
\[
\E\int_t^T |A^\alpha_{s-}|^2ds<\infty .
\]
For each \(k\),
\[
\E\left[
|A^\alpha_{\tau_k}|^2(\tau_{k+1}-\tau_k)\mathbf 1_{\{\tau_k<T\}}
\right]
=
\E\int_{\tau_k}^{\tau_{k+1}} |A^\alpha_{s-}|^2ds
<\infty .
\]
{
Since \(\theta_{\tau_k}=\tau_{k+1}\), condition
\eqref{eq:lq_one_step_energy} holds with \(\zeta=A^\alpha_{\tau_k}\).  Lemma
\ref{lem:lq_moment_estimate} gives \(X^\alpha_{\tau_k}\in L^2\) on
\(\{\tau_k<T\}\), so Lemma~\ref{lem:lq_onestep} applies with
\((\tau,\xi,\zeta)=(\tau_k,X^\alpha_{\tau_k},A^\alpha_{\tau_k})\) on
the event \(\{\tau_k<T\}\).  On \(\{\tau_k=T\}\) the recursion has already
terminated, so no one-step hypothesis is invoked there.
}

At a reset time \(\tau_{k+1}<T\), \eqref{eq:lq_varr} gives
\[
V^{arr}(\tau_{k+1},X^\alpha_{\tau_{k+1}})
\le
Q(\tau_{k+1}-,X^\alpha_{\tau_{k+1}},A^\alpha_{\tau_{k+1}})
+Z^Q_{\tau_{k+1}}(X^\alpha_{\tau_{k+1}},A^\alpha_{\tau_{k+1}}).
\]
On the Poisson jump graph, the right-hand side equals
\[
Q(\tau_{k+1},X^\alpha_{\tau_{k+1}},A^\alpha_{\tau_{k+1}}).
\]
Thus the one-step identity gives a one-step inequality.  Iterating it with the
tower property gives
\begin{equation}\label{eq:lq_iterate}
\begin{aligned}
Q(t,x,a)
\le
\E\Big[
&\int_t^{\tau_n}\frac12 |A^\alpha_{s-}|^2\,ds
+R_n^{\mathrm{LQ}}
\ \Big|\ \cF_t
\Big],
\end{aligned}
\end{equation}
where
\[
R_n^{\mathrm{LQ}}
:=
\mathbf 1_{\{\tau_n<T\}}
Q(\tau_n,X^\alpha_{\tau_n},A^\alpha_{\tau_n})
+
\mathbf 1_{\{\tau_n=T\}}(X_T^\alpha-z_T)^2 .
\]
Since $N$ has no jump at $T$ almost surely,
$\{\tau_n<T\}=\{N_T-N_t\ge n\}$ almost surely for $n\ge1$,
and these events decrease to the empty set almost surely.  The term
\(\mathbf1_{\{\tau_n<T\}}(1+\sup_{t\le s\le T}|X_s^\alpha|^2+\Lambda_{\tau_n})\)
converges to zero in \(L^1\) by the state moment estimate and class-\((D)\)
uniform integrability.  Moreover,
\[
\sum_{n\ge0}\E\left[\mathbf1_{\{\tau_n<T\}}
 h(\tau_n)|A_{\tau_n}^\alpha|^2\right]
=\E\int_t^T|A_{s-}^\alpha|^2ds<\infty,
\]
Thus each weighted-action expectation tends to zero.
On \(\{\tau_n=T\}\), the remainder
is exactly \((X_T^\alpha-z_T)^2\), and consequently
\(R_n^{\mathrm{LQ}}\to (X_T^\alpha-z_T)^2\) in \(L^1\).

Also,
\[
\int_t^{\tau_n}\frac12 |A^\alpha_{s-}|^2\,ds
\to
\int_t^T\frac12 |A^\alpha_{s-}|^2\,ds
\quad\text{in }L^1 .
\]
Passing to the $L^1$ limit in \eqref{eq:lq_iterate} and projecting from
\(\cF_t\) to \(\cF_t^0\) gives
\[
Q(t,x,a)\le J^z(t,x,a;\alpha).
\]

If an admissible selector \(\beta\) satisfies \eqref{eq:lq_selector}, then every
jump-time inequality is an equality under \(\beta\), and the same iteration
gives
\[
Q(t,x,a)=J^z(t,x,a;\beta).
\]
\end{proof}
The same argument applies to a random initial state
$X_0\in L^2(\Omega)$.
For an admissible feedback $\alpha$ and its generated pair
$(X^\alpha,A^\alpha)$, we obtain
\[
\E\left[\int_0^T\frac12|A_{s-}^\alpha|^2\,ds+(X_T^\alpha-z_T)^2\,\middle|\,\cF_0^0\right]\ge\E\left[Q(0,X_0,a_0)\mid\cF_0^0\right],
\]
with equality for an admissible minimizing arrival feedback.
This yields optimality for the prescribed initial law
in the sense of Section~\ref{sec:consistency}.
\subsection{Quadratic ansatz and coefficient equations}

The linear dynamics and quadratic costs suggest a value
field quadratic in the state $x$ and the held action $a$.
Since the prescribed terminal mean is generally random,
the coefficients of this quadratic field may depend on
the common Poisson history.

We seek a solution of \eqref{eq:lq_bspde} of the form
\begin{equation}\label{eq:lq_q_ansatz}
Q(t,x,a)
=
P_tx^2+S_ta^2+2\Gamma_txa
+2K_tx+2M_ta+\eta_t,
\end{equation}
with jump coefficient
\begin{equation}\label{eq:lq_z_ansatz}
Z_t^Q(x,a)
=Z_t^Px^2+Z_t^Sa^2+2Z_t^\Gamma xa+2Z_t^Kx+2Z_t^Ma+Z_t^\eta.
\end{equation}
Here $P,S,\Gamma,K,M,\eta$ are $\mathbb F^0$-adapted
c\`adl\`ag processes, and their jump coefficients are
$\mathbb F^0$-predictable.

To minimize the updated quadratic field at an arrival,
define
\begin{equation}\label{eq:lq_bar_coeffs}
\begin{gathered}
\bar P_t=P_{t-}+Z_t^P,\qquad
\bar S_t=S_{t-}+Z_t^S,\qquad
\bar\Gamma_t=\Gamma_{t-}+Z_t^\Gamma,\\
\bar K_t=K_{t-}+Z_t^K,\qquad
\bar M_t=M_{t-}+Z_t^M,\qquad
\bar\eta_t=\eta_{t-}+Z_t^\eta.
\end{gathered}
\end{equation}
At the terminal time, we choose $Z_T^Y=0$ for each
coefficient process $Y$. This does not affect the coefficient equations, since
$\Delta N_T=0$ almost surely.
These predictable coefficients coincide with the
corresponding updated coefficients at Poisson arrivals.

The minimization over the new action is well defined
and has a unique minimizer whenever the quadratic action
coefficient $\bar S_t$ is strictly positive.
We therefore impose the following condition.
\begin{lqcoerc}\label{ass:lq_coercivity}
The predictable quadratic action coefficient at an arrival satisfies
\begin{equation}\label{eq:lq_coercivity_assumption}
\bar S_t>0\quad dt\otimes d\mathbb P\text{-a.e. on }[0,T).
\end{equation}
\end{lqcoerc}
Define the predictable set
\[
\mathcal E_S
:=
\{(\omega,t):t<T,\ \bar S_t(\omega)>0\}.
\]
By Poisson compensation and
Assumption~\ref{ass:lq_coercivity},
\[
\E\sum_{j:\tau_j<T}
\1_{\{\bar S_{\tau_j}\le0\}}
=
\lambda\E\int_0^T
\1_{\{\bar S_t\le0\}}\,dt
=0.
\]
Thus, almost surely, every Poisson arrival before $T$
belongs to $\mathcal E_S$. The arrival objective takes the form
\begin{equation}\label{eq:lq_arrival_objective}
Q(t-,x,u)+Z_t^Q(x,u)
=
\bar S_tu^2+2(\bar\Gamma_tx+\bar M_t)u
+\bar P_tx^2+2\bar K_tx+\bar\eta_t .
\end{equation}
On $\mathcal E_S$, completing the square gives
the unique minimizer
\begin{equation}\label{eq:lq_reset_selector}
\alpha_t^*(x)
:=
-\frac{\bar\Gamma_t x+\bar M_t}{\bar S_t},
\end{equation}
and the optimized value at an arrival
\begin{equation}\label{eq:lq_arrival_value}
V^{arr}(t,x)
=
\left(\bar P_t-\frac{\bar\Gamma_t^2}{\bar S_t}\right)x^2
+2\left(\bar K_t-\frac{\bar\Gamma_t\bar M_t}{\bar S_t}\right)x
+\bar\eta_t-\frac{\bar M_t^2}{\bar S_t}.
\end{equation}
The ratios involving $\bar S_t$ are extended by zero
outside $\mathcal E_S$.
Under Assumption~\ref{ass:lq}
\textup{(\ref{cond:lq_equation})},
finiteness of the arrival infimum implies that
$\bar S_t\ge0$ and that
$\bar\Gamma_t=\bar M_t=0$ whenever $\bar S_t=0$.
Thus the extended expression in
\eqref{eq:lq_arrival_value} still gives the arrival infimum
at such points.

Substituting the quadratic expressions
\eqref{eq:lq_q_ansatz} and \eqref{eq:lq_arrival_value}
into the backward equation \eqref{eq:lq_bspde}
and matching the coefficients of $x^2,a^2,xa,x,a,1$
gives the following Riccati--BSDE system:
\begin{equation}\label{eq:lq_coeff_bsde}
\begin{aligned}
dP_t&=\lambda\frac{\bar\Gamma_t^2}{\bar S_t}\,dt+Z_t^P\,d\widetilde N_t,
& P_T&=1,\\
d\Gamma_t&=(-P_{t-}+\lambda\bar\Gamma_t)dt+Z_t^\Gamma\,d\widetilde N_t,
& \Gamma_T&=0,\\
dS_t&=\left(-\frac12-2\Gamma_{t-}+\lambda\bar S_t\right)dt
+Z_t^S\,d\widetilde N_t,
& S_T&=0,\\
dK_t&=\lambda\frac{\bar\Gamma_t\bar M_t}{\bar S_t}\,dt
+Z_t^K\,d\widetilde N_t,
& K_T&=-z_T,\\
dM_t&=(-K_{t-}+\lambda\bar M_t)dt+Z_t^M\,d\widetilde N_t,
& M_T&=0,\\
d\eta_t&=\left(-\sigma^2P_{t-}
+\lambda\frac{\bar M_t^2}{\bar S_t}\right)dt
+Z_t^\eta\,d\widetilde N_t,
& \eta_T&=z_T^2 .
\end{aligned}
\end{equation}
Conversely, a solution of \eqref{eq:lq_coeff_bsde}
defines quadratic fields through
\eqref{eq:lq_q_ansatz} and \eqref{eq:lq_z_ansatz}.
If these fields satisfy
Assumption~\ref{ass:lq} and
Assumption~\ref{ass:lq_coercivity}, and the minimizing
feedback in \eqref{eq:lq_reset_selector} is admissible,
then Theorem~\ref{thm:lq_verification} identifies $Q$
as the optimal value field.

Sufficient conditions on the quadratic coefficients
for Assumption~\ref{ass:lq} are given in
Appendix~\ref{app:lq_coefficient_checks}.
In Section~\ref{subsec:lq_explicit_equilibrium}, we construct
an explicit equilibrium and verify the assumptions.
\subsection{Conditional-mean consistency equations}
Consider a quadratic candidate satisfying
Assumptions~\ref{ass:lq} and~\ref{ass:lq_coercivity}, and suppose that the corresponding minimizing feedback is admissible for the initial law $\mu_0$ and action $a_0$.
We write $\alpha^*$ for the predictable feedback or its corresponding post-jump representative, since both generate the same state--action pair.

Since the population distribution enters the individual
optimization problem only through its mean,
it suffices to find a prescribed mean $z$ that coincides
with the mean generated by an optimal response.
The equilibrium distribution is then recovered as
the conditional law of the resulting state process.

Let $p^{\alpha^*}$ be the conditional joint law constructed
as in Appendix~\ref{app:conditional_forward}.
Define
\begin{equation}\label{eq:lq_conditional_means}
z_t^{\alpha^*}
:=
\int_{\R^2}x\,p_t^{\alpha^*}(dx,da),
\qquad
\bar a_t^{\alpha^*}
:=
\int_{\R^2}a\,p_t^{\alpha^*}(dx,da).
\end{equation}
The state moment estimate in
Lemma~\ref{lem:lq_moment_estimate} gives
\[
\E\sup_{0\le s\le T}|X_s^{\alpha^*}|^2<\infty.
\]
Since $N_T<\infty$ almost surely and the affine reset
coefficients are finite at every active arrival,
there exists a finite $\cF_T^0$-measurable random
variable $C$ such that
\[
\sup_{0\le s\le T}|A_s^{\alpha^*}|
\le C\left(1+\sup_{0\le s\le T}|X_s^{\alpha^*}|\right).
\]
The conditional path law therefore gives finite
conditional first moments of both the state and
action, simultaneously for all $t$, almost surely.

For deterministic $t<T$, the holding-time identity
and admissibility also imply
$A_t^{\alpha^*}\in L^2$.
At random arrival times and at $T$, the conditional
action mean is understood as the first moment of
the conditional law, without requiring unconditional
integrability of the action.
At each indexed arrival with $\tau_j<T$, the reset identity and
\eqref{eq:lq_reset_selector} give the arrival-time relation
\begin{equation}\label{eq:lq_forward_mean_system}
\bar a_{\tau_j}^{\alpha^*}
=-
\frac{\bar\Gamma_{\tau_j}z_{\tau_j}^{\alpha^*}
+\bar M_{\tau_j}}{\bar S_{\tau_j}}.
\end{equation}
Between arrivals, each individual keeps the current action.
The information that no new arrival has occurred is independent of
the state and action at the previous arrival, by independent Poisson
increments. Hence the conditional mean action remains constant. With
$\tau_0:=0$, the mean dynamics are, on each realized holding interval,
\begin{equation}\label{eq:lq_mean_state_equation}
\begin{aligned}
\bar a_t^{\alpha^*}&=
\begin{cases}
a_0,&0\le t<\tau_1,\\
\bar a_{\tau_j}^{\alpha^*},&\tau_j\le t<\tau_{j+1},\quad j\ge1,
\end{cases}\\
z_t^{\alpha^*}
&=z_{\tau_j}^{\alpha^*}
+\int_{\tau_j}^{t}\bar a_s^{\alpha^*}\,ds,
\qquad \tau_j\le t<\tau_{j+1}.
\end{aligned}
\end{equation}
Here $z_0^{\alpha^*}=m$.
Equations~\eqref{eq:lq_forward_mean_system}
and~\eqref{eq:lq_mean_state_equation}
describe the conditional means generated by the optimal
feedback.

If $z=z^{\alpha^*}$ and
\[
\mu_t=\Law(X_t^{\alpha^*}\mid\cF_t^0),
\]
then $(\mu,\alpha^*,X^{\alpha^*})$ is a mean field
equilibrium in the sense of Definition~\ref{def:equilibrium},
provided the corresponding admissibility conditions hold.
We now construct such an equilibrium explicitly.

\subsection{An explicit LQ equilibrium}
\label{subsec:lq_explicit_equilibrium}
\begin{proposition}[First-arrival equilibrium]
\label{prop:lq_first_arrival_equilibrium}
For the LQ model \eqref{eq:lq_state_cost}, let
$X_0\in L^2(\Omega)$ and define
\begin{equation}\label{eq:lq_explicit_equilibrium}
z_t^{\mathrm{eq}}=m+a_0(t\wedge\tau_1),
\qquad
\alpha_t^{\mathrm{eq}}(x)
=-\frac{2(x-z_t^{\mathrm{eq}})}{1+2(T-t)}.
\end{equation}
For the prescribed mean $z^{\mathrm{eq}}$, there exists
a quadratic candidate satisfying
Assumptions~\ref{ass:lq} and~\ref{ass:lq_coercivity},
whose minimizing arrival feedback is $\alpha^{\mathrm{eq}}$.

The feedback is admissible and optimal under both
reset conventions. Its generated state--action pair
$(X^{\mathrm{eq}},A^{\mathrm{eq}})$ satisfies
\[
\E[X_t^{\mathrm{eq}}\mid\cF_t^0]
=z_t^{\mathrm{eq}},
\qquad
\E[A_t^{\mathrm{eq}}\mid\cF_t^0]
=a_0\mathbf1_{\{t<\tau_1\}}.
\]
Consequently, with
\[
\mu_t^{\mathrm{eq}}
=\Law(X_t^{\mathrm{eq}}\mid\cF_t^0),
\]
the triple
$(\mu^{\mathrm{eq}},\alpha^{\mathrm{eq}},X^{\mathrm{eq}})$
is a mean field equilibrium under both reset conventions.
\end{proposition}
\begin{proof}
\emph{Construction of the quadratic candidate.}
Set
\[
q(t):=\frac{1}{1+2(T-t)},
\qquad
\bar a_t:=a_0\mathbf1_{\{t<\tau_1\}},
\]
so that $dz_t^{\mathrm{eq}}=\bar a_t\,dt$.
Let $L_t=\min\{H,T-t\}$, where $H$ has the exponential
distribution with rate $\lambda$. Define
\[
\begin{aligned}
P(t)&:=\E[q(t+L_t)],\quad \Gamma(t):=\E[L_tq(t+L_t)],\\
S(t)&:=\frac12h(t)+\E[L_t^2q(t+L_t)],\quad c(t):=\sigma^2\int_t^TP(s)\,ds,
\end{aligned}
\]
where the expectations are with respect to $H$.

Differentiation of the exponential-integral
representations gives
\[
P'=\lambda(P-q),\quad
\Gamma'=\lambda\Gamma-P,
\quad S'=-\frac12-2\Gamma+\lambda S,
\]
with $P(T)=1$, $\Gamma(T)=S(T)=0$.
Moreover, $S(t)\ge h(t)/2>0$ for $t<T$, and
\[
\frac{\Gamma(t)}{S(t)}=2q(t),
\qquad
P(t)-\frac{\Gamma(t)^2}{S(t)}=q(t).
\]
These identities follow directly from
\[
q(t+L_t)\bigl(1+2(T-t)-2L_t\bigr)=1.
\]

Define the candidate field by
\[
Q(t,x,a)
=P(t)(x-z_t^{\mathrm{eq}})^2+2\Gamma(t)(x-z_t^{\mathrm{eq}})(a-\bar a_t)+\left(S(t)-\frac12h(t)\right)(a-\bar a_t)^2+\frac12h(t)a^2+c(t).
\]
Since $z^{\mathrm{eq}}$ is continuous and $\bar a$
becomes zero at the first arrival, the predictable
jump coefficient is
\[
Z_t^Q(x,a)
=2\Gamma(t)\bar a_{t-}(x-z_t^{\mathrm{eq}})+\left(S(t)-\frac12h(t)\right)
\left(2a\bar a_{t-}-\bar a_{t-}^2\right),
\]
where $\bar a_{0-}=a_0$.

The arrival objective is therefore
\[
Q(t-,x,a)+Z_t^Q(x,a)
=P(t)(x-z_t^{\mathrm{eq}})^2+2\Gamma(t)(x-z_t^{\mathrm{eq}})a
+S(t)a^2+c(t).
\]
Its unique minimizer for $t<T$ is
\[
-\frac{\Gamma(t)}{S(t)}(x-z_t^{\mathrm{eq}})
=-2q(t)(x-z_t^{\mathrm{eq}}),
\]
which coincides with \eqref{eq:lq_explicit_equilibrium}.
The optimized arrival value is
\[
V^{arr}(t,x)
=q(t)(x-z_t^{\mathrm{eq}})^2+c(t).
\]

\emph{Verification of the assumptions.}
The common regularity conditions of
Assumption~\ref{ass:common_regularity} hold for
the LQ model \eqref{eq:lq_state_cost}.
We now verify Assumption~\ref{ass:lq} for the
constructed candidate, followed by
Assumption~\ref{ass:lq_coercivity}.

\begin{enumerate}[leftmargin=*]

    \item[\textup{(\ref{cond:lq_mean})}]
    \emph{Prescribed mean.}
    The process $z^{\mathrm{eq}}$ is continuous,
    $\mathbb F^0$-adapted and bounded. In particular,
    $z_T^{\mathrm{eq}}\in L^2$.

    \item[\textup{(\ref{cond:lq_regularity})}]
    \emph{Field regularity.}
    Since $z^{\mathrm{eq}}$ is continuous and $\bar a$
    is c\`adl\`ag, the quadratic field $Q$ is
    $\mathbb F^0$-adapted and c\`adl\`ag in
    $C_{\mathrm{loc}}(\R^2)$.
    The jump field $Z^Q$ is jointly predictable
    and continuous in $(x,a)$.
    The spatial derivatives $Q_x(t-,x,a)$ and
    $Q_{xx}(t-,x,a)$ are also jointly predictable
    and continuous in $(x,a)$.

    \item[\textup{(\ref{cond:lq_equation})}]
    \emph{Backward equation.}
    The expression for $V^{arr}$ obtained above is
    finite, jointly predictable and continuous in $x$.
    Using the coefficient equations, together with
    $h'=\lambda h-1$, $c'=-\sigma^2P$ and
    $dz_t^{\mathrm{eq}}=\bar a_t\,dt$,
    we obtain
    \[
    \begin{aligned}
    dQ(t,x,a)
    ={}&-\Big[
    \frac12a^2+aQ_x(t-,x,a)
    +\frac{\sigma^2}{2}Q_{xx}(t-,x,a)\\
    &\qquad+\lambda\bigl(
    V^{arr}(t,x)-Q(t-,x,a)
    \bigr)
    \Big]dt
    +Z_t^Q(x,a)\,dN_t.
    \end{aligned}
    \]
    Since $dN_t=d\widetilde N_t+\lambda\,dt$,
    this is equivalent to \eqref{eq:lq_bspde}.
    The identity holds simultaneously in $(x,a)$
    by the explicit quadratic representation.
    At the terminal time,
    \[
    Q(T,x,a)=(x-z_T^{\mathrm{eq}})^2,
    \]
    as required.

    \item[\textup{(\ref{cond:lq_composition})}]
    \emph{Local integrability.}
    All coefficients of $Q$ and $Z^Q$ are bounded.
    Consequently, $Q_x$, $Q_{xx}$, $Z^Q$ and the
    drift $G^Q$ are bounded on every compact subset
    of $\R^2$, uniformly in time.
    Hence \eqref{eq:lq_reduced_IW_local} holds.

    \item[\textup{(\ref{cond:lq_bounds})}]
    \emph{Growth and uniform integrability.}
    By construction,
    \[0<P(t)\le1,\qquad0\le\Gamma(t)\le h(t),\]
    and
    \[\frac12h(t)\le S(t)\le\left(\frac12+T\right)h(t).\]
    Since $z^{\mathrm{eq}}$ and $\bar a$ are bounded,
    the explicit expressions for the candidate fields
    give
    \[|Q(t,x,a)|+|Q(t-,x,a)+Z_t^Q(x,a)|\le C(1+|x|^2+h(t)|a|^2),\]
    and
    \[|V^{arr}(t,x)|\le C(1+|x|^2)\]
    for a deterministic constant $C$.
    Thus \eqref{eq:lq_UI_envelope}
    and \eqref{eq:lq_UI_arrival_envelope}
    hold with $\Lambda=0$.

\end{enumerate}

Finally, the quadratic action coefficient in the arrival
objective is $\bar S_t=S(t)\ge h(t)/2>0$ for $t<T$.
This verifies Assumption~\ref{ass:lq_coercivity}.

\emph{Optimality and consistency.}
The feedback $\alpha^{\mathrm{eq}}$ is continuous
in time and $\mathbb F^0$-adapted for each $x$,
and hence belongs to both reset conventions.
Its affine gain is bounded.
The executed action satisfies a bound of the form
\[
|A_t^{\mathrm{eq}}|
\le C\left(1+\sup_{0\le s\le t}|X_s^{\mathrm{eq}}|\right).
\]
Gronwall's inequality and $X_0\in L^2$ yield
\[
\E\sup_{0\le t\le T}|X_t^{\mathrm{eq}}|^2
+
\E\sup_{0\le t\le T}|A_t^{\mathrm{eq}}|^2
<\infty.
\]
Thus the feedback is admissible, and
Theorem~\ref{thm:lq_verification} gives optimality
for $z^{\mathrm{eq}}$ under both reset conventions.

Before the first arrival, the conditional mean is
$m+a_0t$. At the first arrival it equals
$z_{\tau_1}^{\mathrm{eq}}$, so the conditional mean
of the new action is zero.
The conditional state mean then remains constant
until the next arrival.
Repeating this argument at subsequent arrivals gives
\[
\E[X_t^{\mathrm{eq}}\mid\cF_t^0]
=z_t^{\mathrm{eq}},
\qquad
\E[A_t^{\mathrm{eq}}\mid\cF_t^0]=\bar a_t.
\]

The conditional path-law argument of
Appendix~\ref{app:conditional_forward}, together with
the square-integrable state supremum established above,
gives a continuous version of the conditional state law
in the $2$-Wasserstein topology.
Thus $\mu^{\mathrm{eq}}$ satisfies the prescribed-flow
requirements of Section~\ref{sec:model} with $p=2$.
With $\mu_t^{\mathrm{eq}}
=\Law(X_t^{\mathrm{eq}}\mid\cF_t^0)$,
the mean consistency identity gives the required
population input, while verification gives optimality.
The stated triple is therefore a mean field equilibrium.
\end{proof}

\section{Conclusion}\label{sec:conclusion}

We studied mean field games in which agents can revise their actions only at the arrivals of a common Poisson clock.
The held action becomes part of the individual continuation
state, and the conditional joint distribution of the state
and action describes the population evolution.
We established a verification theorem for individual optimality
and derived the corresponding consistency equations. 

Under suitable structural conditions on the dynamics and costs,
we proved the monotonicity of optimal responses and obtained
sufficient conditions for the existence of least and greatest
mean field equilibria. An example illustrates the applicability
of these results. 

We also extended the verification result to a linear--quadratic
model with unbounded actions and constructed an explicit
equilibrium. In this equilibrium, the conditional mean action becomes
zero at the first arrival, although individual actions
may continue to change.

\appendix
\section{A reduced It\^o--Wentzell formula}
\label{app:reduced_iw}
We consider a special case of the It\^o--Wentzell formula
for jump random fields in \cite{ChenTang2015JumpBSIPDE},
where the state process is continuous and the random field
has only a compensated Poisson martingale part.

Let $(\Omega,\mathcal F,\mathbb F,\mathbb P)$ satisfy
the usual conditions.
Let $W$ be an $r$-dimensional $\mathbb F$-Wiener process
and $N$ a Poisson process with $\mathbb F$-compensator
$\lambda t$, where $\lambda>0$.
Write $\widetilde N_t=N_t-\lambda t$.

For predictable coefficients $\beta_s\in\R^d$ and
$\Sigma_s\in\R^{d\times r}$, define
\[
\begin{aligned}
\mathscr L_s^X f(x)
&:=\beta_s\cdot Df(x)
+\frac12(\Sigma_s\Sigma_s^\top):D^2f(x),\\
\mathscr M_s^X f(x)
&:=Df(x)\Sigma_s.
\end{aligned}
\]
For a compact set $K\subset\R^d$, write
$\|f\|_K:=\sup_{x\in K}|f(x)|$.

\begin{proposition}[Reduced It\^o--Wentzell formula]
\label{prop:reduced_iw}
Let $\tau\le T$ be an $\mathbb F$-stopping time.
Suppose the state process $X$ and the random fields
$(Q,\Gamma,Z)$ satisfy the following conditions.
We use the specified versions of these fields throughout.

\begin{enumerate}[label=(\roman*),ref=\roman*,leftmargin=*]

    \item\label{ass:iw_state}
    \emph{Continuous state.}
    The process $X$ is adapted and satisfies
    \[
    dX_s=\beta_s\,ds+\Sigma_s\,dW_s,
    \qquad s\in[\tau,T],
    \]
    with an $\mathcal F_\tau$-measurable initial state
    $X_\tau=\xi$ and
    \begin{equation}\label{eq:iw_state_integrability}
    \int_\tau^T
    \bigl(|\beta_s|+\|\Sigma_s\|^2\bigr)\,ds
    <\infty
    \qquad\text{a.s.}
    \end{equation}
    In particular, $X$ has continuous paths on $[\tau,T]$.

    \item\label{ass:iw_field}
    \emph{Field decomposition.}
    The field $Q$ is jointly optional, while $\Gamma$
    and $Z$ are jointly predictable and continuous in $x$.
    The decomposition
    \begin{equation}\label{eq:iw_field_decomposition}
    Q_t(x)=Q_0(x)
    +\int_0^t\Gamma_s(x)\,ds
    +\int_{(0,t]}Z_s(x)\,d\widetilde N_s
    \end{equation}
    holds almost surely, simultaneously for all
    $t\in[0,T]$ and $x\in\R^d$.

    \item\label{ass:iw_spatial}
    \emph{Field regularity.}
    The field $Q$ has c\`adl\`ag paths in
    $C_{\mathrm{loc}}(\R^d)$.
    For $d\mathbb P\otimes ds$-a.e.\ $(\omega,s)$,
    the map $x\mapsto Q_{s-}(\omega,x)$ is $C^2$.
    Its spatial derivatives $DQ_{s-}$ and $D^2Q_{s-}$
    admit jointly predictable versions, continuous in $x$,
    which agree with the derivatives simultaneously for all
    $x$ outside a common $d\mathbb P\otimes ds$-null set.

    \item\label{ass:iw_integrability}
    \emph{Local integrability.}
    For every compact set $K\subset\R^d$,
    \begin{equation}\label{eq:iw_local_integrability}
    \int_\tau^T\sup_{x\in K}
    \left[
    |\Gamma_s(x)|
    +|\mathscr L_s^XQ_{s-}(x)|
    +|\mathscr M_s^XQ_{s-}(x)|^2
    +\lambda|Z_s(x)|^2
    \right]ds<\infty
    \qquad\text{a.s.}
    \end{equation}

\end{enumerate}

Then, almost surely, simultaneously for all $t\in[\tau,T]$,
\begin{equation}\label{eq:reduced_iw_formula}
Q_t(X_t)
=Q_\tau(X_\tau)
+\int_\tau^t
\left[
\Gamma_s(X_s)+\mathscr L_s^XQ_{s-}(X_s)
\right]ds+\int_\tau^t
\mathscr M_s^XQ_{s-}(X_s)\,dW_s+\int_{(\tau,t]}Z_s(X_s)\,d\widetilde N_s.
\end{equation}
In particular, the formula holds at every stopping time
$\rho\in[\tau,T]$.
At Poisson arrivals in $(\tau,T]$, we have
\begin{equation}\label{eq:iw_jump_identity}
\Delta Q_s(x)=Z_s(x),
\end{equation}
simultaneously in $x$.
\end{proposition}
\begin{proof}
Since $N_T<\infty$ almost surely,
the compensated Poisson integral can be expressed as
a finite jump sum minus its compensator.
Thus \eqref{eq:iw_field_decomposition} gives
\[
Q_t(x)
=Q_\tau(x)
+\int_\tau^t
\bigl(\Gamma_s(x)-\lambda Z_s(x)\bigr)\,ds+\sum_{\tau<s\le t:\Delta N_s=1}Z_s(x).
\]
The identity holds simultaneously in $t$ and $x$:
one may first establish it on a countable dense set of
spatial points and then use spatial continuity and
\eqref{eq:iw_local_integrability}.
In particular, $Q_\cdot(x)$ has finite variation on
$[\tau,T]$, and \eqref{eq:iw_jump_identity} follows.

\emph{Localization.}
By the c\`adl\`ag property of $Q$ in $C_{\mathrm{loc}}$
and \eqref{eq:iw_state_integrability}, for every compact $K$,
\begin{equation}\label{eq:iw_derived_weighted_integrability}
\int_\tau^T
(1+\|Q_{s-}\|_K^2)
\bigl(|\beta_s|+\|\Sigma_s\|^2\bigr)\,ds
<\infty
\qquad\text{a.s.}
\end{equation}

Fix $R>0$ and let $K_R=\{x:|x|\le R\}$.
Set
\[
\begin{aligned}
\chi_R(s)
:=&(1+\|Q_{s-}\|_{K_{R+1}}^2)
\bigl(|\beta_s|+\|\Sigma_s\|^2\bigr)+\|\Gamma_s\|_{K_{R+1}}
+\lambda\|Z_s\|_{K_{R+1}}\\
&+\|\mathscr L_s^XQ_{s-}\|_{K_{R+1}}+\|\mathscr M_s^XQ_{s-}\|_{K_{R+1}}^2.
\end{aligned}
\]
This process is predictable, since the spatial suprema
can be taken over countable dense sets.
Its time integral is finite almost surely by
\eqref{eq:iw_local_integrability}
and \eqref{eq:iw_derived_weighted_integrability}.

For $m>0$, define
\[
\rho_{R,m}
:=
\inf\left\{
s\ge\tau:
|X_s|\ge R
\text{ or }
\int_\tau^s\chi_R(u)\,du\ge m
\right\}\wedge T.
\]
On $\{|\xi|\ge R\}$, the stopped identity is trivial,
since $\rho_{R,m}=\tau$.
On $\{|\xi|<R\}$, the state remains in $K_R$
up to $\rho_{R,m}$, and
\[
\int_\tau^{\rho_{R,m}}\chi_R(s)\,ds\le m.
\]

\emph{Mollification.}
Let $\varphi_\varepsilon$ be a standard nonnegative
mollifier supported in the ball of radius
$\varepsilon\in(0,1)$, and write
\[
f^\varepsilon(y)
:=
\int_{\R^d}f(x)\varphi_\varepsilon(y-x)\,dx.
\]
For each fixed $x$, apply It\^o's formula to
$\varphi_\varepsilon(X_s-x)$ and the product formula
to $Q_s(x)\varphi_\varepsilon(X_s-x)$.
The quadratic covariation vanishes because
$Q_\cdot(x)$ has finite variation and $X$ is continuous.

On the stopped interval, the spatial support is contained
in $K_{R+1}$.
The localization gives
\[
\E\int_\tau^{\rho_{R,m}}\int_{\R^d}
\bigl|Q_{s-}(x)
D\varphi_\varepsilon(X_s-x)\Sigma_s\bigr|^2
\,dx\,ds\le
m\|D\varphi_\varepsilon\|_{L^2}^2.
\]
The time-integrated finite-variation terms are similarly
bounded in $L^1$ by $C_\varepsilon m$.
These estimates justify Fubini's theorem and stochastic
Fubini for the Wiener integral
\cite[Chapter~IV, Theorem~65]{Protter2004}.
The Poisson jump terms can be integrated in space directly,
since there are only finitely many jumps.

Integrating the product formula in $x$ and using spatial
integration by parts gives, for
$\tau\le t\le\rho_{R,m}$,
\begin{equation}\label{eq:iw_mollified_composition}
\begin{aligned}
Q_t^\varepsilon(X_t)
=&Q_\tau^\varepsilon(X_\tau)+\int_\tau^t
\left[
(\Gamma_s-\lambda Z_s)^\varepsilon(X_s)
+(\mathscr L_s^XQ_{s-})^\varepsilon(X_s)
\right]ds\\
&+\int_\tau^t(\mathscr M_s^XQ_{s-})^\varepsilon(X_s)\,dW_s+\sum_{\tau<s\le t:\Delta N_s=1} Z_s^\varepsilon(X_s).
\end{aligned}
\end{equation}
Here the derivatives of the mollifier are transferred
to $Q_{s-}$ by integration by parts.

\emph{Passage to the limit.}
Spatial continuity and the bounds supplied by $\chi_R$
give, by dominated convergence, convergence in $L^1$
of the time-integrated drift terms and
\[
\begin{aligned}
\E\int_\tau^{\rho_{R,m}}
\big|
(\mathscr M_s^XQ_{s-})^\varepsilon(X_s)
-\mathscr M_s^XQ_{s-}(X_s)
\big|^2\,ds
\longrightarrow0.
\end{aligned}
\]
The Burkholder--Davis--Gundy inequality then gives
uniform convergence in probability of the stopped
Wiener integrals.

On the probability-one event $\{N_T<\infty\}$,
spatial continuity of $Z_s$ gives convergence of each
jump term. Since there are only finitely many such terms
on each path, the jump sums converge almost surely,
uniformly in the terminal time.

Moreover, the c\`adl\`ag path
$t\mapsto Q_t|_{K_{R+1}}$ has relatively compact range
in $C(K_{R+1})$.
Mollification therefore converges uniformly over
this range and over spatial points in $K_R$.
Consequently, on $\{|\xi|<R\}$,
\[
\sup_{\tau\le t\le\rho_{R,m}}
|Q_t^\varepsilon(X_t)-Q_t(X_t)|
\longrightarrow0
\qquad\text{a.s.}
\]

Passing to the limit in \eqref{eq:iw_mollified_composition}
and combining the jump sum with its compensator gives
\eqref{eq:reduced_iw_formula} on the stopped interval.
The identity holds simultaneously in the terminal time,
by the uniform convergence in probability and the
c\`adl\`ag versions of both sides.

Finally, the continuous state path is bounded on
$[\tau,T]$, and $\chi_R$ is time-integrable for every $R$.
Taking $R$ and then $m$ sufficiently large, pathwise,
removes the localization.
A countable intersection over integer values of $R$
and $m$ gives the stated simultaneous identity on
$[\tau,T]$.
\end{proof}

\paragraph{Application to the verification arguments.}
The hypotheses of Proposition~\ref{prop:reduced_iw}
for the fixed-flow problem are verified in
Appendix~\ref{app:general_composition_check}.
For the LQ problem, the corresponding conditions are
included in Assumption~\ref{ass:lq}
\textup{(\ref{cond:lq_regularity})}--%
\textup{(\ref{cond:lq_composition})}.

\section{Proofs and estimates for fixed-flow verification}
\label{app:verification_details}

We provide the proofs and integrability estimates used in
Section~\ref{sec:verification}, following the order in which
they are needed in the verification argument.
\subsection{Frozen dynamics and moment estimates}
\label{app:moment_proof}

\begin{proof}[Proof of Lemma~\ref{lem:closed_loop_moment}]
The constant feedback $\alpha_s(x)\equiv a_0$ belongs to
both feedback classes.

\emph{Frozen dynamics.}
Fix $(\tau,\xi,\eta)$ as in the statement and define,
for $s\in(\tau,T]$,
\[
b_s^\eta(y):=b(s,y,\eta,\mu_{s-}),
\qquad
\sigma_s^\eta(y):=\sigma(s,y,\eta,\mu_{s-}).
\]
Since $\eta$ is $\cF_\tau$-measurable and $\mu_-$ is
$\mathbb F^0$-predictable, these coefficients are jointly
predictable on $(\tau,T]$ and measurable in $y$.
By Assumption~\ref{ass:common_regularity},
they are uniformly Lipschitz in $y$.
The growth and moment conditions in
Assumptions~\ref{ass:stochastic_basis}
and~\ref{ass:coefficients} give
\[
\E\int_\tau^T
\left(
|b_s^\eta(0)|^p+\|\sigma_s^\eta(0)\|^p
\right)ds<\infty.
\]
The standard existence and uniqueness theorem for SDEs
with random Lipschitz coefficients therefore gives
a unique strong solution to \eqref{eq:frozen_SDE}.

\emph{Moment estimate.}
Write $X=X^{\tau,\xi,\eta}$ and set
\[
\rho_R:=\inf\{s\ge\tau:|X_s|\ge R\}\wedge T.
\]
For an arbitrary $D\in\cF_\tau$ and $r\in[0,T]$, define
\[
H_{R,D}(r):=
\E\left[
\1_D
\sup_{\tau\le s\le(\tau+r)\wedge T}
|X_{s\wedge\rho_R}|^p
\right].
\]
The BDG and H\"older inequalities, together with the
growth bound in Assumption~\ref{ass:coefficients}, give
\[
\begin{aligned}
H_{R,D}(r)
\le{}&
C\E\left[
\1_D\left(
1+|\xi|^p+\sup_{\tau\le s\le T}M_p(\mu_s)
\right)
\right]+C\int_0^r H_{R,D}(v)\,dv.
\end{aligned}
\]
Here the BDG inequality is applied to the stopped
stochastic integral multiplied by $\1_D$.
Gronwall's inequality and Fatou's lemma, as $R\to\infty$,
yield
\[\E\left[\1_D\sup_{\tau\le s\le T}|X_s|^p
\right]\le C\E\left[\1_D\left(1+|\xi|^p+\sup_{\tau\le s\le T}M_p(\mu_s)\right)\right].
\]
Since $D\in\cF_\tau$ is arbitrary, this proves
\eqref{eq:moment_estimate}.
The constant $C$ is independent of $\tau,\xi,\eta$.

\emph{Closed-loop dynamics.}
Starting from $(t,x,a)$, solve the frozen equation until
the first Poisson arrival after $t$.
At each subsequent arrival $\tau_j<T$, set
\[
A_{\tau_j}^\alpha
=\alpha_{\tau_j}(X_{\tau_j}^\alpha)
\]
and solve the next frozen equation with this action.
The measurability of the feedback ensures that
$A_{\tau_j}^\alpha$ is $\cF_{\tau_j}$-measurable.
Since $N_T<\infty$ almost surely, the recursive construction
gives a unique state--action pair on $[t,T]$.

The resulting action process is adapted and c\`adl\`ag,
so $A_{s-}^\alpha$ is predictable.
As the Lipschitz and growth bounds are uniform over $U$,
the same moment argument applies to the complete
state equation.
Taking $\tau=t$ and $\xi=x$ gives
\eqref{eq:closed_loop_moment}.
\end{proof}

\subsection{Stopped compensator identity}
\label{app:stopped_comp_proof}

\begin{proof}[Proof of Lemma~\ref{lem:stopped_comp}]
By the independence assumptions of Section~\ref{sec:model},
$\widetilde N$ is an $\mathbb F$-martingale.

For bounded $\mathbb F$-predictable $K$, the stochastic
integral with respect to $\widetilde N$ is a square-integrable
martingale. Optional sampling at $\tau$ and $\theta_\tau$
therefore gives
\[
\E\left[
\int_{(\tau,\theta_\tau]}K_s\,dN_s
-\int_\tau^{\theta_\tau}\lambda K_s\,ds
\,\middle|\,\cF_\tau
\right]=0.
\]
There is at most one jump in $(\tau,\theta_\tau]$, and
$\Delta N_T=0$ almost surely. Hence
\[
\int_{(\tau,\theta_\tau]}K_s\,dN_s
=
\1_{\{\theta_\tau<T\}}K_{\theta_\tau}
\qquad\text{a.s.}
\]
This proves \eqref{eq:hazard_jump} for bounded $K$.

For nonnegative $K$, the identity follows by applying
the bounded case to $K\wedge n$ and using conditional
monotone convergence.
For signed $K$ satisfying the stated integrability condition,
apply the nonnegative identity to $K^+$ and $K^-$
and subtract.
\end{proof}

\subsection{Composition hypotheses for the frozen state}
\label{app:general_composition_check}

We verify the conditions of
Proposition~\ref{prop:reduced_iw}
for the application in Proposition~\ref{prop:onestep}.
Fix $a\in U$ and write $X=X^{\tau,\xi,a}$.
The fields in Appendix~\ref{app:reduced_iw} are
\[
\widehat Q(s,\cdot,a),\qquad
\widehat G(s,\cdot,a),\qquad
\widehat Z(s,\cdot,a),
\]
and the state coefficients are
\[
\beta_s=b(s,X_s,a,\mu_{s-}),
\qquad
\Sigma_s=\sigma(s,X_s,a,\mu_{s-}).
\]
The field decomposition and regularity follow from
Assumption~\ref{ass:candidate_field}
and Assumption~\ref{ass:common_regularity}.

By continuity of $X$ and
Assumption~\ref{ass:stochastic_basis},
the random variable
\[
B:=1+\sup_{\tau\le s\le T}|X_s|
+\sup_{0\le s\le T}M_p(\mu_s)^{1/p}
\]
is finite almost surely.
The growth condition in Assumption~\ref{ass:coefficients}
gives
\[
|\beta_s|+\|\Sigma_s\|\le CB
\]
for almost every $s\in[\tau,T]$.
In particular, the state integrability condition
\eqref{eq:iw_state_integrability} holds.

For every compact $K\subset\R^d$,
the field bounds
\eqref{eq:Q_polynomial_bounds}--\eqref{eq:Q_martingale_bounds}
and the drift formula \eqref{eq:Q_compensated_drift}
give
\[
\sup_{x\in K}\Big[
|\widehat G(s,x,a)|
+|\mathscr L_s^X\widehat Q(s-,x,a)|+|\mathscr M_s^X\widehat Q(s-,x,a)|^2
+\lambda|\widehat Z(s,x,a)|^2
\Big]\le C_K(1+B^{2q+4})
\]
for $d\mathbb P\otimes ds$-a.e.\ $(\omega,s)$.

Since $B<\infty$ almost surely and $T<\infty$,
\begin{equation}\label{eq:reduced_IW_local_main}
\int_\tau^T\sup_{x\in K}\Big[
|\widehat G(s,x,a)|
+|\mathscr L_s^X\widehat Q(s-,x,a)|+|\mathscr M_s^X\widehat Q(s-,x,a)|^2
+\lambda|\widehat Z(s,x,a)|^2
\Big]ds
<\infty
\quad\text{a.s.}
\end{equation}
This verifies \eqref{eq:iw_local_integrability}
and completes the check of the hypotheses of
Proposition~\ref{prop:reduced_iw}.

\subsection{Integrability in the next-arrival identity}
\label{app:one_step_integrability}

Write $X=X^{\tau,\xi,a}$ and
$Y_s=\widehat Q(s,X_s,a)$, as in
Proposition~\ref{prop:onestep}.
By \eqref{eq:moment_estimate} and
Assumption~\ref{ass:stochastic_basis},
\[
\E\left[
\sup_{\tau\le s\le T}|X_s|^p
+\sup_{0\le s\le T}M_p(\mu_s)
\right]<\infty.
\]

The cost and field growth bounds, together with
$q\le p/2$, imply
\begin{equation}\label{eq:onestep_L1_terms}
\E\int_\tau^{\theta_\tau}
\left(
|\ell(s,X_s,a,\mu_{s-})|
+|\widehat V^{arr}(s,X_s)|+|Y_{s-}|
\right)ds<\infty,\quad
\E\sup_{\tau\le s\le T}|Y_s|<\infty.
\end{equation}
Moreover, by \eqref{eq:Q_martingale_bounds},
\[
\E\int_\tau^{\theta_\tau}\Big[|\nabla_x\widehat Q(s-,X_s,a)
\sigma(s,X_s,a,\mu_{s-})|^2+\lambda|\widehat Z(s,X_s,a)|^2
\Big]ds<\infty.
\]
Consequently, the Wiener integral in \eqref{eq:dY}
is a square-integrable martingale and its increment
over $[\tau,\theta_\tau]$ has zero conditional
expectation given $\cF_\tau$.

By Cauchy--Schwarz and the Poisson compensator identity,
\begin{equation}\label{eq:onestep_poisson_L1}
\E\int_{(\tau,\theta_\tau]}
|\widehat Z(s,X_s,a)|\,dN_s
=\E\int_\tau^{\theta_\tau}
\lambda|\widehat Z(s,X_s,a)|\,ds<\infty.
\end{equation}
Thus all terms in the next-arrival representation
are integrable, and the conditional expectation
in the proof of Proposition~\ref{prop:onestep}
is justified.

\subsection{Random actions at a restart}
\label{app:random_action_proof}

\begin{proof}[Proof of Corollary~\ref{cor:onestep_random_action}]
For an $\cF_\tau$-measurable $U$-valued random action $\eta$,
write $X^\eta=X^{\tau,\xi,\eta}$ and define
\[
H(\eta):=
\int_\tau^{\theta_\tau}
\ell(s,X_s^\eta,\eta,\mu_{s-})\,ds+\1_{\{\theta_\tau<T\}}
\widehat V^{arr}(\theta_\tau,X_{\theta_\tau}^\eta)+\1_{\{\theta_\tau=T\}}g(X_T^\eta,\mu_T).
\]
We need to prove that
\[
\widehat Q(\tau,\xi,\eta)
=\E[H(\eta)\mid\cF_\tau].
\]

\emph{Simple random actions.}
First suppose
\[
\eta=\sum_{i=1}^m a_i\1_{B_i},
\qquad a_i\in U,
\]
where $(B_i)_{i=1}^m$ is an $\cF_\tau$-measurable
partition of $\Omega$.
By pathwise uniqueness,
\[
X^\eta_s=\sum_{i=1}^m\1_{B_i}X_s^{a_i},
\qquad \tau\le s\le T,
\quad\text{a.s.}
\]
Proposition~\ref{prop:onestep} therefore gives
\[
\widehat Q(\tau,\xi,\eta)=\sum_{i=1}^m\1_{B_i}
\E[H(a_i)\mid\cF_\tau]=\E[H(\eta)\mid\cF_\tau].
\]

\emph{General random actions.}
Choose simple $\cF_\tau$-measurable $U$-valued random
variables $\eta_n$ such that $\eta_n\to\eta$ almost surely.
Write $X^n=X^{\eta_n}$ and $X=X^\eta$.

By the Lipschitz condition in
Assumption~\ref{ass:common_regularity}, the BDG and
Gronwall inequalities give
\begin{equation}\label{eq:SDE_stability_eta_local}
\begin{split}
\E\sup_{\tau\le s\le T}|X_s^n-X_s|^p\le& C\E\int_\tau^T
\Big(
|b(s,X_s,\eta_n,\mu_{s-})
-b(s,X_s,\eta,\mu_{s-})|^p\\
&+\|\sigma(s,X_s,\eta_n,\mu_{s-})-\sigma(s,X_s,\eta,\mu_{s-})\|^p
\Big)ds.
\end{split}
\end{equation}
Continuity in the action variable and the uniform
growth bound imply, by dominated convergence,
\begin{equation}\label{eq:SDE_stability_eta}
\E\sup_{\tau\le s\le T}|X_s^n-X_s|^p
\longrightarrow0.
\end{equation}
Spatial continuity of $\widehat Q$ gives
\[
\widehat Q(\tau,\xi,\eta_n)
\longrightarrow\widehat Q(\tau,\xi,\eta)
\qquad\text{a.s.}
\]
The growth bound \eqref{eq:Q_polynomial_bounds}
provides a common integrable majorant.
Hence, by dominated convergence,
\begin{equation}\label{eq:Q_eta_L1}
\widehat Q(\tau,\xi,\eta_n)
\longrightarrow\widehat Q(\tau,\xi,\eta)
\quad\text{in }L^1.
\end{equation}
By \eqref{eq:SDE_stability_eta} and continuity of
$\ell$, $g$ and $\widehat V^{arr}$ in their state and
action arguments,
\[
H(\eta_n)\longrightarrow H(\eta)
\quad\text{in probability}.
\]
For the running-cost integral, this follows by
extracting almost surely uniformly convergent
subsequences of the state processes and applying
pathwise dominated convergence. Moreover, the growth bounds give
\[
|H(\eta_n)|
\le C\left(
1+\sup_{\tau\le s\le T}|X_s^n|^q
+\sup_{0\le s\le T}M_p(\mu_s)^{q/p}
\right).
\]
By \eqref{eq:moment_estimate} and $2q\le p$,
\[
\sup_n\E|H(\eta_n)|^2<\infty.
\]
Thus Vitali's theorem yields
\begin{equation}\label{eq:H_eta_L1}
H(\eta_n)\longrightarrow H(\eta)
\quad\text{in }L^1.
\end{equation}
Applying the simple-action identity to $\eta_n$,
we have
\[
\widehat Q(\tau,\xi,\eta_n)
=\E[H(\eta_n)\mid\cF_\tau].
\]
Passing to the limit in $L^1$, using
\eqref{eq:Q_eta_L1}, \eqref{eq:H_eta_L1}
and the contraction property of conditional expectation,
gives \eqref{eq:onestep_random_action}.
\end{proof}

\section{Proof of the conditional forward equation}
\label{app:conditional_forward}

\begin{proof}[Proof of Proposition~\ref{prop:conditional_forward}]

\emph{Conditional laws.}
Fix $\kappa\in\{pre,post\}$ and
$\alpha\in\mathcal A_{0,a_0}^{\kappa}$.
Write $Y=(X^\alpha,A^\alpha)$.
By Lemma~\ref{lem:closed_loop_moment} and the reset
construction, $Y$ is adapted and c\`adl\`ag, with
a continuous state component.

Since $U$ is compact, $E:=\R^d\times U$ is Polish,
as is the Skorokhod space $D([0,T];E)$ equipped
with the $J_1$ topology.
Let $K(\omega,d\gamma)$ be a regular conditional
law of the path $Y$ given $\cF_T^0$.
Define
\[
p_t^\alpha
:=
\int_{D([0,T];E)}
\delta_{\gamma(t)}\,K(\omega,d\gamma),
\qquad
\mu_t^\alpha:=p_t^\alpha(\cdot\times U).
\]

For every bounded Borel function $f$ on $E$,
\[
\ip{p_t^\alpha}{f}
=
\E[f(Y_t)\mid\cF_T^0]
=
\E[f(Y_t)\mid\cF_t^0]
\qquad\text{a.s.},
\]
where the second equality follows from the independence
of future Poisson increments from $\cF_t$.
Thus $p_t^\alpha$ is a version of
$\Law(Y_t\mid\cF_t^0)$, and the constructed process
is $\mathbb F^0$-adapted by completeness of the filtration.

Since $\gamma$ is c\`adl\`ag, dominated convergence
against bounded continuous test functions shows that
$p^\alpha$ is weakly c\`adl\`ag, with left limits
\[
p_{t-}^\alpha
=
\int_{D([0,T];E)}
\delta_{\gamma(t-)}\,K(\omega,d\gamma),
\qquad t>0.
\]
Almost surely, $K(\omega,\cdot)$ assigns probability
one to paths whose state component is continuous.
Write $\gamma_X$ for the state component of $\gamma$.
The state moment estimate gives
\[
\int_{D([0,T];E)}
\sup_{0\le r\le T}|\gamma_X(r)|^p
\,K(\omega,d\gamma)<\infty
\qquad\text{a.s.}
\]
Using the coupling induced by $K$,
\[
W_p^p(\mu_s^\alpha,\mu_t^\alpha)
\le
\int_{D([0,T];E)}
|\gamma_X(s)-\gamma_X(t)|^p
\,K(\omega,d\gamma).
\]
Dominated convergence therefore gives continuity of
$\mu^\alpha$ in the $p$-Wasserstein topology.
Moreover,
\[
\E\sup_{0\le t\le T}M_p(\mu_t^\alpha)
\le
\E\sup_{0\le t\le T}|X_t^\alpha|^p
<\infty.
\]

\emph{Conditional laws at arrivals.}
Let $\rho$ be an $\mathbb F^0$-stopping time with
$0<\rho\le T$ almost surely.
By joint Borel measurability of the path evaluation
maps and the conditional integration formula for $K$,
\[
p_{\rho-}^\alpha=\Law(Y_{\rho-}\mid\cF_T^0),\quad p_\rho^\alpha
=\Law(Y_\rho\mid\cF_T^0).
\]
Since $p^\alpha$ is adapted and weakly c\`adl\`ag,
$p_{\rho-}^\alpha$ is $\cF_{\rho-}^0$-measurable
and $p_\rho^\alpha$ is $\cF_\rho^0$-measurable.
The tower property yields
\[
p_{\rho-}^\alpha=\Law(Y_{\rho-}\mid\cF_{\rho-}^0),\quad
p_\rho^\alpha=\Law(Y_\rho\mid\cF_\rho^0).
\]

Applying these identities with $\rho=\tau_j\wedge T$
gives the conditional laws at each active arrival.
Since $\Delta N_T=0$ almost surely, this proves
\eqref{eq:prearrival_joint_law} and identifies
$p_{\tau_j-}^\alpha$ with $p_j^{\alpha,-}$
on $\{\tau_j\le T\}$.

Under either reset convention, the feedback
$\alpha_{\tau_j}(x)$ is jointly
$\cF_{\tau_j}^0\otimes\mathcal B(\R^d)$-measurable
on the active-arrival event.
The reset rule
$A_{\tau_j}^\alpha=\alpha_{\tau_j}(X_{\tau_j}^\alpha)$
therefore gives
\[
p_{\tau_j}^\alpha(dx,da)
=
\mu_{\tau_j}^\alpha(dx)
\,\delta_{\alpha_{\tau_j}(x)}(da),
\]
which is \eqref{eq:jumpcond}.

\emph{Forward equation.}
Let $\varphi$ be a test function as in
Proposition~\ref{prop:conditional_forward}.
On each holding interval, the action is a fixed random
parameter measurable at the beginning of that interval.
It\^o's formula in the state variable applies by simple
approximation of this parameter, using the boundedness
and continuity of the spatial derivatives and the
integrability estimates below.

Combining the continuous evolution with the action
resets gives
\[\varphi(X_t^\alpha,A_t^\alpha)
=\varphi(X_0,a_0)+\int_0^t
\mathcal L_s^{A_{s-}^\alpha,\mu_{s-}}
\varphi(X_s^\alpha,A_{s-}^\alpha)\,ds
+M_t+\sum_{j:\tau_j\le t}
\Big[
\varphi(X_{\tau_j}^\alpha,A_{\tau_j}^\alpha)
-\varphi(X_{\tau_j}^\alpha,A_{\tau_j-}^\alpha)
\Big],\]
where
\[
M_t
:=
\int_0^t
\nabla_x\varphi(X_s^\alpha,A_{s-}^\alpha)
\sigma(s,X_s^\alpha,A_{s-}^\alpha,\mu_{s-})
\,dW_s.
\]
The growth conditions in Assumption~\ref{ass:coefficients}
and the state moment estimates ensure that the drift
is integrable and $M$ is square-integrable.
The absolute reset sum is bounded by
$2\|\varphi\|_\infty N_T$, which is integrable.

Let $\mathbb G$ be the usual augmentation of the filtration
\[
\mathcal G_s
:=
\sigma(X_0,(W_r)_{0\le r\le s},(N_r)_{0\le r\le T}).
\]
By the independence assumptions of Section~\ref{sec:model},
$W$ remains a Wiener process under $\mathbb G$.
Consequently, $M$ is a square-integrable
$\mathbb G$-martingale and
\[
\E[M_t\mid\cF_T^0]=0.
\]

Since $\mu_{s-}$ is measurable with respect to
$\cF_T^0$, conditional Fubini and the conditional
integration formula for $K$ give
\[
\E\left[
\int_0^t
\mathcal L_s^{A_{s-}^\alpha,\mu_{s-}}
\varphi(X_s^\alpha,A_{s-}^\alpha)\,ds
\,\middle|\,\cF_T^0
\right]=
\int_0^t
\ip{p_{s-}^\alpha}
{\mathcal L_s^{\cdot,\mu_{s-}}\varphi}\,ds=
\int_0^t
\ip{p_s^\alpha}
{\mathcal L_s^{\cdot,\mu_{s-}}\varphi}\,ds,
\]
where the last equality uses the c\`adl\`ag property
of $p^\alpha$.

The arrival times are $\cF_T^0$-measurable.
By the conditional-law identities above and
\eqref{eq:jumpcond}, the conditional expectation
of the reset sum is
\[
\sum_{j:\tau_j\le t}
\left[
\int_{\R^d}
\varphi(x,\alpha_{\tau_j}(x))\,
\mu_{\tau_j}^\alpha(dx)
-\ip{p_j^{\alpha,-}}{\varphi}
\right].
\]
The integrable bound on the reset sum justifies
the interchange of summation and conditional expectation.

Taking conditional expectations in It\^o's formula,
and using the independence of $X_0$ from the common
clock for the initial term, gives \eqref{eq:FWDweak}
for every fixed $t$.

Both sides of \eqref{eq:FWDweak} are c\`adl\`ag.
Equality at rational times and at $T$ therefore extends
to all $t\in[0,T]$ on a single probability-one event,
for each fixed test function $\varphi$.
\end{proof}

\section{Proofs for monotone responses and the equilibrium example}
\label{app:tarski_order}

We first extend the fixed-flow verification argument to
adapted action processes. We then justify the coefficient
processes and the deterministic equilibrium construction
in Section~\ref{sec:tarski_example}.
\subsection{Verification for adapted action processes}
\label{app:executed_plan_proof}

\begin{proof}[Proof of Lemma~\ref{lem:executed_plan_verification}]
The recursive construction and moment estimates in
Lemma~\ref{lem:closed_loop_moment} also apply to the
adapted action process $A$, since the dynamics satisfy
uniform Lipschitz and growth bounds over $U$.
In particular,
\[
\E\sup_{\tau\le s\le T}|X_s|^p<\infty.
\]

On each holding interval $[\rho_k,\rho_{k+1})$,
the action is fixed at $A_{\rho_k}$.
Corollary~\ref{cor:onestep_random_action} therefore
applies with initial state $X_{\rho_k}$ and action
$A_{\rho_k}$.

On $\{\rho_{k+1}<T\}$, the definition of $S_{k+1}$
and \eqref{eq:arrival_identification} give
\[
\widehat V^{arr,\mu}(\rho_{k+1},X_{\rho_{k+1}})
=
\widehat Q^\mu(
\rho_{k+1},X_{\rho_{k+1}},A_{\rho_{k+1}})
-S_{k+1}.
\]
On $\{\rho_{k+1}=T\}$, the terminal condition gives
\[
g(X_T,\mu_T)=\widehat Q^\mu(T,X_T,A_T),
\qquad S_{k+1}=0.
\]
Consequently, the one-step representation yields
\[\widehat Q^\mu(\rho_k,X_{\rho_k},A_{\rho_k})=\E\left[
\int_{\rho_k}^{\rho_{k+1}}
\ell(s,X_s,A_{s-},\mu_{s-})\,ds
+\widehat Q^\mu(
\rho_{k+1},X_{\rho_{k+1}},A_{\rho_{k+1}})
-S_{k+1}
\,\middle|\,\cF_{\rho_k}
\right].
\]
Iterating with the tower property gives
\begin{equation}\label{eq:plan_gap_finite}
\E\left[\int_\tau^{\rho_n}
\ell(s,X_s,A_{s-},\mu_{s-})\,ds
+\widehat Q^\mu(\rho_n,X_{\rho_n},A_{\rho_n})
\,\middle|\,\cF_\tau
\right]-\widehat Q^\mu(\tau,\xi,A_\tau)
=
\E\left[\sum_{k=1}^nS_k\mid\cF_\tau\right].
\end{equation}

Since $N_T<\infty$ almost surely, $\rho_n=T$
for all sufficiently large $n$.
The moment and growth bounds provide the common
integrable majorant
\[
C\left(
1+\sup_{\tau\le s\le T}|X_s|^q
+\sup_{0\le s\le T}M_p(\mu_s)^{q/p}
\right)
\]
for the running-cost integral and terminal field
in \eqref{eq:plan_gap_finite}.
Dominated convergence and the $L^1$ contraction
property of conditional expectation therefore show
that its left-hand side converges in $L^1$ to
\[
\mathcal J_\tau^\mu(\xi;A)
-\widehat Q^\mu(\tau,\xi,A_\tau).
\]
On the right-hand side, conditional monotone
convergence applies because $S_k\ge0$.
The limit identity is precisely \eqref{eq:plan_gap}.
Taking expectations shows that
$\sum_{k\ge1}S_k\in L^1$.

Finally, the nonnegativity of the reset gaps implies
that equality holds if and only if $S_k=0$ almost
surely for every $k\ge1$.
\end{proof}

\subsection{Coefficient processes in the example}
\label{app:example_coefficients}

Fix $\mu\in\mathfrak M$ from \eqref{eq:example_domain}
and suppress its superscript.
We construct c\`adl\`ag versions of the coefficient
processes $k,b,d$, together with their predictable
jump coefficients.

\emph{The coefficient $k$.}
The process
\[
k_t=
\E\left[\int_0^1c_s\,ds\mid\cF_t^0\right]
-\int_0^tc_s\,ds
\]
admits a c\`adl\`ag version.
By Poisson martingale representation
\cite[Theorem~1.1]{LastPenrose2011},
\[
dk_t=-c_t\,dt+z_t^k\,d\widetilde N_t,
\qquad k_1=0,
\]
for a predictable process $z^k$.
Since $1\le c_t\le2$, right continuity gives
\[
0\le k_t\le2(1-t)
\]
almost surely, simultaneously for all $t$.

\emph{The coefficient $b$.}
For each integer $n\ge0$, define
\[
b_t^{(n)}
:=
\E\left[\int_0^1 k_s\1_{\{N_s=n\}}\,ds
\,\middle|\,\cF_t^0\right]-\int_0^t k_s\1_{\{N_s=n\}}\,ds.
\]
By the same martingale representation theorem,
$b^{(n)}$ admits a c\`adl\`ag version satisfying
\[
db_t^{(n)}
=
-k_t\1_{\{N_t=n\}}\,dt
+z_t^{(n)}\,d\widetilde N_t,
\]
with predictable $z^{(n)}$.

Set
\[
b_t:=b_t^{(N_t)}.
\]
Since $N_1<\infty$ almost surely, this defines
an adapted c\`adl\`ag process.

For any $\mathbb F^0$-stopping time $\tau\le1$,
optional sampling gives
\[
b_\tau
=\E\left[\int_\tau^1 k_s\1_{\{N_s=N_\tau\}}\,ds
\,\middle|\,\cF_\tau^0
\right]=\E\left[
\int_\tau^{\theta_\tau}k_s\,ds
\,\middle|\,\cF_\tau^0\right].
\]
Conditional Fubini further yields
\[
b_\tau
=
\E\left[
\int_\tau^1
c_s\bigl((s\wedge\theta_\tau)-\tau\bigr)\,ds
\,\middle|\,\cF_\tau^0
\right].
\]
Thus the constructed process agrees with the coefficient
defined in Section~\ref{sec:tarski_example}, including
at the arrival times. Using the bound on $k$ and the expected holding time
$w(t)$, we obtain
\[
0\le b_t\le2(1-t)w(t),
\]
simultaneously in $t$, almost surely.

To identify the dynamics of $b$, observe that
$b_t^{(n)}=0$ whenever $N_t>n$, almost surely,
simultaneously in $t$.
In particular, at every arrival $\tau_j<1$,
\[
z_{\tau_j}^{(j-1)}
=
b_{\tau_j}^{(j-1)}-b_{\tau_j-}^{(j-1)}
=
-b_{\tau_j-}.
\]
Since $z_t^{(N_{t-})}$ and $b_{t-}$ are predictable,
Poisson compensation implies
\[
z_t^{(N_{t-})}=-b_{t-}
\qquad dt\otimes d\mathbb P\text{-a.e.}
\]
It follows that between arrivals,
\[
db_t=(b_{t-}-k_{t-})\,dt.
\]

At an arrival $\tau_j<1$,
\[
b_{\tau_j}
=
b_{\tau_j-}^{(j)}+z_{\tau_j}^{(j)}.
\]
Hence the predictable process
\[
b_{t-}^{(N_{t-}+1)}+z_t^{(N_{t-}+1)},
\qquad 0<t<1,
\]
agrees with $b_t$ at every arrival, almost surely.
Clipping this process to the interval
$[0,2(1-t)w(t)]$ gives a predictable version
$b_t^{arr}$ satisfying
\[
0\le b_t^{arr}\le2(1-t)w(t),
\qquad
b_{\tau_j}^{arr}=b_{\tau_j}
\quad\text{for every }\tau_j<1,\quad\text{a.s.}
\]
Set $b_0^{arr}=b_0$, $b_1^{arr}=0$, and define
\[
z_t^b:=b_t^{arr}-b_{t-},
\]
with $b_{0-}:=b_0$.
Combining the evolution between arrivals with
the jump identity gives
\[
db_t
=(b_{t-}-k_{t-})\,dt+z_t^b\,dN_t=(b_t^{arr}-k_{t-})\,dt
+z_t^b\,d\widetilde N_t.
\]
In particular, $z^b$ is bounded and predictable.

\emph{The coefficient $d$.}
Set
\[
\psi_t=
\frac{(b_t^{arr})^2}{6w(t)},
\qquad t<1,
\qquad \psi_1=0.
\]
Then $\psi$ is predictable and satisfies
\[
0\le\psi_t\le\frac23(1-t)^2w(t).
\]
Poisson compensation and the arrival identity
$b_{\tau_j}^{arr}=b_{\tau_j}$ give
\[
d_t
=-\E\left[\int_t^1\psi_s\,ds\mid\cF_t^0\right]=-\E\left[\sum_{t<\tau_j<1}\frac{b_{\tau_j}^2}{6w(\tau_j)}\,\middle|\,\cF_t^0\right].
\]
Martingale representation gives a bounded
c\`adl\`ag version satisfying
\[
dd_t=\psi_t\,dt+z_t^d\,d\widetilde N_t,
\qquad d_1=0.
\]

Finally, the jumps of the bounded processes $k$ and
$d$ are bounded. Since these jumps coincide with
$z^k$ and $z^d$ at Poisson arrivals, compensation
of their predictable violation sets yields bounded
predictable versions of both jump coefficients.
These modifications do not change the stochastic
integrals or the values at arrivals.

We extend the jump coefficients by zero at $t=1$.
Thus $k,b,d$ satisfy
\eqref{eq:example_coefficient_dynamics}.
Moreover,
\[
0\le\frac{b_t}{w(t)}\le2(1-t),
\qquad t<1,
\]
so $b/w$ admits a c\`adl\`ag extension by zero
at $t=1$, as required for the post-jump feedback.

\subsection{Deterministic equilibrium coefficients}
\label{app:example_direct_equilibrium}

\begin{proof}[Proof of Proposition~\ref{prop:example_direct_equilibrium}]
We first establish the solvability of
\eqref{eq:example_direct_coefficients} and then verify
that the resulting feedback generates a mean field
equilibrium.

\emph{Global solvability.}
Set $s=1-t$, $\omega(s)=1-e^{-s}$ and
$(P,U,V)(s)=(p,u,v)(1-s)$.
Consider the closed complete subset
\[
\mathcal B=\{f\in C([0,1]):1\le f\le7/5\}
\]
of the uniform-norm space. For $f\in\mathcal B$, set $P(s)=sf(s)$ and
\begin{equation}\label{eq:example_direct_integrals}
U(s)=\int_0^s e^{-(s-z)}P(z)\,dz,\qquad
V(s)=2\int_0^s e^{-(s-z)}U(z)\,dz.
\end{equation}
Concavity of $\omega$ and $1-e^{-1}>5/8$ give
\begin{equation}\label{eq:example_direct_bounds}
0\le U(s)\le\frac7{10}s^2,\qquad
0\le V(s)\le\frac7{15}s^3,\qquad
D(s):=3\omega(s)-V(s)\ge\frac{169}{120}s\ge s.
\end{equation}
Define $(\mathcal Tf)(0)=1$ and, for $s>0$,
\[
(\mathcal Tf)(s)=1+\frac1s\int_0^s\frac{U(z)^2}{D(z)}\,dz.
\]
The integrand has a continuous zero extension at $0$. The bounds give
$1\le\mathcal Tf(s)\le1+49s^3/400<7/5$, so
$\mathcal T$ maps $\mathcal B$ into itself.
For $f_1,f_2\in\mathcal B$ and
$\delta=\|f_1-f_2\|_\infty$,
\[
|U_1(s)-U_2(s)|\le\delta s^2/2,\qquad
|V_1(s)-V_2(s)|\le\delta s^3/3.
\]
Using $D_i(s)\ge s$ and~\eqref{eq:example_direct_bounds},
\[
\left|\frac{U_1(s)^2}{D_1(s)}-\frac{U_2(s)^2}{D_2(s)}\right|
\le\delta\left(\frac7{10}s^3+\frac{49}{300}s^5\right).
\]
Integration yields
$\|\mathcal Tf_1-\mathcal Tf_2\|_\infty
\le(91/450)\delta$.
Banach's fixed-point theorem supplies $f\in\mathcal B$.
The integral identities give $P,U,V\in C^1([0,1])$ and
\[
P'=1+U^2/D,\quad U'=P-U,\quad V'=2U-V,
\quad P(0)=U(0)=V(0)=0.
\]
Reversing time gives $p,u,v$ solving~\eqref{eq:example_direct_coefficients}
on $[0,1]$.
Moreover, \eqref{eq:example_direct_bounds} gives
\[
0\le\gamma(1-s)=\frac{U(s)}{D(s)}
\le\frac{84}{169}s<\frac{s}{2},
\quad 0<s\le1.
\]
Since $U(s)^2/D(s)=O(s^3)$ as $s\downarrow0$,
both $U/D$ and $U^2/D$ admit continuous extensions
by zero at $s=0$.
This gives the required terminal extensions of
$\gamma$ and $u^2/(3w-v)$.

\emph{Admissibility.}
Since $N_1<\infty$ almost surely, the recursion
\eqref{eq:example_direct_reset} defines an adapted
state--action pair $(Y,a)$. Suppose
the actions chosen before $\tau_j$ belong to $[0,1]$.
Then $1\le Y_{\tau_j}\le1+\tau_j$, so
\[
0\le a_{\tau_j}\le\tfrac12(1-\tau_j)(1+\tau_j)\le\tfrac12.
\]
Induction from $a_0=0$ proves the original action constraint.
Consequently, $h=Y-1$ is continuous and
$\mathbb F^0$-adapted, with
$h_0=0$ and $0\le h_t-h_s\le t-s$; hence $h\in\mathcal H$.
At the terminal time the action is held at $a_1=a_{1-}$.

\emph{Optimality and consistency.}
Define
\[
k_t=p(t)Y_t+u(t)a_t.
\]
The coefficient equations give
\[
dk_t=-Y_t\,dt
+u(t)(\gamma(t)Y_t-a_{t-})\,d\widetilde N_t,
\qquad k_1=0.
\]
Since the jump integrand is bounded, conditional
expectation and optional sampling identify $k$ with
$k^{\mu^h}$, including at common stopping times.

Until the next arrival, the population action remains
fixed and $Y$ evolves linearly.
Using the exponential survival probability gives
\begin{equation}\label{eq:example_direct_b}
b_t^{\mu^h}
=\int_t^1e^{-(s-t)}
\bigl\{
p(s)[Y_t+a_t(s-t)]+u(s)a_t
\bigr\}\,ds=u(t)Y_t+v(t)a_t.
\end{equation}
The last equality follows from the terminal
linear equations for $u$ and $v$.
Since both sides are c\`adl\`ag, this identity
holds simultaneously in $t$, almost surely.

At every arrival $\tau_j<1$, the reset relation
and the coefficient equations give
\[
b_{\tau_j}^{\mu^h}=
\bigl(u(\tau_j)+v(\tau_j)\gamma(\tau_j)\bigr)
Y_{\tau_j}=3w(\tau_j)\gamma(\tau_j)Y_{\tau_j}.
\]
Hence
\[
\frac{b_{\tau_j}^{\mu^h}}{3w(\tau_j)}
=
\gamma(\tau_j)Y_{\tau_j}.
\]

Set $\mu^{\mathrm{eq}}=\mu^h$ and define, under
either convention $\kappa\in\{pre,post\}$,
\[
\alpha_t^{\mathrm{eq},\kappa}(x)
:=
\gamma(t)Y_t,
\qquad 0\le t\le1.
\]
The feedback is continuous and $\mathbb F^0$-adapted
for each $x$, and is therefore admissible under both
reset conventions. Indeed,
\[
0\le\gamma(t)Y_t
\le\frac12(1-t)(1+t)\le\frac12.
\]
At each arrival, it chooses the unique minimizing
action in \eqref{eq:example_reset}.
Thus \eqref{eq:example_cost} proves optimality
for the prescribed flow $\mu^{\mathrm{eq}}$,
since $\cF_0^0$ is trivial up to null sets.

Finally, $X^{\mathrm{eq}}=h+W$ solves the state
equation with the executed action $a$.
Since $h$ is $\mathbb F^0$-adapted and $W$
is independent of the common clock,
\[
\Law(X_t^{\mathrm{eq}}\mid\cF_t^0)
=
\mathcal N(h_t,t)
=
\mu_t^{\mathrm{eq}}.
\]
As $h\in\mathcal H$, the prescribed flow
$\mu^{\mathrm{eq}}$ is admissible.
Consequently,
$(\mu^{\mathrm{eq}},\alpha^{\mathrm{eq},\kappa},
X^{\mathrm{eq}})$ satisfies both conditions of
Definition~\ref{def:equilibrium}.
\end{proof}

\section{Technical details for LQ verification}
\label{app:lq_verification_details}

We give sufficient conditions on the quadratic coefficients
for the verification assumptions and prove the one-step
identity used in Section~\ref{sec:lq_poisson_reset}.

\subsection{Sufficient conditions for quadratic candidates}
\label{app:lq_coefficient_checks}

Suppose $z$ satisfies Assumption~\ref{ass:lq}
\textup{(\ref{cond:lq_mean})}, and let
$(P,S,\Gamma,K,M,\eta)$ be $\mathbb F^0$-adapted
c\`adl\`ag coefficient processes solving
\eqref{eq:lq_coeff_bsde}, with predictable jump coefficients.
We retain Assumption~\ref{ass:lq_coercivity} and the
finite-infimum requirement in Assumption~\ref{ass:lq}
\textup{(\ref{cond:lq_equation})}.

For $Y\in\{P,S,\Gamma,K,M,\eta\}$, write
\[
dY_t=g_t^Y\,dt+Z_t^Y\,d\widetilde N_t
\]
and suppose
\[
\int_0^T
\bigl(|g_t^Y|+\lambda|Z_t^Y|^2\bigr)\,dt
<\infty
\qquad\text{a.s.}
\]

For the growth conditions, suppose there exists a
deterministic constant $C_0<\infty$ such that
\[\sup_{t<T}\Bigg(|P_t|+\frac{|S_t|}{h(t)}
+\frac{|\Gamma_t|^2}{h(t)}
+|\bar P_t|+\frac{|\bar S_t|}{h(t)}
+\frac{|\bar\Gamma_t|^2}{h(t)}
+\left|\bar P_t-\frac{\bar\Gamma_t^2}{\bar S_t}\right|\Bigg)\le C_0
\quad\text{a.s.}\]
Suppose also that there exists a nonnegative optional
process $L$ of class $(D)$ such that
\[|K_t|^2+\frac{|M_t|^2}{h(t)}+|\eta_t|
+|\bar K_t|^2+\frac{|\bar M_t|^2}{h(t)}
+|\bar\eta_t|
+\left|\bar K_t-
\frac{\bar\Gamma_t\bar M_t}{\bar S_t}\right|^2
+\left|\bar\eta_t-
\frac{\bar M_t^2}{\bar S_t}\right|
\le L_t,\]
almost surely, simultaneously for all $t<T$.
The ratios involving $\bar S_t$ are interpreted
as in Section~\ref{sec:lq_poisson_reset}.

We check that these conditions imply the required
regularity and integrability of the quadratic fields
\eqref{eq:lq_q_ansatz}--\eqref{eq:lq_z_ansatz}.

The measurability and regularity conditions in
Assumption~\ref{ass:lq}\textup{(\ref{cond:lq_regularity})}
follow directly from the quadratic representation
and the regularity of the coefficient processes.

By coefficient matching, the drift of $Q$ is $G^Q$
in \eqref{eq:lq_compensated_drift}.
The coefficient integrability conditions therefore
give the required compact-local integrability of
$G^Q$ and $Z^Q$.
Moreover, the c\`adl\`ag coefficients are pathwise
bounded on $[0,T]$, so the spatial derivative terms
are bounded on compact subsets of $\R^2$.
This proves \eqref{eq:lq_reduced_IW_local}.

For the growth bounds, Young's inequality gives,
for example,
\[
2|\Gamma_txa|
\le |x|^2+C_0h(t)|a|^2,
\qquad
2|M_ta|
\le h(t)|a|^2+\frac{|M_t|^2}{h(t)}.
\]
The analogous estimates for $K_t$ and the barred
coefficients control $Q$ and the arrival objective.
Applying the same argument to
\eqref{eq:lq_arrival_value} gives
\[
\begin{aligned}
&|Q(t,x,a)|+|Q(t-,x,a)+Z_t^Q(x,a)|\le C\bigl(1+|x|^2+h(t)|a|^2\bigr)+CL_t,
\\
&|V^{arr}(t,x)|\le C(1+|x|^2)+CL_t,
\qquad t<T,
\end{aligned}
\]
for a deterministic constant $C$.

The finite-infimum requirement ensures that
$\bar S_t\ge0$ and that $\bar\Gamma_t=\bar M_t=0$
whenever $\bar S_t=0$.
Thus the zero-extension convention for the ratios
in \eqref{eq:lq_arrival_value} gives the actual
arrival infimum also at these exceptional points.

At the terminal time, choose $Z_T^Y=0$ for each
coefficient process $Y$.
This does not change the coefficient equations,
since $\Delta N_T=0$ almost surely.
The terminal conditions give
\[
Q(T-,x,a)+Z_T^Q(x,a)
=Q(T,x,a)
=(x-z_T)^2.
\]
Since $z_T\in L^2$, the process
\[
\Lambda_t
=
C_1\bigl(L_t+|z_T|^2\1_{\{t=T\}}\bigr)
\]
is of class $(D)$ for any deterministic $C_1<\infty$.
Choosing $C_1$ sufficiently large gives
\eqref{eq:lq_UI_envelope}
and \eqref{eq:lq_UI_arrival_envelope}
on the entire interval $[0,T]$.

Consequently, the quadratic fields satisfy
Assumption~\ref{ass:lq}.
If the minimizing feedback is admissible,
Theorem~\ref{thm:lq_verification} identifies $Q$
as the optimal value field.

\subsection{The one-step identity for deterministic actions}
\label{app:lq_stopped_martingale}

Fix a deterministic action $a\in\R$ and let
\[
X_s=\xi+a(s-\tau)+\sigma(W_s-W_\tau),
\qquad \tau\le s\le T.
\]
Write
\[
Y_s=Q(s,X_s,a),
\qquad
V_s=V^{arr}(s,X_s).
\]
The moment estimate in Lemma~\ref{lem:lq_moment_estimate}
gives
\[
\E\sup_{\tau\le s\le T}|X_s|^2<\infty.
\]
By Assumption~\ref{ass:lq}\textup{(\ref{cond:lq_bounds})},
the family
\[
\{Y_\rho:\rho\text{ is an }\mathbb F\text{-stopping time},
\ \tau\le\rho\le T\}
\]
is uniformly integrable, since
\[
|Y_\rho|
\le C\left(
1+\sup_{\tau\le s\le T}|X_s|^2+Ta^2
\right)+\Lambda_\rho.
\]
The same bounds give
\[
\E\int_\tau^{\theta_\tau}
\bigl(|Y_{s-}|+|V_s|\bigr)\,ds<\infty.
\]

Since $Y_-$ is predictable, the nonnegative version
of Lemma~\ref{lem:stopped_comp} yields
\[
\E\left[
\1_{\{\theta_\tau<T\}}|Y_{\theta_\tau-}|
\right]
=
\E\int_\tau^{\theta_\tau}\lambda|Y_{s-}|\,ds
<\infty.
\]
Together with the integrability of $Y_{\theta_\tau}$
and the jump identity, this gives
\[
J:=
\1_{\{\theta_\tau<T\}}
Z^Q_{\theta_\tau}(X_{\theta_\tau},a)
\in L^1.
\]

The hypotheses of Proposition~\ref{prop:reduced_iw}
follow from Assumption~\ref{ass:lq}
\textup{(\ref{cond:lq_regularity})}--%
\textup{(\ref{cond:lq_composition})}
and the frozen state dynamics.
Applying the composition formula and using
\eqref{eq:lq_bspde}, we obtain
\[
\begin{aligned}
M_u
&:=\int_\tau^{u\wedge\theta_\tau}
\sigma Q_x(s-,X_s,a)\,dW_s\\
&=Y_{u\wedge\theta_\tau}-Y_\tau
+\int_\tau^{u\wedge\theta_\tau}
\left[\frac12a^2+\lambda(V_s-Y_{s-})\right]ds-\1_{\{\theta_\tau\le u\}}J,
\qquad \tau\le u\le T.
\end{aligned}
\]
We extend $M$ by zero before $\tau$.
The class-$(D)$ property of $Y$ and the integrable
bounds on the remaining terms imply that $M$ is
a local martingale of class $(D)$.
It is therefore a uniformly integrable martingale.

Taking conditional expectations at $\theta_\tau$
and using the jump identity and terminal condition gives
\begin{equation}\label{eq:lq_stopped_identity}
Q(\tau,\xi,a)
=\E\Bigg[
\int_\tau^{\theta_\tau}
\left(\frac12a^2+\lambda(V_s-Y_{s-})\right)ds+\1_{\{\theta_\tau<T\}}Y_{\theta_\tau-}+\1_{\{\theta_\tau=T\}}(X_T-z_T)^2
\,\Bigg|\,\cF_\tau
\Bigg].
\end{equation}

Finally, applying Lemma~\ref{lem:stopped_comp} to
the predictable process $V_s-Y_{s-}$ gives
\[
\E\left[
\int_\tau^{\theta_\tau}
\lambda(V_s-Y_{s-})\,ds
\,\middle|\,\cF_\tau
\right]
=
\E\left[
\1_{\{\theta_\tau<T\}}
(V_{\theta_\tau}-Y_{\theta_\tau-})
\,\middle|\,\cF_\tau
\right].
\]
The two terms involving $Y_{\theta_\tau-}$ cancel.
This proves \eqref{eq:lq_one_step_identity}
for deterministic actions.

\subsection{Extension to random actions}
\label{app:lq_onestep_proof}

\begin{proof}[Completion of the proof of Lemma~\ref{lem:lq_onestep}]
Let $\zeta$ satisfy \eqref{eq:lq_one_step_energy}.
Choose simple $\cF_\tau$-measurable random variables
$\zeta_n$ such that
\[
\zeta_n\to\zeta\quad\text{a.s.},
\qquad
|\zeta_n|\le|\zeta|.
\]
Such a sequence can be obtained by truncation and
discretization towards zero.

The deterministic-action identity established in
Appendix~\ref{app:lq_stopped_martingale} applies
on each event of the $\cF_\tau$-measurable partition
defining $\zeta_n$.
Hence \eqref{eq:lq_one_step_identity} holds with
$\zeta$ replaced by $\zeta_n$.

Write
\[
X_s^n=\xi+\zeta_n(s-\tau)+\sigma(W_s-W_\tau),
\qquad
X_s=\xi+\zeta(s-\tau)+\sigma(W_s-W_\tau),
\]
for $\tau\le s\le\theta_\tau$.
Then
\[
\sup_{\tau\le s\le\theta_\tau}|X_s^n-X_s|
\le T|\zeta_n-\zeta|
\longrightarrow0
\qquad\text{a.s.}
\]
Moreover,
\[
\sup_{\tau\le s\le\theta_\tau}|X_s^n|^2
\le
3|\xi|^2+3T|\zeta|^2(\theta_\tau-\tau)+3\sigma^2
\sup_{\tau\le s\le T}|W_s-W_\tau|^2.
\]
The right-hand side is integrable by
\eqref{eq:lq_one_step_energy} and the Wiener moment bound.

For the initial value, spatial continuity gives
\[
Q(\tau,\xi,\zeta_n)
\longrightarrow Q(\tau,\xi,\zeta)
\qquad\text{a.s.}
\]
The growth bound \eqref{eq:lq_UI_envelope} yields
\[
|Q(\tau,\xi,\zeta_n)|
\le C\bigl(1+|\xi|^2+h(\tau)|\zeta|^2\bigr)
+\Lambda_\tau.
\]
This is an integrable majorant by
\eqref{eq:lq_weight_identity}.
Thus the convergence also holds in $L^1$.

Similarly, the running costs converge in $L^1$,
since
\[
\int_\tau^{\theta_\tau}\frac12|\zeta_n|^2\,ds
\le
\frac12|\zeta|^2(\theta_\tau-\tau).
\]
By continuity of $V^{arr}$ in $x$,
the state bound above and
\eqref{eq:lq_UI_arrival_envelope},
\[
V^{arr}(\theta_\tau,X_{\theta_\tau}^n)
\longrightarrow
V^{arr}(\theta_\tau,X_{\theta_\tau})
\quad\text{in }L^1.
\]
The terminal contributions converge in $L^1$
by the same state bound and $z_T\in L^2$:
\[
\1_{\{\theta_\tau=T\}}
(X_{\theta_\tau}^n-z_T)^2\longrightarrow\1_{\{\theta_\tau=T\}}(X_{\theta_\tau}-z_T)^2
\quad\text{in }L^1.
\]
Passing to the limit in the one-step identity
for $\zeta_n$, using the $L^1$ contraction
property of conditional expectation, proves
\eqref{eq:lq_one_step_identity}.
\end{proof}

\bibliographystyle{plain}
\bibliography{references}
\end{document}